\documentclass[a4paper,12pt]{article}

\usepackage{graphicx} 
\usepackage{subfigure}  
\usepackage{amsmath,amssymb}    
\usepackage{mathrsfs}
\usepackage{booktabs}   
\usepackage{array}     
\usepackage{makecell}  
\usepackage{bm}
\usepackage{cite}
\usepackage{color}
\usepackage{amscd}

\usepackage{enumerate}
\usepackage{enumitem}

\usepackage[ruled,linesnumbered]{algorithm2e} 

\usepackage{ntheorem}

\graphicspath{{figure/}}

\newtheorem{theorem}{Theorem}
\newtheorem{lemma}[theorem]{Lemma}
\newtheorem{example}[theorem]{Example}

\newtheorem{corollary}[theorem]{Corollary}
\newtheorem{remark}[theorem]{Remark}

\newenvironment{proof}[1][Proof]{\textit{#1}. }
{\ \rule{0.75em}{0.75em}\smallskip}

\newcommand{\R}{\mathbb{R}}

\newcommand{\N}{\mathbb{N}}

\numberwithin{equation}{section}
\numberwithin{theorem}{section}

\allowdisplaybreaks

\newcommand{\Hkp}[1]{H^{#1}(\Omega)}

\begin{document}

\title{A unified analysis framework for high-order structure-preserving mimetic difference methods}
\author{
    Chenyang Wang\thanks{
        School of Mathematical Sciences, University of Science and Technology of China, Hefei, Anhui 230026, P.R. China.  E-mail: magematics@mail.ustc.edu.cn.
    }
    \and
    Yan Xu\thanks{
        Corresponding author. School of Mathematical Sciences, University of Science and Technology of China, Hefei, Anhui 230026, P.R. China.  E-mail: yxu@ustc.edu.cn. 
    }
}
\date{}
\maketitle

\begin{abstract}

We introduce a unified analytical framework for high-order numerical schemes based on mimetic discretization, applicable to a broad class of partial differential equations. The core of the framework lies in systematically characterizing the relationship between high-order and second-order mimetic operators. In particular, we show that high-order mimetic operators can be factorized into compositions of second-order mimetic operators and additional operators with simple structures.
Within this setting, we design reduction operators that simultaneously control high-order local truncation errors while preserving the intrinsic geometric and physical structures of the underlying problems. A central feature of the framework is the construction of a mimetic de Rham complex that forms an exact sequence and commutes with the corresponding continuous de Rham complex. Building on this structure-preserving formulation, we establish high-order a priori error estimates for a variety of model problems. Furthermore, the proposed approach naturally enforces key physical constraints, including curl-free conditions in acoustic equations and divergence-free properties in Maxwell's equations. These results demonstrate the effectiveness of the framework in achieving both high-order accuracy and structure preservation. For each problem, we provide numerical experiments to verify both the designed accuracy and the preservation of these structures. These results demonstrate the effectiveness of the framework in achieving both high-order accuracy and structure preservation.



\end{abstract}

\section{Introduction}

The mimetic difference (MD) method is a numerical framework for solving partial differential equations. The key idea is to construct finite difference operators that mimic the properties of differential operators, and to build the numerical scheme by replacing the differential operators with these MD operators. This approach aims to preserve key structural features of the original PDE (such as conservation laws, symmetries, and invariants) at the discrete level, leading to stable and physically faithful numerical solutions.

The idea of the mimetic method can be traced to \cite{TIKHONOV19625} and \cite{LEBEDEV196436}. 
The second-order mimetic finite difference method reproduces the differential operators by means of a second-order average-value approximation to Green's equation. This method has a simple structure, a perfect conservation property, a complete theoretical result, and superior adaptability to complex meshes. 
In \cite{HYMAN199781, MR1490922, MR1639378, MR1681037, MR1686385}, Hyman and Shashkov raised a complete framework about the second-order mimetic method, defining mimetic operators mimicking $\nabla$, $\mathbf{curl}$ and $\operatorname{div}$ and their duals, proving the discrete Helmholtz distribution and describing the kernel spaces of mimetic operators in \cite{MR1681037}. 
This framework is completed in \cite{dezin2018multidimensional} and \cite{bochev_principles_2006} with languages of algebraic topology and differential forms and theoretically analyzed with pairs of reductions and reconstruction operators. The consistency, stability conditions of the mimetic inner product, and the error analysis are completed in \cite{brezzi_etal_2005}.
Further introductions to the second-order mimetic method can be found in \cite{LIPNIKOV20141163}.

The derivation of the high-order MD method is discussed in \cite{castillo_fourth_2001, CastilloGrone2003}. The MD method employs a large stencil that incorporates neighboring points to construct mimetic derivatives and load MD operators. This approach yields high accuracy while producing a sparse, stiff system, enabling efficient computation. The MD method is easier to implement on uniform meshes. Different mimetic schemes are designed to address various problem classes, such as Poisson's equation in \cite{LIPNIKOV20141163}, anisotropic elliptic problem in \cite{BOADA2020104746}, multiphase flow problem in \cite{RAO2024106048}, Navier-Stokes equation in \cite{APANOVICH198857}, Maxwell's equations in \cite{MANZINI2023615}, linear photonic crystal eigenvalue problem in \cite{JinMFDPC}, and grad-div acoustic eigenvalue problem in \cite{WangAcousticMD}. 

High-order MD methods utilize large stencils that complicate theoretical error analysis. Established results in this area are currently limited. For instance, Villamizar \cite{Villamizar2023} addressed CFL stability for time-dependent convection-diffusion equations. Convergence analysis for these methods remains largely empirical. Traditionally, error analyses for numerical methods can be categorized into two broad categories: variation-based methods and matrix-based methods.

The variation-based methods, such as C\'{e}a's Lemma and Strang's Lemma in finite element analysis (see \cite{book.Boffi.MixFEM} for details), rely on the approximation of spaces. In these methods, the error is split into a conforming error term relying on how the numerical scheme approximates the problem, and an approximation error term relying on the high-order approximation to the solution space of the discrete space. Such conditions hardly hold for the grid function spaces in finite difference (FD) and the MD method, since too few degrees of freedom (DOFs) are placed in each cell. 

The matrix-based approach tends to be more case-specific, depending on the particular properties of the numerical scheme. Classical analyses, such as Fourier-method-based techniques and discrete maximum principle arguments (see \cite{Thomas.NPED.FD} for details), rely on either the special structure of the Fourier transform or the establishment of a discrete maximum principle. Neither of these conditions generally holds for high-order finite-difference or MD schemes applied to general elliptic problems.
 
In \cite{Bramble1964.elliptic.MR165702} and \cite{Bramble1964.1D.elliptic.MR162367}, a matrix-decomposition technique is introduced to establish the $L^\infty$ convergence of a fourth-order finite-difference scheme for elliptic equations. Their approach decomposes the discrete Laplacian as a product, such as 
$$
-\Delta_h = M_1 M_2,
$$
where $M_1$ is a simple M-matrix and $M_2$ is a matrix related to the Green's function and inverse-monotone. This matrix-decomposition idea has been employed in error analyses for other problems as well, such as $P^2$ finite element analysis in \cite{Horn1981.P2err.MR632125}, $Q^2$ finite element analysis on uniform meshes in \cite{LiZhang2020.Q2.MR4107225}, $Q^3$ finite element analysis on uniform meshes in \cite{HuZhang2023.Q3.MR4597190}, and $Q^2$ finite element analysis on non-uniform meshes in \cite{Zhang2024}. Due to the often more complex structure of the stiffness matrices arising from the MD method, its theoretical analysis remains a challenging problem with limited existing studies. Although some matrix decomposition results have been introduced in \cite{abouali_high-order_2012}, such techniques have so far only been employed in the construction of compact finite difference schemes, as in \cite{MR3418171} and \cite{MR3779507}. Consequently, a matrix-based error analysis for the MD method has not yet been pursued.

We introduce a unified framework for the analysis of numerical schemes based on mimetic discretization for a wide range of problems. The framework centers on the relationships between high-order mimetic operators and second-order mimetic operators, achieved by factorizing high-order operators into products of second-order mimetic operators and other simple-structured operators. The key highlight is

\begin{itemize}
    \item Within this approach, specially designed reduction operators are employed to simultaneously control the high-order local truncation error and preserve the intrinsic structure of the underlying problems.
    \item A key feature of our method is that the mimetic de Rham complex forms a sequence with both exactness and commutation with the continuous de Rham complex.
\end{itemize}

Leveraging this framework, we derive high-order a priori error estimates for various problem classes. Moreover, our approach successfully preserves important physical constraints: curl-free conditions in acoustic equations and divergence-free constraints in Maxwell's equations.

The paper is organized as follows: In Section \ref{se:md}, we introduce the mimetic operators in both the one-dimensional (1D) case and the three-dimensional (3D) case. In Section \ref{se:md-p}, we show some basic properties of the mimetic operators in preparation for the error analysis framework. In Section \ref{se:mdr}, we pose the matrix-decomposition technique and prove the mimetic de Rham complex and analysis of its properties. 
Section  \ref{se:md-l} discusses the local truncation error of the mimetic operators.
In Section \ref{se:md-e}, we build MD schemes for Poisson's equation, diffusion-reaction equation, acoustic equation, and Maxwell's equations, and prove the error analysis and structure-preserving properties. In Section \ref{se:md-n}, we report several numerical examples to verify the MD schemes. In Section \ref{se:md-c}, we conclude our work.

\section{The mimetic operators}
\label{se:md}

\subsection{The mesh and mimetic operators in one-dimension}

We consider those differential equations on the line segment domain $\Omega = [0, L]$ with periodic boundary conditions. We discretize the problems using the uniform mesh 
$$
\mathcal T_h=\left\{ [x_j,x_{j+1}] \ \middle|\ 0\le j\le N-1 \right\},
$$
where $N\in\N_+$ is the number of cells (always large enough), $x_j = jh$ are mesh nodes, and $h = \frac{L}{N}$ is the mesh size. Moreover, we note the central nodes $x_{j+\frac 1 2}=\frac{x_j+x_{j+1}}{2}$ and the dual cells $\left[x_{j-\frac 1 2},x_{j+\frac 1 2}\right]$.

\begin{figure}[htb]
\centering
\includegraphics[]{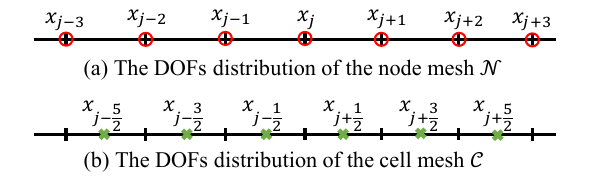}
\caption{
The DOFs distribution of the 1D discrete spaces $\mathcal{N}$ and $\mathcal C$.}
\label{fig.mesh.dof1d}
\end{figure}

The discrete spaces $\mathcal{N,C}$ standing for \textit{Nodes} and \textit{Cells} respectively are defined by
\begin{subequations}\label{eq.def.space.1D}
\begin{align}
& \mathcal N = \mathcal N(L, N) = \left\{ (u_h^j)_{0\le j\le N-1} \ \middle|\ u_h^j\in\mathbb R \quad \forall j \right\}, \\
& \mathcal C = \mathcal C(L, N) = \left\{ (u_h^{j+\frac 1 2})_{0\le j\le N-1} \ \middle|\ u_h^{j+\frac 1 2}\in\mathbb R \quad \forall j \right\}.
\end{align}
\end{subequations}
The degrees of freedom (DOFs) distribution of those discrete spaces is shown in Figure \ref{fig.mesh.dof1d}.

We introduce the $K$th-order mimetic operators on the mesh and spaces:
\begin{align*}
     & \mathcal G:\mathcal C\to\mathcal N,
   	&& \mathcal D:\mathcal N\to\mathcal C
\end{align*}
mimicking the derivative $\frac{d}{dx}$ individually.  The accuracy order $K$ of the mimetic operators could be arbitrarily high. Throughout the entire paper, we assume that $K$ is an even number and $K\ge 2$. Both operators are defined by an undetermined coefficient method on a stencil of width $K$ for each point:
\begin{subequations}    \label{eq.DefOfMDOperator}
\begin{align}
    & \sum_{j=k-\frac K 2}^{k+\frac K 2-1} \mathcal{G}_{j+\frac 1 2}^k (x_{j+\frac 1 2} - x_k)^\ell 
    = \begin{cases} 1, & \ell = 1, \\ 0, & \ell \ne 1, \end{cases}
    && \forall 0\le k\le N-1, 0\le\ell\le K-1,
     \\
    & \mathcal{G}^k_{j+\frac 1 2} = 0,
    && \text{for } k\le j- \frac K 2-1 \text{ or } k \ge j+ \frac K 2,
     \\
    & \sum_{j=k- \frac K 2 +1}^{k+\frac K 2} \mathcal{D}_j^{k+\frac 1 2} (x_j - x_{k+\frac 1 2})^\ell
     = \begin{cases}
        1, & \ell = 1,
        \\
        0, & \ell \ne 1,
    \end{cases}
    && \forall 0\le k\le N-1,0\le\ell\le K-1,
     \\
    & \mathcal{D}^{k+\frac 1 2}_j = 0,
    && \text{for } k\le j- \frac K 2 \text{ or } k \ge j+ \frac K 2 +1.
\end{align}
\end{subequations}
For convenience, we also note such mimetic operators $\mathcal{G}(L, N)$ and $\mathcal{D}(L, N)$, where $ L$ and $ N$ are the region length and number of mesh cells.

\begin{remark}
    Since dealing with problems with periodic boundary conditions, in the one-dimensional case, all indices are considered to be $N$-periodic, such as
    \begin{align*}
    & u_h^j=u_h^{j+nN}, 
    && \mathscr{A}^{j+nN+\frac 1 2}_{k+mN} = \mathscr{A}^{j+\frac 1 2}_{k},
    && \ldots
    && \forall j,k,m,n\in\mathbb Z.
    \end{align*}
\end{remark}

In the following lemma, we prove the well-definedness of mimetic operators $\mathcal G$ and $\mathcal D$, and show their structure. Also, the structure of $\mathcal G$ and $\mathcal D$ in the 2nd, 4th and 6th order is shown in Appendix \ref{appendix.1}.

\begin{lemma}\label{lem.welldef.1D.GD}
    There exists a unique pair of operators $(\mathcal{G}, \mathcal{D})$ that satisfy the definition \eqref{eq.DefOfMDOperator}. Furthermore, the two operators have the structure
    \begin{equation} \label{eq.lem2.1.conclu}
        \mathcal{D}_j^{k+\frac 1 2} = -\mathcal{G}_{k+\frac 1 2}^j 
        = \alpha_{j-k},
    \end{equation}
    where 
    \begin{equation} \label{eq.def.alphaOfGD}
    \alpha_\ell = \left\{ \begin{aligned}
        & \frac{(-1)^{\ell+1} 2^{-K} (K-1)!!^2}{(\ell-\frac 1 2)^2 (\ell+\frac K 2-1)! (\frac K 2-\ell)!} \frac 1 h,
        && \ell = j-k \in \left[1-\frac K 2, \frac K 2\right], \\
        & 0,
        && \mathrm{others}.
    \end{aligned} \right.
    \end{equation}
\end{lemma}

\begin{proof}
From the definition \eqref{eq.DefOfMDOperator} we can see that: for each line $k$, all nonzero components of $\mathcal{G}$ and $\mathcal{D}$ in the line $k$ satisfy that 
\begin{subequations}\label{eq.pflem.strucGD.mateq}
\begin{align}
    \begin{bmatrix}
        1 & \cdots & 1 \\
        x_{k-\frac K 2+\frac 1 2} - x_k & \cdots & x_{k+\frac K 2-\frac 1 2} - x_k \\
        \vdots & \ddots & \vdots \\
        \left( x_{k-\frac K 2+\frac 1 2} - x_k \right)^{K-1} & \cdots & \left( x_{k+\frac K 2-\frac 1 2} - x_k \right)^{K-1} \\
    \end{bmatrix}
    \begin{bmatrix}
        \mathcal{G}^{k}_{k-\frac K 2+\frac 1 2} \\ \vdots \\ \mathcal{G}^k_{k+\frac K 2-\frac 1 2}
    \end{bmatrix}
    & =
    \begin{bmatrix}
        0 \\ 1 \\ 0 \\ \vdots 
    \end{bmatrix}
    ,
    \\
    \begin{bmatrix}
        1  & \cdots & 1 \\
        x_{k-\frac K 2+1} - x_{k+\frac 1 2} & \cdots & x_{k+\frac K 2} - x_{k+\frac 1 2} \\
        \vdots  & \ddots & \vdots \\
        \left(x_{k-\frac K 2+1} - x_{k+\frac 1 2}\right)^{K-1}  & \cdots & \left(x_{k+\frac K 2} - x_{k+\frac 1 2}\right)^{K-1}
    \end{bmatrix}
    \begin{bmatrix}
        \mathcal{D}^{k+\frac 1 2}_{k-\frac K 2+1} \\ \vdots \\ \mathcal{D}^{k+\frac 1 2}_{k+\frac K 2}
    \end{bmatrix}
    & =
    \begin{bmatrix}
        0 \\ 1 \\ 0 \\ \vdots 
    \end{bmatrix}
    .
\end{align}
\end{subequations}
Both left matrices in \eqref{eq.pflem.strucGD.mateq} are $K\times K$ Vandermonde matrices with no repeated columns. From the theory of Vandermonde's matrix (see \cite{MR2978290} for details), both equations in \eqref{eq.pflem.strucGD.mateq} exist unique solutions
\begin{align*}
    & \mathcal{G}^k_{j+\frac 1 2} 
    = \prod_{\substack{k-\frac K 2\le\ell\le k+\frac K 2-1 \\ \ell\ne j}} \frac{x_{\ell+\frac 1 2} - x_k}{x_{j+\frac 1 2} - x_{\ell+\frac 1 2}} 
    \sum_{\substack{k-\frac K 2 \le\ell\le k+\frac K 2-1 \\ \ell\ne j}}\frac{1}{x_{\ell+\frac 1 2} - x_k} ,
    &&
        \forall k-\frac K 2\le j\le k+\frac K 2-1.
    \\
        & \mathcal{D}_j^{k+\frac 1 2} 
    = \prod_{\substack{k-\frac K 2+1\le\ell\le k+\frac K 2 \\ \ell\ne j}}\frac{x_\ell - x_{k+\frac 1 2}}{x_j-x_\ell} 
    \sum_{\substack{k-\frac K 2+1\le\ell\le k+\frac K 2 \\ \ell\ne j}}\frac{1}{x_\ell - x_{k+\frac 1 2}} ,
    &&
        \forall k-\frac K 2+1\le j\le k+\frac K 2, 
\end{align*}
Since $x_j = jh$ for any $j$ and $x_{k+\frac 1 2} = (k+\frac 1 2)h$ for any $k$, we know that
\begin{align*}
    & \mathcal{G}^j_{k+\frac 1 2} = \frac{(-1)^{\ell} 2^{-K} (K-1)!!^2}{(\ell-\frac 1 2)^2 (\ell+\frac K 2-1)! (\frac K 2-\ell)!} \frac 1 h = -\alpha_\ell,
    \\
    & 
    \mathcal{D}_j^{k+\frac 1 2} = \frac{(-1)^{\ell+1} 2^{-K} (K-1)!!^2}{(\ell-\frac 1 2)^2 (\ell+\frac K 2-1)! (\frac K 2-\ell)!} \frac 1 h = \alpha_\ell,
    \\
    & 
    \mathcal{D}_j^{k+\frac 1 2} = - \mathcal{G}^j_{k+\frac 1 2},
\end{align*}
for any $k-\frac K 2+1\le j\le k+\frac K 2$, where $\ell = j-k$. 

For those $j\le k-\frac K 2$ or $j\ge k+\frac K 2+1$, from (\ref{eq.DefOfMDOperator}b) and (\ref{eq.DefOfMDOperator}d) we have 
$$
\mathcal{D}_j^{k+\frac 1 2} = -\mathcal{G}^j_{k+\frac 1 2} = 0.
$$ 
Therefore, the conclusion \eqref{eq.lem2.1.conclu} holds.
\end{proof}

\begin{remark}
Particularly, we note the second-order mimetic operators ($K=2$) using the following notations:
\begin{align*}
    & \mathsf G : \mathcal C \to \mathcal N,
    && \mathsf D : \mathcal N \to \mathcal C.
\end{align*}
From Lemma \ref{lem.welldef.1D.GD}, they have the following structure:
\begin{align}\label{eq.def.GD.ord2}
    & \mathsf G = 
    \frac{1}{h}\begin{bmatrix}
        1 & & & & -1\\
        -1 & 1 \\
        & -1 & 1 \\
        & & \ddots & \ddots \\
        & & & -1 & 1 
    \end{bmatrix}_{N\times N},
    && \mathsf D = 
    \frac{1}{h}\begin{bmatrix}
        -1 & 1 \\
        & -1 & 1 \\
        & & \ddots & \ddots \\
        & & & -1 & 1 \\
        1 & & & & -1 
    \end{bmatrix}_{N\times N}.
\end{align}
We also show these two second-order mimetic operators in the form of components:
\begin{align*}
    & \mathsf G u_h^j = \frac{u_h^{j+\frac 1 2} - u_h^{j-\frac 1 2}}{h},
    && \mathsf D v_h^{j+\frac 1 2} = \frac{v_h^{j+1} - v_h^j}{h},
    && \forall 0\le j\le N-1.
\end{align*}
\end{remark}

From Lemma \ref{lem.welldef.1D.GD}, we can naturally get the following corollary of the duality result. We omit the proof since it is trivial.

\begin{corollary} \label{cor.1D.duality}
    The mimetic operators defined in \eqref{eq.DefOfMDOperator} and \eqref{eq.def.GD.ord2} satisfy that $\mathcal D = -\mathcal G^T$ and $\mathsf D = -\mathsf G^T$.
\end{corollary}

\subsection{The mimetic operators in multi-dimensions}

We consider the MD method for problems in multi-dimensions. We take the three-dimensional (3D) problems and operators as an example. Two-dimensional (2D) or other high-dimensional problems and methods are similar.

We still consider differential equations on the cube domain
$$
\Omega = \left[ 0,L_x \right] \times \left[ 0,L_y \right] \times \left[ 0,L_z \right]
$$
with periodic boundary conditions, where $L_x,L_y,L_z\in\R$ are the geometric sizes of the domain. We still discretize the problems using the uniform mesh
\begin{align*}
\mathcal T_h = \Big\{ 
[x_i,x_{i+1}]\times[y_j, y_{j+1}]\times[z_k,z_{k+1}] \ \Big|\ 
0\le i<N_x,0\le j<N_y,0\le k<N_z 
\Big\},
\end{align*}
where 
\begin{align*}
    & x_i = ih_x,
    && y_j = jh_y,
    && z_k = kh_z
\end{align*}
are the mesh nodes of direction $x$, $y$ and $z$; 
\begin{align*}
    & h_x = \frac{L_x}{N_x},
    && h_y = \frac{L_y}{N_y},
    && h_z = \frac{L_z}{N_z},
    && h = \max\left\{ h_x,h_y,h_z \right\},
    && \bar h = \left( h_x h_y h_z \right)^{\frac 1 3}
\end{align*}
are the mesh sizes. Also, we note the dual mesh nodes
\begin{align*}
    & x_{i+\frac 1 2} = \frac{x_i+x_{i+1}}{2},
    && y_{j+\frac 1 2} = \frac{y_j+y_{j+1}}{2},
     && z_{k+\frac 1 2} = \frac{z_k+z_{k+1}}{2}.
\end{align*}

\begin{figure}[htb]
\centering
\includegraphics[]{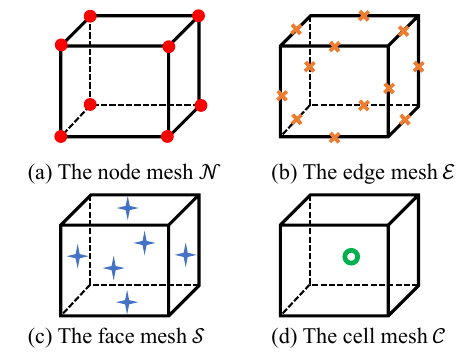}
\caption{The figure showing the DOFs distribution of the 3D discrete spaces $\mathcal{N}$, $\mathcal E$, $\mathcal S$ and $\mathcal C$ in one cell.}
\label{fig.mesh.dof3d}
\end{figure}

The discrete spaces $\mathcal{N,E,S}$ and $\mathcal C$ stand for \textit{Nodes}, \textit{Edges}, \textit{Faces} and \textit{Cells} DOFs of each cells respectively are defined as follow:
\begin{align*}
    \mathcal N & = \mathcal N_x\otimes \mathcal N_y \otimes \mathcal N_z, \\
    \mathcal E & = \left( \mathcal C_x \otimes \mathcal N_y \otimes \mathcal N_z \right) \oplus \left( \mathcal N_x \otimes \mathcal C_y \otimes \mathcal N_z \right) \oplus \left( \mathcal N_x\otimes \mathcal N_y\otimes \mathcal C_z  \right), \\
    \mathcal S & = \left( \mathcal N_x\otimes\mathcal C_y\otimes\mathcal C_z \right) \oplus \left( \mathcal C_x \otimes \mathcal N_y \otimes \mathcal C_z  \right) \oplus \left( \mathcal C_x \otimes \mathcal C_y \otimes \mathcal N_z  \right), \\
    \mathcal C & = \mathcal C_x \otimes\mathcal C_y \otimes \mathcal C_z,
\end{align*}
where the 1D discrete spaces 
\begin{align*}
      \mathcal N_x & = \mathcal N(L_x,N_x),
    & \mathcal N_y & = \mathcal N(L_y,N_y),
    & \mathcal N_z & = \mathcal N(L_z,N_z),
    \\
      \mathcal C_x & = \mathcal C(L_x,N_x),
    & \mathcal C_y & = \mathcal C(L_y,N_y),
    & \mathcal C_z & = \mathcal C(L_z,N_z)
\end{align*}
stand for the discrete space of 1D, defined in \eqref{eq.def.space.1D}. The degrees of freedom (DOFs) distribution of those discrete spaces is shown in Figure \ref{fig.mesh.dof3d}.

\begin{remark}
    Still, only periodic boundary problems are considered in our work. Therefore, in the multi-dimensional case, indices of all directions are considered to be periodic with a period of the segment, each direction $N_x, N_y, N_z$ respectively, such as
    \begin{align*}
    & u_h^{(i+pN_x)(j+qN_y)(k+rN_z)} = u_h^{ijk},
    & \mathscr A_{(i+pN_x)(j+qN_y)(k+rN_z)}^{(i+pN_x+\frac 1 2)(j+qN_y)(k+rN_z)} = \mathscr A_{ijk}^{(i+\frac 1 2)jk},
    & \ldots
    & \forall i,j,k,p,q,r\in\mathbb Z.
    \end{align*}
\end{remark}

On those discrete spaces, we introduce the $ K$th-order MD operators between discrete spaces as follows, mimicking the differential operators $\nabla$, $\operatorname{\mathbf{curl}}$ and $\operatorname{div}$ respectively:
\begin{subequations}\label{eq.defMDoperator.3d}
\begin{align}
    \nabla_h & : \mathcal C \to \mathcal S, 
    & \nabla_h & = \begin{bmatrix}
        \mathcal G_x \otimes I_y \otimes I_z \\
        I_x \otimes \mathcal G_y \otimes I_z \\
        I_x \otimes I_y \otimes \mathcal G_z
    \end{bmatrix},
    \\
    \operatorname{\mathbf{curl}}_h & : \mathcal S \to \mathcal E,
    & \operatorname{\mathbf{curl}}_h & = \begin{bmatrix}
        \mathcal O & I_x \otimes I^y \otimes \mathcal G_z & - I_x \otimes \mathcal G_y \otimes I^z \\
        - I^x \otimes I_y \otimes \mathcal G_z & \mathcal O & \mathcal G_x \otimes I_y \otimes I^z \\
        I^x \otimes \mathcal G_y \otimes I_z & -\mathcal G_x \otimes I^y \otimes I_z & \mathcal O
    \end{bmatrix},
    \\
    \operatorname{div}_h & : \mathcal E \to \mathcal N,
    & \operatorname{div}_h & = \begin{bmatrix}
        \mathcal G_x \otimes I^y \otimes I^z
        & I^x \otimes \mathcal G_y \otimes I^z 
        & I^x \otimes I^y \otimes \mathcal G_z
    \end{bmatrix},
    \\
    \nabla^h & : \mathcal N\to\mathcal E,
    & \nabla^h & = \begin{bmatrix}
        \mathcal D_x \otimes I^y \otimes I^z \\
        I^x \otimes \mathcal D_y \otimes I^z \\
        I^x \otimes I^y \otimes \mathcal D_z
    \end{bmatrix},
    \\
    \operatorname{\mathbf{curl}}^h & : \mathcal E\to\mathcal S,
    & \operatorname{\mathbf{curl}}^h & = \begin{bmatrix}
        \mathcal O & I^x\otimes I_y\otimes\mathcal D_z & -I^x\otimes\mathcal D_y\otimes I_z \\
        -I_x\otimes I^y\otimes\mathcal D_z & \mathcal O & \mathcal D_x\otimes I^y\otimes I_z \\
        I_x\otimes \mathcal D_y\otimes I^z & -\mathcal D_x\otimes I_y\otimes I^z & \mathcal O
    \end{bmatrix},
    \\
    \operatorname{div}^h & : \mathcal S\to\mathcal C,
    & \operatorname{div}^h & = \begin{bmatrix}
        \mathcal D_x\otimes I_y\otimes I_z 
        & I_x \otimes \mathcal D_y \otimes I_z
        & I_x \otimes I_y \otimes \mathcal D_z
    \end{bmatrix},
\end{align}
\end{subequations}
where the mimetic operators
\begin{align*}
    \mathcal G_x & = \mathcal G(L_x,N_x),
    & \mathcal G_y & = \mathcal G(L_y,N_y),
    & \mathcal G_z & = \mathcal G(L_z,N_z),
    \\
    \mathcal D_x & = \mathcal D(L_x,N_x),
    & \mathcal D_y & = \mathcal D(L_y, N_y),
    & \mathcal D_z & = \mathcal D(L_z,N_z)
\end{align*}
are $K$th order one-dimensional MD operators defined in \eqref{eq.DefOfMDOperator}. Operators $I_x, I_y, I_z, I^x, I^y$ and $I^z$ are identity operators on spaces $\mathcal C_x$, $\mathcal C_y$, $\mathcal C_z$, $\mathcal N_x$, $\mathcal N_y$ and $\mathcal N_z$ respectively.

Similar to the 1D case, we also note the MD operators of the second order as 
\begin{align}
    \notag 
    \nabla_h^{(2)} & : \mathcal C \to \mathcal S,
    & \operatorname{\mathbf{curl}}_h^{(2)} & : \mathcal S \to \mathcal E,
    & \operatorname{div}_h^{(2)} & : \mathcal E \to \mathcal N,
    \\
    \nabla^h_{(2)} & : \mathcal N \to \mathcal E,
    & \operatorname{\mathbf{curl}}^h_{(2)} & : \mathcal E \to \mathcal S,
    & \operatorname{div}^h_{(2)} & : \mathcal S \to \mathcal C.
\end{align}
The definitions of these second-order mimetic operators are similar to corresponding high-order operators in \eqref{eq.defMDoperator.3d} respectively, with just one-dimensional mimetic operators changed into the second-order version.

\begin{remark}
The present work concentrates on periodic boundary conditions, both in the formulation and in the analytical framework. For other boundary conditions, numerical schemes that preserve the exactness of the de Rham complex can also be constructed; see, for example, \cite{WangAcousticMD}. In the mimetic discretization literature, classical Castillo-Grone MD methods \cite{CastilloGrone2003} design mimetic operators to handle various boundary conditions such as Dirichlet and Neumann conditions. In \cite{MR3733396} and \cite{CORBINO2020112326}, high-dimensional mimetic operators are built via tensor products of one-dimensional mimetic operators. The main difference between classical Castillo-Grone MD methods \cite{CastilloGrone2003} and our MD operators lies in the treatment of boundaries: the boundary closures and boundary stencils are different. Although the two types of mimetic operators share similar fundamental properties, Castillo-Grone's large boundary stencils make theoretical analysis more difficult.
\end{remark}

\section{The properties of mimetic operators}
\label{se:md-p}
In this section, we propose some properties and estimates of mimetic operators for the preparation of the error analysis framework.

\subsection{The discrete norms}

We consider problems with periodic boundary conditions on the boundary $\partial\Omega$. In this paper, $H^k(\Omega)$ and $W^{k,\infty}(\Omega)$ denote the $k$-th Sobolev spaces in the Lebesgue spaces $L^2$ and $L^\infty$ respectively, under periodic boundary conditions, which differ from the classical Sobolev spaces. These spaces are equipped with the standard seminorms $|\cdot|_{H^k(\Omega)}$, $|\cdot|_{W^{k,\infty}(\Omega)}$, as well as the standard norms $\|\cdot\|_{H^k(\Omega)}$, $\|\cdot\|_{W^{k,\infty}(\Omega)}$.
The space $\bm H(\mathbf{curl},\Omega)$ denotes the curl-type Sobolev space, with tangent-direction periodic boundary conditions. The space  $\bm H(\operatorname{div},\Omega)$ denotes the divergence-type Sobolev space, with normal-direction periodic boundary conditions. The space $L^2(\Omega)$  is the standard   $L^2(\Omega)$ space, and $\|\cdot\|_{L^2(\Omega)}$ denotes the usual $L^2$ norm, applicable to scalar, vector, or tensor-valued functions.

For those 1D problems, we use the discrete norms $\|\cdot\|_{0,h}$ in the spaces $\mathcal N$ and $\mathcal C$. The definitions of these norms are shown as follows:
\begin{subequations}\label{eq.1D.norm}
    \begin{align}
        & \|u_h\|_{0,h} = \left( h \sum_{j=0}^{N-1}\left|u_h^j\right|^2 \right)^{\frac 1 2},
        && \forall u_h\in\mathcal N,
        \\
        & \|v_h\|_{0,h} = \left( h \sum_{j=0}^{N-1}\left|v_h^{j+\frac 1 2}\right|^2 \right)^{\frac 1 2},
        && \forall v_h\in\mathcal C.
    \end{align}
\end{subequations}
For those 3D problems, we use the discrete norms $\|\cdot\|_{0,h}$ in the spaces $\mathcal N$, $\mathcal E$, $\mathcal S$ and $\mathcal C$. The definitions of these norms are shown as follows:
{\small\begin{subequations}
    \begin{align}
    \|u_h\|_{0,h} & = \bar h^{\frac 3 2} \left( \sum_{ijk} \left| u_h^{ijk} \right|^2 \right)^{\frac 1 2},
    && \forall u_h\in\mathcal N,
    \\
    \|\bm v_h\|_{0,h} & = \bar h^{\frac 3 2} \left( \sum_{(i+\frac 1 2)jk} \left|\bm v_{hx}^{(i+\frac 1 2)jk}\right|^2 + \sum_{i(j+\frac 1 2)k}\left|\bm v_{hy}^{i(j+\frac 1 2)k}\right|^2 + \sum_{ij(k+\frac 1 2)}\left|\bm v_{hz}^{ij(k+\frac 1 2)}\right|^2 \right)^{\frac 1 2},
    && \forall \bm v_h\in\mathcal E,
    \\
    \notag
    \|\bm p_h\|_{0,h} & = \bar h^{\frac 3 2} \Bigg( \sum_{i(j+\frac 1 2)(k+\frac 1 2)} \left|\bm p_{hx}^{i(j+\frac 1 2)(k+\frac 1 2)}\right|^2 
    + \sum_{(i+\frac 1 2)j(k+\frac 1 2)}\left|\bm p_{hy}^{(i+\frac 1 2)j(k+\frac 1 2)}\right|^2 
    \\
    & \quad + \sum_{(i+\frac 1 2)(j+\frac 1 2)k}\left|\bm p_{hz}^{(i+\frac 1 2)(j+\frac 1 2)k}\right|^2 \Bigg),
    && \forall \bm p_h\in\mathcal S,
    \\
    \| q_h \|_{0,h} & = \bar h^{\frac 3 2} \left( \sum_{(i+\frac 1 2)(j+\frac 1 2)(k+\frac 1 2)} \left| q_h^{(i+\frac 1 2)(j+\frac 1 2)(k+\frac 1 2)} \right|^2 \right)^{\frac 1 2},
    && \forall q_h\in\mathcal C,
    \end{align}
\end{subequations}}
The operator norms $\|\cdot\|_h$ of all operators between discrete spaces are the operator norms induced from the corresponding vector norms $\|\cdot\|_{0,h}$, defined by
\begin{align*}
    & \|\mathcal A\|_h = \sup_{u_h\ne 0} \frac{\|\mathcal A u_h\|_{0,h}}{\|u_h\|_{0,h}},
    && \text{for any operator } \mathcal A.
\end{align*}

\subsection{The duality of mimetic operators}

We show the duality results of mimetic operators. We have shown in Lemma \ref{lem.welldef.1D.GD} and Corollary \ref{cor.1D.duality} that the 1D mimetic operators have the following duality:
\begin{align*}
& \mathcal D = - \mathcal G^T,
&& \mathsf D = - \mathsf G^T.
\end{align*}
The 3D mimetic operators have a similar duality property:

\begin{lemma}
    The following equations hold:
    \begin{align*}
        \operatorname{div}^h & = -\nabla_h^T,
        & \operatorname{\mathbf{curl}}^h & = \operatorname{\mathbf{curl}}_h^T,
        & \nabla^h & = - \operatorname{div}_h^T,
        \\
        \operatorname{div}^h_{(2)} & = - \left( \nabla_h^{(2)} \right)^T,
        & \operatorname{\mathbf{curl}}^h_{(2)} & = \left( \operatorname{\mathbf{curl}}_h^{(2)} \right)^T,
        & \nabla^h_{(2)} & = - \left( \operatorname{div}_h^{(2)} \right)^T.
    \end{align*}
\end{lemma}
\begin{proof}
    First we prove that $\operatorname{div}^h = -\nabla_h^T$:
    \begin{align*}
        -\nabla_h^T
        \ & = - \begin{bmatrix}
            \mathcal{G}_x\otimes I_y \otimes I_z \\ I_x\otimes\mathcal{G}_y\otimes I_z \\ I_x \otimes I_y \otimes \mathcal{G}_z 
        \end{bmatrix}^T
        = -\begin{bmatrix}
            (\mathcal{G}_x\otimes I_y \otimes I_z)^T & (I_x\otimes\mathcal{G}_y\otimes I_z)^T & (I_x\otimes I_y\otimes \mathcal{G}_z)
        \end{bmatrix}
        \\
        & = \begin{bmatrix}
            -\mathcal{G}_x^T \otimes I_y \otimes I_z & -I_x\otimes\mathcal{G}_y^T\otimes I_z & -I_x\otimes I_y\otimes\mathcal{G}_z^T
        \end{bmatrix}
        \\ 
        & = \begin{bmatrix}
            \mathcal{D}_x\otimes I_y\otimes I_z & I_x\otimes\mathcal{D}_y\otimes I_z & I_x\otimes I_y\otimes \mathcal{D}_z
        \end{bmatrix} 
        \\ 
        & = \operatorname{div}^h.
    \end{align*}
    The other five equations can be proven similarly.
\end{proof}

\subsection{Coercivity: discrete Poincar\'e's inequalities}

The Poincar\'e's inequalities (see \cite{MR1625845}), like
\begin{align}
	\notag
	& \| u \|_{L^2(\Omega)} \le C \left( \|\nabla u\|_{L^2(\Omega)} + \|u\|_{L^2(\partial\Omega)} \right),
	&& \forall u\in H^1(\Omega),
	\\
	& \|u-\overline{u}\|_{L^2(\Omega)} \le C \|\nabla u\|_{L^2(\Omega)},
	&& \forall u\in H^1(\Omega),\ \overline{u} = \frac{1}{|\Omega|} \int_\Omega u\ dx,
	\label{eq.poincare}
\end{align}
provides the coercivity of elliptic bilinear forms, leading to the well-posedness of some types of elliptic PDEs. Poincar\'e's inequality shows that a function $u$ can be bounded by its derivative, ignoring some extra boundary or average terms. In this part, we show similar estimates, showing how the mimetic derivative ($\mathsf G u_h$ in the 1D case, and $\nabla_h^{(2)} u_h$ in the high-dimensional case) bounds the discrete function $u_h$ itself. The discrete Poincar\'e's estimate is a powerful tool, which will be used in the error analysis.

\subsubsection{The discrete Poincar\'e's inequality in 1D}

First, we propose the discrete Poincar\'e's estimate in the 1D case.

\begin{lemma}\label{lem.poincare}
	There exists a constant $C_{\mathsf G} > 0$ independent with $h$ such that
	\begin{align*}
    		& \left\| u_h - \overline{u}_h \bm{1} \right\|_{0,h} \le C_{\mathsf G} \|\mathsf G u_h\|_{0,h} ,
    		&& \forall u_h\in\mathcal C,
    	\end{align*}
    	where $\overline{u}_h = \frac{1}{N}\sum_{j=0}^{N-1} u_h^{j+\frac 1 2}$ is the average of $u_h$ and $\bm 1\in\mathcal C$ is the constant $1$-vector with every component $1$.
\end{lemma}

\begin{proof}
	For any index $0 \le j,k \le N-1$ we have
	\begin{align*}
		\left| u_h^{j+\frac 1 2} - u_h^{k+\frac 1 2} \right|
		& = \left| \sum_{\ell = j+1}^k h \mathsf G u_h^\ell \right|
		\le \sum_{\ell = j+1}^k h \left| \mathsf G u_h^\ell \right|
		\le \sum_{\ell = 0}^{N-1} h \left| \mathsf G u_h^\ell \right|
		\\
		& \le h \left( N \sum_{\ell=0}^{N-1} \left| \mathsf G u_h^\ell \right|^2 \right)^{\frac 1 2}
		= \left( L h \sum_{\ell=0}^{N-1} \left| \mathsf G u_h^\ell \right|^2 \right)^{\frac 1 2}
		= L^{\frac 1 2} \left\| \mathsf G u_h \right\|_{0,h}.
           	\end{align*}
	On the other hand, we can estimate that for any index $0\le j\le N-1$,
	\begin{align*}
		\left| u_h^{j+\frac 1 2} - \overline u_h \right| 
		& = \left|  u_h^{j+\frac 1 2} - \frac{1}{N} \sum_{k=0}^{N-1} u_h^{k+\frac 1 2} \right|
		= \left| \frac{1}{N} \sum_{k=0}^{N-1} \left( u_h^{j+\frac 1 2} - u_h^{k+\frac 1 2} \right) \right|
		\\
		& 
		\le \frac{1}{N} \sum_{k=0}^{N-1} \left| u_h^{j+\frac 1 2} - u_h^{k+\frac 1 2} \right|
		\le L^{\frac 1 2} \left\| \mathsf G u_h \right\|_{0,h}.
	\end{align*}
	Therefore,
	$$
	\left\| u_h - \overline{u}_h \bm{1} \right\|_{0,h} 
	= \left(\sum_{j=0}^{N-1} h \left| u_h^{j+\frac 1 2} - \overline u_h \right|^2 \right)^{\frac 1 2}
	\le L \left\| \mathsf G u_h \right\|_{0,h}.
	$$
	This has become the result we need.
\end{proof}

\subsubsection{The discrete Poincar\'e's inequality in 3D}

Similar to the 1D case, we have the following Poincar\'e-type estimates in the 3D case.

\begin{lemma} \label{lem.poincare.3d}
	There exists a constant $C_{\mathsf{grad}}$ such that
	\begin{align*}
		\left\| u_h - \overline u_h \bm 1_{\mathcal C} \right\|_{0,h} \le C_{\mathsf{grad}} \left\| \nabla_h^{(2)} u_h \right\|_{0,h},
		&& \forall u_h\in\mathcal C,
	\end{align*}
	where $\overline u_h = \frac{1}{N_x N_y N_z}\sum_{jkl} u_h^{(j+\frac 1 2)(k+\frac 1 2)(l+\frac 1 2)}$ is the average of $u_h$ and $\bm 1_\mathcal C \in \mathcal C$ is the constant $1$-vector with every component $1$. 
\end{lemma}

\begin{proof}
	For any indices $0\le i,l\le N_x-1$, $0\le j,m\le N_y-1$, $0\le k,n\le N_z-1$, we have
	\begin{align*}
		& u_h^{(i+\frac 1 2)(j+\frac 1 2)(k+\frac 1 2)} - u_h^{(l+\frac 1 2)(m+\frac 1 2)(n+\frac 1 2)}
		\\
		= & \ u_h^{(i+\frac 1 2)(j+\frac 1 2)(k+\frac 1 2)} - u_h^{(l+\frac 1 2)(j+\frac 1 2)(k+\frac 1 2)} 
		+ u_h^{(l+\frac 1 2)(j+\frac 1 2)(k+\frac 1 2)} - u_h^{(l+\frac 1 2)(m+\frac 1 2)(k+\frac 1 2)} 
		\\
		& + u_h^{(l+\frac 1 2)(m+\frac 1 2)(k+\frac 1 2)} - u_h^{(l+\frac 1 2)(m+\frac 1 2)(n+\frac 1 2)}
		\\
		\le & \sum_{\xi = i + 1}^l h_x \nabla_h^{(2)} u_{hx}^{\xi(j+\frac 1 2)(k+\frac 1 2)}
		+ \sum_{\xi = j+1}^m h_y \nabla_h^{(2)} u_{hy}^{(l+\frac 1 2)(\xi+\frac 1 2)(k+\frac 1 2)}
		+ \sum_{\xi = k+1}^n h_z \nabla_h^{(2)} u_{hz}^{(l+\frac 1 2)(m+\frac 1 2)(\xi+\frac 1 2)}.
	\end{align*}
	Therefore,
	\begin{align*}
		& \left| u_h^{(i+\frac 1 2)(j+\frac 1 2)(k+\frac 1 2)} - u_h^{(l+\frac 1 2)(m+\frac 1 2)(n+\frac 1 2)} \right|
		\\
		\le & \sum_{\xi = i + 1}^l h_x \left| \nabla_h^{(2)} u_{hx}^{\xi(j+\frac 1 2)(k+\frac 1 2)} \right|
		+ \sum_{\xi = j+1}^m h_y \left| \nabla_h^{(2)} u_{hy}^{(l+\frac 1 2)(\xi+\frac 1 2)(k+\frac 1 2)} \right|
		+ \sum_{\xi = k+1}^n h_z \left| \nabla_h^{(2)} u_{hz}^{(l+\frac 1 2)(m+\frac 1 2)(\xi+\frac 1 2)} \right|
		\\
		\le & \sum_{\xi = 0}^{N_x-1} h_x \left| \nabla_h^{(2)} u_{hx}^{\xi(j+\frac 1 2)(k+\frac 1 2)} \right|
		+ \sum_{\xi = 0}^{N_y-1} h_y \left| \nabla_h^{(2)} u_{hy}^{(l+\frac 1 2)(\xi+\frac 1 2)(k+\frac 1 2)} \right|
		+ \sum_{\xi = 0}^{N_z-1} h_z \left| \nabla_h^{(2)} u_{hz}^{(l+\frac 1 2)(m+\frac 1 2)(\xi+\frac 1 2)} \right|
		\\
		\le & \left(N_x^2 h_x^2 + N_y^2 h_y^2 + N_z^2 h_z^2\right)^{\frac 1 2} \Bigg( 
		\frac{1}{N_x} \sum_{\xi = 0}^{N_x-1} \left| \nabla_h^{(2)} u_{hx}^{\xi(j+\frac 1 2)(k+\frac 1 2)} \right|^2
		+ \frac{1}{N_y} \sum_{\xi = 0}^{N_y-1} \left| \nabla_h^{(2)} u_{hy}^{(l+\frac 1 2)(\xi+\frac 1 2)(k+\frac 1 2)} \right|^2
		\\
		&
		+ \frac{1}{N_z} \sum_{\xi = 0}^{N_z-1} \left| \nabla_h^{(2)} u_{hz}^{(l+\frac 1 2)(m+\frac 1 2)(\xi+\frac 1 2)} \right|^2
		\Bigg)^{\frac 1 2}
		\\
		\le & \left(L_x^2 + L_y^2 + L_z^2\right)^{\frac 1 2} \Bigg( 
		\frac{1}{N_x} \sum_{\xi = 0}^{N_x-1} \left| \nabla_h^{(2)} u_{hx}^{\xi(j+\frac 1 2)(k+\frac 1 2)} \right|^2
		+ \frac{1}{N_y} \sum_{\xi = 0}^{N_y-1} \left| \nabla_h^{(2)} u_{hy}^{(l+\frac 1 2)(\xi+\frac 1 2)(k+\frac 1 2)} \right|^2
		\\
		&
		+ \frac{1}{N_z} \sum_{\xi = 0}^{N_z-1} \left| \nabla_h^{(2)} u_{hz}^{(l+\frac 1 2)(m+\frac 1 2)(\xi+\frac 1 2)} \right|^2
		\Bigg)^{\frac 1 2}.
	\end{align*}
	On the other hand, we can estimate that for any indices $(i,j,k)$,
	\begin{align*}
		&
		\left| u_h^{(i+\frac 1 2)(j+\frac 1 2)(k+\frac 1 2)} - \overline u_h \right|
		= \left| u_h^{(i+\frac 1 2)(j+\frac 1 2)(k+\frac 1 2)} - \frac{1}{N_x N_y N_z} \sum_{lmn} u_h^{(l+\frac 1 2)(m+\frac 1 2)(n+\frac 1 2)} \right|
		\\
		\le & \left| \frac{1}{N_x N_y N_z} \sum_{lmn} \left( u_h^{(i+\frac 1 2)(j+\frac 1 2)(k+\frac 1 2)} - u_h^{(l+\frac 1 2)(m+\frac 1 2)(n+\frac 1 2)} \right) \right|
		\\
		\le & \  \frac{1}{N_x N_y N_z} \sum_{lmn} \left| u_h^{(i+\frac 1 2)(j+\frac 1 2)(k+\frac 1 2)} - u_h^{(l+\frac 1 2)(m+\frac 1 2)(n+\frac 1 2)} \right|
		\\
		\le & \left( \frac{1}{N_x N_y N_z} \sum_{lmn} \left| u_h^{(i+\frac 1 2)(j+\frac 1 2)(k+\frac 1 2)} - u_h^{(l+\frac 1 2)(m+\frac 1 2)(n+\frac 1 2)} \right|^2  \right)^{\frac 1 2}
	\end{align*}
	Combining the two estimates above together, we get the following estimate:
	\begin{align*}
		& \left\|u_h - \bar u_h \bm 1_\mathcal C \right\|_{0,h}^2 = h_x h_y h_z \sum_{ijk} \left| u_h^{(i+\frac 1 2)(j+\frac 1 2)(k+\frac 1 2)} - \overline u_h \right|^2
		\\
		\le & \ \frac{h_x h_y h_z}{N_x N_y N_z} \sum_{ijklmn} \left| u_h^{(i+\frac 1 2)(j+\frac 1 2)(k+\frac 1 2)} - u_h^{(l+\frac 1 2)(m+\frac 1 2)(n+\frac 1 2)} \right|^2
		\\
		\le & \ \frac{h_x h_y h_z}{N_x N_y N_z} \left( L_x^2 + L_y^2 + L_z^2 \right) \sum_{ijklmn} \Bigg( 
		\frac{1}{N_x} \sum_{\xi = 0}^{N_x-1} \left| \nabla_h^{(2)} u_{hx}^{\xi(j+\frac 1 2)(k+\frac 1 2)} \right|^2
		\\
		& + \frac{1}{N_y} \sum_{\xi = 0}^{N_y-1} \left| \nabla_h^{(2)} u_{hy}^{(l+\frac 1 2)(\xi+\frac 1 2)(k+\frac 1 2)} \right|^2
		+ \frac{1}{N_z} \sum_{\xi = 0}^{N_z-1} \left| \nabla_h^{(2)} u_{hz}^{(l+\frac 1 2)(m+\frac 1 2)(\xi+\frac 1 2)} \right|^2
		\Bigg)
		\\
		\le & \ \frac{L_x^2 + L_y^2 + L_z^2}{N_x N_y N_z} h_x h_y h_z \Bigg( 
		\frac{1}{N_x} \sum_{ilmn} 1 \sum_{\xi j k} \left| \nabla_h^{(2)} u_{hx}^{\xi(j+\frac 1 2)(k+\frac 1 2)} \right|^2
		\\
		& 
		+ \frac{1}{N_y} \sum_{ijmn} 1 \sum_{l \xi k} \left| \nabla_h^{(2)} u_{hy}^{(l+\frac 1 2)(\xi+\frac 1 2)(k+\frac 1 2)} \right|^2
		+ \frac{1}{N_z} \sum_{ijkn} 1 \sum_{l m \xi} \left| \nabla_h^{(2)} u_{hz}^{(l+\frac 1 2)(m+\frac 1 2)(\xi+\frac 1 2)} \right|^2
		\Bigg)
		\\
		= & \left( L_x^2 + L_y^2 + L_z^2 \right) h_x h_y h_z \Bigg( 
	 	\sum_{\xi j k} \left| \nabla_h^{(2)} u_{hx}^{\xi(j+\frac 1 2)(k+\frac 1 2)} \right|^2
	 	+ \sum_{l \xi k} \left| \nabla_h^{(2)} u_{hy}^{(l+\frac 1 2)(\xi+\frac 1 2)(k+\frac 1 2)} \right|^2
		\\
		& 
		+ \sum_{l m \xi} \left| \nabla_h^{(2)} u_{hz}^{(l+\frac 1 2)(m+\frac 1 2)(\xi+\frac 1 2)} \right|^2
		\Bigg)
		\\
		= & \left( L_x^2 + L_y^2 + L_z^2 \right) \left\| \nabla_h^{(2)} u_h \right\|_{0,h}^2.
	\end{align*}
	Thus, $\left\|u_h - \overline u_h \bm 1_\mathcal C \right\| \le \sqrt{L_x^2 + L_y^2 + L_z^2}  \left\| \nabla_h^{(2)} u_h \right\|_{0,h}$, which is the result we want.
\end{proof}

\section{Mimetic de Rham complex}
\label{se:mdr}
The differential operators between the Sobolev spaces produce the classical de Rham complex of the periodic boundary condition case:
\begin{equation}
    \begin{CD}
        0 @>>> H^1(\Omega)/\mathbb R
        @>{\nabla}>> 
        \bm H(\operatorname{\mathbf{curl}},\Omega)/\mathbb R^3
        @>{\operatorname{\mathbf{curl}}}>>
        \bm H(\operatorname{div},\Omega)/\mathbb R^3
        @>{\operatorname{div}}>>
        L^2(\Omega)/\mathbb R @>>> 0.
    \end{CD}
\end{equation}
The most important property of the de Rham complex is the exactness, listed below without using the quotient spaces:
\begin{align*}
    & \ker\nabla = \mathbb R,
    && \ker \left(\operatorname{\mathbf{curl}}\right) = \operatorname{Im} \nabla \oplus \mathbb R^3,
    && \ker\left(\operatorname{div}\right) = \operatorname{Im} \left(\operatorname{\mathbf{curl}}\right) \oplus \mathbb R^3,
    && L^2(\Omega) = \operatorname{Im} \left(\operatorname{div}\right) \oplus \mathbb R.
\end{align*}
A series of important theoretical results follow from the exactness of the de Rham complex, such as the space decomposition described in \cite{bermudez1995}. Maintaining exactness in numerical methods benefits both the theoretical analysis and structure-preserving properties (see \cite{book.arnold.femec.2018}).

Previous research on mimetic methods has identified several orthogonality results, such as the exactness of second-order mimetic operators in \cite{LIPNIKOV20141163} and the orthogonality of the high-order mimetic operators in \cite{CORBINO2020112326} and \cite{WangAcousticMD}. We formulate mimetic de Rham complexes for the high-order mimetic operators:
\begin{equation*}
    \begin{CD}
        0 @>>> \mathcal C / \mathbb R 
        @>{\nabla_h}>> \mathcal S / \mathbb R^3
        @>{\operatorname{\mathbf{curl}}_h}>> \mathcal E / \mathbb R^3
        @>{\operatorname{div}_h}>> \mathcal N / \mathbb R
        @>>> 0
        \\
        & & @A{\mathbf R_0}AA @A{\bm{\mathsf H}_1 \mathbf R_1}AA @A{\bm{\mathsf H}_2 \mathbf R_2}AA @A{\bm{\mathsf H}_3 \mathbf R_3}AA
        \\
        0 @>>> H^1(\Omega)/\mathbb R
        @>{\nabla}>> 
        \bm H(\operatorname{\mathbf{curl}},\Omega)/\mathbb R^3
        @>{\operatorname{\mathbf{curl}}}>>
        \bm H(\operatorname{div},\Omega)/\mathbb R^3
        @>{\operatorname{div}}>>
        L^2(\Omega)/\mathbb R @>>> 0
        \\
        & & @V{\mathbf R^0}VV @V{\bm{\mathsf H}^1 \mathbf R^1}VV @V{\bm{\mathsf H}^2 \mathbf R^2}VV @V{\bm{\mathsf H}^3 \mathbf R^3}VV
        \\
        0 @>>> \mathcal N / \mathbb R 
        @>{\nabla^h}>> \mathcal E / \mathbb R^3
        @>{\operatorname{\mathbf{curl}}^h}>> \mathcal S / \mathbb R^3
        @>{\operatorname{div}^h}>> \mathcal C / \mathbb R
        @>>> 0.
    \end{CD}
\end{equation*}
All undefined operators in this diagram will be defined in this section. We establish the commutativity of the diagram and the exactness of every line, highlighting the potential of our mimetic approach for structure-preserving high-order computation.

\subsection{Reduction operators}

For those problems in 1D, the reduction operators are defined as follows:
\begin{subequations}\label{eq.1D.proj}
    \begin{align}
        & P_\mathcal N: \Hkp{1} \to\mathcal N ,
        && P_\mathcal N u^j = u(x_j),
        \\
        & Q_\mathcal N:L^2(\Omega)\to\mathcal N,
        && Q_\mathcal N u^j = \frac 1 h \int_{x_{j-\frac 1 2}}^{x_{j+\frac 1 2}}u\ dx,
        \\
        & P_\mathcal C: \Hkp{1} \to\mathcal C ,
        && P_\mathcal C v^{j+\frac 1 2} = v\left(x_{j+\frac 1 2}\right),
        \\
        & Q_\mathcal C: L^2(\Omega)\to\mathcal C ,
        && Q_\mathcal C v^{j+\frac 1 2} = \frac 1 h \int_{x_j}^{x_{j+1}}v\ dx.
    \end{align}
\end{subequations}
where reduction operators $P$ always take the \textit{pointwise values} and reduction operators $Q$ always take the \textit{cell averages}.

For those problems in 3D, the reduction operators are defined as follows:
\begin{subequations}\label{eq.def.proj}
\begin{align}
& \mathbf R_0: H^1(\Omega) \to \mathcal C,
&& \mathbf R_0 u^{(i+\frac 1 2)(j+\frac 1 2)(k+\frac 1 2)} = u\left( x_{i+\frac 1 2}, y_{j+\frac 1 2}, z_{k+\frac 1 2} \right),
\\
\notag
& \mathbf R_1: \bm H(\operatorname{\mathbf{curl}},\Omega) \to \mathcal S,
&& \mathbf R_1 \bm v^{i(j+\frac 1 2)(k+\frac 1 2)}_x = \frac{1}{h_x} \int_{x_{i-\frac 1 2}}^{x_{i+\frac 1 2}}\bm v_x\left( x,y_{j+\frac 1 2},z_{k+\frac 1 2} \right) dx,
\\
\notag &
&& \mathbf R_1 \bm v^{(i+\frac 1 2)j(k+\frac 1 2)}_y = \frac{1}{h_y} \int_{y_{j-\frac 1 2}}^{y_{j+\frac 1 2}} \bm v_y\left( x_{i+\frac 1 2}, y, z_{k+\frac 1 2} \right) dy ,
\\
&
&& \mathbf R_1 \bm v^{(i+\frac 1 2)(j+\frac 1 2)k}_z = \frac{1}{h_z} \int_{z_{k-\frac 1 2}}^{z_{k+\frac 1 2}} \bm v_z\left( x_{i+\frac 1 2}, y_{j+\frac 1 2}, z \right) dz,
\\
\notag
& \mathbf R_2 : \bm H(\operatorname{div},\Omega) \to \mathcal E ,
&& \mathbf R_2 \bm p_x^{(i+\frac 1 2)jk} = \frac{1}{h_y h_z} \int_{y_{j-\frac 1 2}}^{y_{j+\frac 1 2}} dy \int_{z_{k-\frac 1 2}}^{z_{k+\frac 1 2}} \bm p_x\left(x_{i+\frac 1 2},y,z\right)dx,
\\
\notag &
&& \mathbf R_2 \bm p_y^{i(j+\frac 1 2)k} = \frac{1}{h_x h_z} \int_{x_{i-\frac 1 2}}^{x_{i+\frac 1 2}} dx \int_{z_{k-\frac 1 2}}^{z_{k+\frac 1 2}} \bm p_y\left(x,y_{j+\frac 1 2},z\right) dz,
\\
&
&& \mathbf R_2 \bm p_z^{ij(k+\frac 1 2)} = \frac{1}{h_x h_y} \int_{x_{i-\frac 1 2}}^{x_{i+\frac 1 2}} dx \int_{y_{j-\frac 1 2}}^{y_{j+\frac 1 2}} \bm p_z\left(x,y,z_{k+\frac 1 2}\right) dy,
\\
& \mathbf R_3 : L^2(\Omega)\to\mathcal N,
&& \mathbf R_3 q^{ijk} = \frac{1}{h_x h_y h_z}\int_{x_{i-\frac 1 2}}^{x_{i+\frac 1 2}} dx \int_{y_{j-\frac 1 2}}^{y_{j+\frac 1 2}} dy \int_{z_{k-\frac 1 2}}^{z_{k+\frac 1 2}} q(x,y,z)\ dz,
\\
& \mathbf R^0 : H^1(\Omega) \to\mathcal N,
&& \mathbf R^0 u^{ijk} = u\left(x_i,y_j,z_k\right),
\\
\notag
& \mathbf R^1 : \bm H(\operatorname{\mathbf{curl}},\Omega) \to\mathcal E ,
&& \mathbf R^1 \bm v^{(i+\frac 1 2)jk}_x  = \frac{1}{h_x} \int_{x_{i}}^{x_{i+1}}\bm v_x(x,y_j,z_k)\ dx,
\\
\notag
& 
&& \mathbf R^1 \bm v^{i(j+\frac 1 2)k}_y  = \frac{1}{h_y} \int_{y_{j}}^{y_{j+1}}\bm v_y(x_i,y,z_k)\ dy ,
\\
& 
&& \mathbf R^1 \bm v^{ij(k+\frac 1 2)}_z  = \frac{1}{h_z} \int_{z_k}^{z_{k+1}}\bm v_z(x_i,y_j,z)\ dz,
\\
\notag
& \mathbf R^2 : \bm H(\operatorname{div},\Omega) \to\mathcal S 
&& \mathbf R^2 \bm p^{i(j+\frac 1 2)(k+\frac 1 2)}_x  = \frac{1}{h_y h_z} \int_{y_j}^{y_{j+1}} dy \int_{z_k}^{z_{k+1}} \bm p_x(x_i,y,z)\ dz ,
\\
\notag
&
&& \mathbf R^2 \bm p^{(i+\frac 1 2)j(k+\frac 1 2)}_y  = \frac{1}{h_x h_z} \int_{x_i}^{x_{i+1}} dx \int_{z_k}^{z_{k+1}} \bm p_y(x,y_j,z)\ dz ,
\\
&
&& \mathbf R^2 \bm p^{(i+\frac 1 2)(j+\frac 1 2)k}_z  = \frac{1}{h_x h_y} \int_{x_i}^{x_{i+1}} dx \int_{y_j}^{y_{j+1}} \bm p_z(x,y,z_k)\ dy,
\\
& \mathbf R^3 : L^2(\Omega)\to\mathcal C,
&& \mathbf R^3 q^{(i+\frac 1 2)(j+\frac 1 2)(k+\frac 1 2)}  = \frac{1}{h_x h_y h_z} \int_{x_i}^{x_{i+1}} dx \int_{y_j}^{y_{j+1}} dy \int_{z_k}^{z_{k+1}} q(x,y,z)\ dz ,
\end{align}
where reduction operators $\mathbf{R}_j$ and $\mathbf{R}^j$ ($j=0,1,2,3$) take the reductions of pointwise values, line averages of tangent direction, face averages of normal direction, and cell averages respectively. 

For convenience, we also define the point-value reductions on the discrete spaces of edge $\mathcal E$ and face $\mathcal S$:
\begin{align}
    \notag
    \mathcal{P_E} & : \Hkp{1}^3 \to \mathcal E ,
    && \mathcal{P_E} \bm v_x^{(i+\frac 1 2)jk} = \bm v_x\left(x_{i+\frac 1 2},y_j,z_k\right),
    \\
    \notag &
    && \mathcal{P_E} \bm v_y^{i(j+\frac 1 2)k} = \bm v_y \left(x_i,y_{j+\frac 1 2},z_k\right),
    \\
    &
    && \mathcal{P_E}\bm v_z^{ij(k+\frac 1 2)} = \bm v_z \left(x_i,y_j,z_{k+\frac 1 2}\right),
    \\
    \notag 
    \mathcal{P_S} & : \Hkp{1}^3 \to \mathcal S ,
    && \mathcal{P_S} \bm v_x^{i(j+\frac 1 2)(k+\frac 1 2)} = \bm v_x\left( x_i,y_{j+\frac 1 2},z_{k+\frac 1 2} \right),
    \\
    \notag &
    && \mathcal{P_S} \bm v_y^{(i+\frac 1 2)j(k+\frac 1 2)} = \bm v_y\left(x_{i+\frac 1 2},y_j,z_{k+\frac 1 2}\right),
    \\
    &
    && \mathcal{P_S} \bm v_z^{(i+\frac 1 2)(j+\frac 1 2)k} = \bm v_z \left(x_{i+\frac 1 2},y_{j+\frac 1 2},z_k\right).
\end{align}
\end{subequations}

\subsubsection{The connection between discrete $\ell^2$ norms and continuous $L^2$ norms}

The following lemma shows the connection between discrete $\ell^2$ norms and continuous $L^2$ norms in the one-dimensional case, which we will use frequently without further demonstration.

\begin{lemma}\label{lem.norm.1d}
    In the 1D case, the following estimates about reduction operators hold:
    \begin{subequations}\label{eq.l2L2.1d}
        \begin{align}
        \| Q_\mathcal N u \|_{0,h} & \le \|u\|_{L^2(\Omega)},
        && \forall u\in L^2(\Omega),
        \\
        \| P_\mathcal N u \|_{0,h} & \le 2\left(\|u\|_{L^2(\Omega)} + h |u|_{H^1(\Omega)}\right),
        && \forall u\in \Hkp{1},
        \\
        \| Q_\mathcal C u \|_{0,h} & \le \|u\|_{L^2(\Omega)},
        && \forall u\in L^2(\Omega),
        \\
        \| P_\mathcal C u \|_{0,h} & \le 2\left(\|u\|_{L^2(\Omega)} + h |u|_{H^1(\Omega)}\right),
        && \forall u\in \Hkp{1}.
    \end{align}
    \end{subequations}
\end{lemma}
\begin{proof}
    The proof of (\ref{eq.l2L2.1d}a): For any $u\in L^2(\Omega)$,
    \begin{align*}
        \|Q_\mathcal N u\|_{0,h}^2 
        & = h \sum_{j=0}^{N-1} \left| \frac 1 h \int_{x_{j-\frac 1 2}}^{x_{j+\frac 1 2}} u \ dx \right|^2
        \le \frac 1 h \sum_{j=0}^{N-1} \int_{x_{j-\frac 1 2}}^{x_{j+\frac 1 2}} |u|^2 \ dx \int_{x_{j-\frac 1 2}}^{x_{j+\frac 1 2}} 1\  dx
        \\
        & = \int_\Omega |u|^2\ dx = \|u\|_{L^2(\Omega)}^2.
    \end{align*}
    The proof of (\ref{eq.l2L2.1d}b): For any $u\in H^1(\Omega)$, any index $j$ and $x\in\left[x_{j-\frac 1 2},x_{j+\frac 1 2}\right]$,
    \begin{align*}
        |u(x_j)|^2 
        = \left| u(x) + \int_{x}^{x_j} u'(y)\ dy \right|^2
        \le 2\left(|u(x)|^2 + h\int_{x_{j-\frac 1 2}}^{x_{j+\frac 1 2}}|u'(y)|^2\ dy\right).
    \end{align*}
    Integrating this inequality by the variation $x$ on $\Omega$, we can get (\ref{eq.l2L2.1d}b). The proofs of (\ref{eq.l2L2.1d}c) and (\ref{eq.l2L2.1d}d) are similary with (\ref{eq.l2L2.1d}a) and (\ref{eq.l2L2.1d}b) so we skip them.
\end{proof}

\begin{remark}

It is also possible to derive analogous estimates for the 3D reductions in equation \eqref{eq.def.proj}. However, some higher-order Sobolev norms may be unnecessary. By exploiting the tensor product structure, we can estimate the 3D reductions without requiring a 3D counterpart to Lemma \ref{lem.norm.1d}.

\end{remark}

\subsection{Matrix decomposition technique}

We decompose the matrix of the high-order mimetic operators into the product of the matrix of the corresponding second-order mimetic operators and auxiliary matrices with simple structures. This connection between the second-order and high-order mimetic operators provides useful tools for developing the theory of the high-order mimetic method.

\subsubsection{The matrix decomposition technique in the 1D case}

First, we show the results decomposing the 1D mimetic operators $\mathcal G$ and $\mathcal D$ into a second-order mimetic operators ($\mathsf G$ and $\mathsf D$) and a transition operator ($\mathsf L$ and $\mathsf R$):
\begin{align*}
    & \mathcal G = \mathsf{LG} = \mathsf{GR},
    && \mathcal D = \mathsf{RD} = \mathsf{DL}.
\end{align*}
We list the structure of the transition operators $\mathsf L$ and $\mathsf R$ in the 2nd, 4th and 6th order cases in Appendix \ref{appendix.1}.

Before formally introducing this result, we first show some properties of the components of $\mathcal G$ and $\mathcal D$, which is the series $\{\alpha_\ell\}$ defined in \eqref{eq.def.alphaOfGD}. The proof of Lemma \ref{lem.prop.alpha.m} is shown in Appendix \ref{appendix.lem.pf}.

\begin{lemma} \label{lem.prop.alpha.m}
    Let $\{\alpha_\ell\}_{-\frac K 2 + 1 \le \ell \le \frac K 2}$ be the series defined in \eqref{eq.def.alphaOfGD}, then the following results hold:
    \begin{enumerate}[label=\rm(\roman*)]
        \item The series $\{\alpha_\ell\}_{-\frac K 2 + 1 \le \ell \le \frac K 2}$ is positive-negative alternative; and $\alpha_k = - \alpha_{-k+1}$ for any $k$;
        \item $|\alpha_k| > |\alpha_{k-1}|$ for any $k<0$; $|\alpha_k| < |\alpha_{k-1}|$ for any $k>0$; and $0<\alpha_1=-\alpha_0<\frac{2K}{h}$;
        \item Let
        \begin{align} \label{eq.def.of.mk}
            & m_k = -h \sum_{\ell=-\frac K 2 + 1}^k \alpha_\ell,
            && \forall -\frac K 2 + 1 \le k \le \frac K 2 - 1,
        \end{align}
        then the series $\{m_k\}_{-\frac K 2 + 1 \le k \le \frac K 2 - 1}$ is positive-negative alternative, symmetric (i.e. $m_{-k} = m_k$) and $\sum_{k=-\frac K 2 + 1}^{\frac K 2 - 1} m_k = 1$.
        \item When $K\le 66$, there exists constants $C_{m}>0$ independent with $h$ such that
        \begin{equation} \label{eq.m.diag.determine}
        \frac{8K}{3} \ge m_0 \ge C_m + \sum_{\substack{-\frac K 2 + 1 \le j \le \frac K 2 - 1 \\ j\ne 0}} |m_j|.
        \end{equation}
    \end{enumerate}
\end{lemma}

Now, we formally introduce the result of matrix decomposition in the following theorem:

\begin{theorem} \label{thm.decomp.G}
    Assume that $\mathcal G$ and $\mathcal D$ are the $K$th-order mimetic operators, and $\mathsf G$ and $\mathsf D$ are the second-order mimetic operators. Then the following matrix decompositions hold:
    \begin{align*}
    & \mathcal G = \mathsf{LG} = \mathsf{GR},
    && \mathcal D = \mathsf{RD} = \mathsf{DL},
    \end{align*}
    where the transition operators $\mathsf L:\mathcal N \to \mathcal N$ and $\mathsf R: \mathcal C \to \mathcal C$ are defined by
    \begin{align*}
		\mathsf L_j^k = \mathsf R_{j+\frac 1 2}^{k+\frac 1 2} = \begin{cases}
			m_{k-j},
			& k - \frac K 2 + 1 \le j \le k + \frac K 2 - 1,
			\\
			0,
			& \text{others},
		\end{cases}
	\end{align*}
	where $\{m_k\}$ is the series defined in \eqref{eq.def.of.mk}. The operators $\mathsf L$ and $\mathsf R$ are both symmetric. Furthermore, when $K \le 66$, $\mathsf L$ and $\mathsf R$ are both diagonal-determined and $\|\mathsf L\|_h$, $\|\mathsf R\|_h$, $\|\mathsf L^{-1}\|_h$ and $\|\mathsf R^{-1}\|_h$ are all uniformly bounded independent with $h$.
\end{theorem}

\begin{proof}
	First we prove the matrix decomposition $\mathcal G = \mathsf{LG}$. From the structure of $\{\alpha_j\}$ in \eqref{eq.def.alphaOfGD} we can see that $\alpha_k = -\alpha_{-k+1}$, so $\sum_{k=-\frac K 2 +1}^{\frac K 2} \alpha_k = 0$. Therefore we compute that
	\begin{align*}
		(\mathsf{LG})_{j+\frac 1 2}^{k}
		& = \sum_{\ell = k - \frac K 2 + 1}^{k + \frac K 2 - 1} \mathsf L^k_\ell \mathsf G^\ell_{j+\frac 1 2} 
		= \frac{ \mathsf L_j^k - \mathsf L^k_{j+1} }{h}
		\\
		& = \left\{ \begin{aligned}
			& \frac{m_{k-j} - m_{k-j-1}}{h} = -\alpha_{k-j},
			&& k - \frac K 2 + 2 \le j \le k + \frac K 2-1,
			\\
			&\frac{m_{\frac K 2 + 1}}{h} = -\alpha_{k - j},
			&& j = k - \frac K 2 + 1
			\\
			&- \frac{m_{\frac K 2-1}}{h} = -\alpha_{k-j},
			&& j = k + \frac K 2,
			\\
			& 0, 
			&& \text{others}
		\end{aligned} \right.
		\\
		& = \mathcal G^k_{j+\frac 1 2}.
	\end{align*}
	Therefore, $\mathcal G = \mathsf{LG}$. Similarly we can show that $\mathcal G = \mathsf{GR}$ and $\mathcal D = \mathsf{RD} = \mathsf{DL}$. Therefore, the matrix decomposition holds.

    From $m_k = m_{-k}$ it's easy to check that $\mathsf L^T = \mathsf L$ and $\mathsf R^T = \mathsf R$, so $\mathsf L$ and $\mathsf R$ are both symmetric. From \eqref{eq.m.diag.determine} we know that $\mathsf L$ and $\mathsf R$ are both diagonal-determined, then from the Ger\v{s}gorin's Disk Theorem (see \cite{MR2978290}) we know that $\|\mathsf L\|_h$, $\|\mathsf R\|_h$, $\|\mathsf L^{-1}\|_h$ and $\|\mathsf R^{-1}\|_h$ are all uniformly bounded independent with $h$.
\end{proof}

\subsubsection{The 1D commutative diagram}

We show the relationships between mimetic operators and differential operators in the 1D case, describing how the mimetic operators $\mathcal G$ and $\mathcal D$ (also $\mathsf G$ and $\mathsf D$) mimic the derivative $\frac{d}{dx}$. The relationships can be shown in the following two diagrams:
\begin{align} \label{eq.1d.commu.ord2}
    & \begin{CD}
        \mathcal{C} @>{\mathsf G}>> \mathcal{N}
        \\
        @A{P_\mathcal C}AA @A{Q_\mathcal N}AA
        \\
        H^1(\Omega) @>{ \frac{d}{dx} }>> L^2(\Omega)
        \\
        @V{P_\mathcal N}VV @V{Q_\mathcal C}VV
        \\
        \mathcal{N} @>{\mathsf D}>> \mathcal{C},
    \end{CD}
    &&     
    \begin{CD}
        \mathcal{C} @>{\mathcal G}>> \mathcal{N}
        \\
        @A{P_\mathcal C}AA @A{\mathsf R Q_\mathcal N}AA
        \\
        H^1(\Omega) @>{ \frac{d}{dx} }>> L^2(\Omega)
        \\
        @V{P_\mathcal N}VV @V{\mathsf L Q_\mathcal C}VV
        \\
        \mathcal{N} @>{\mathcal D}>> \mathcal{C}.
    \end{CD}
\end{align}
We show that the two diagrams are both commutative in the following lemmas, which can be treated as the consistency of the mimetic operators.

\begin{lemma} \label{lem.communitive.1D}
	For any $u\in H^1(\Omega)$, we have
    \begin{align*}
        & \mathsf G P_\mathcal C u = Q_\mathcal N (u')
        && \text{and}
        && \mathsf D P_\mathcal N u = Q_\mathcal C (u').
    \end{align*}
\end{lemma}
\begin{proof}
	For any $j$, we have
	\begin{align*}
		Q_\mathcal C (u')^{j + \frac 1 2} = \frac 1 h \int_{x_j}^{x_{j+1}} u'(x)\ dx 
		= \frac{u(x_{j+1})-u(x_j)}{h}
		= \frac{P_\mathcal N u^{j+1} - P_\mathcal N u^j}{h}
		= \mathsf D P_\mathcal N u^{j+\frac 1 2}.
	\end{align*}
	Therefore, $\mathsf D P_\mathcal N u = Q_\mathcal C (u')$. Similarly, $\mathsf G P_\mathcal C u = Q_\mathcal N (u')$.
\end{proof}

\begin{lemma} \label{lem.communitive.1D.highord}
    For any $u\in H^1(\Omega)$, we have
    \begin{align*}
        & \mathcal G P_\mathcal C u = \mathsf L Q_\mathcal N (u')
        && \text{and}
        && \mathcal D P_\mathcal N u = \mathsf R Q_\mathcal C (u').
    \end{align*}
\end{lemma}
\begin{proof}
    First,
    $$
    \mathcal G P_\mathcal C u = \mathsf L \mathsf G P_\mathcal C u = \mathsf L Q_\mathcal N (u').
    $$
    Similarly, $\mathcal D P_\mathcal N u = \mathsf R Q_\mathcal C (u')$.
\end{proof}

\subsubsection{Matrix decomposition in the high-dimensional case}

Similar to the 1D case, we can decompose the high-order mimetic operators into a second-order mimetic operator and a \textit{good} operator easy to estimate. We propose the following theorem showing the decomposition of high-order mimetic operators in the 3D case. 

Before introducing the conclusion, we decomposite the mimetic operators $\mathcal G_x$, $\mathcal G_y$, $\mathcal G_z$, $\mathcal D_x$, $\mathcal D_y$, $\mathcal D_z$ of the 1D directions using Theorem \ref{thm.decomp.G}:
    \begin{align*}
        \mathcal G_x & = \mathsf L_x \mathsf G_x,
        & \mathcal G_y & = \mathsf L_y \mathsf G_y,
        & \mathcal G_z & = \mathsf L_z \mathsf G_z,
        \\
        \mathcal D_x & = \mathsf R_x \mathsf D_x,
        & \mathcal D_y & = \mathsf R_y \mathsf D_y,
        & \mathcal D_z & = \mathsf R_z \mathsf D_z.
    \end{align*}
Using those operators, we define the following 3D transition operators:
\begin{subequations} \label{eq.trans.matrix.3d}
\begin{align}
        & \bm{\mathsf H}_1 : \mathcal S\to\mathcal S,
        && \bm{\mathsf H}_1 = \begin{bmatrix}
            \mathsf L_x \otimes I_y \otimes I_z & \mathcal O & \mathcal O \\
            \mathcal O & I_x\otimes \mathsf L_y \otimes I_z & \mathcal O \\
            \mathcal O & \mathcal O & I_x\otimes I_y \otimes \mathsf L_z
        \end{bmatrix},
        \\
        & \bm{\mathsf H}_2 : \mathcal E \to \mathcal E,
        && \bm{\mathsf H}_2 = \begin{bmatrix}
            I_x\otimes\mathsf L_y\otimes\mathsf L_z & \mathcal O & \mathcal O \\
            \mathcal O & \mathsf L_x\otimes I_y\otimes \mathsf L_z & \mathcal O \\
            \mathcal O & \mathcal O & \mathsf L_x\otimes\mathsf L_y\otimes I_z
        \end{bmatrix},
        \\
        & \bm{\mathsf H}_3 : \mathcal N\to\mathcal N,
        && \bm{\mathsf H}_3 = \mathsf L_x\otimes\mathsf L_y\otimes\mathsf L_z,
        \\
        & \bm{\mathsf H}^1 : \mathcal E\to\mathcal E,
        && \bm{\mathsf H}^1 = \begin{bmatrix}
            \mathsf R_x\otimes I^y\otimes I^z & \mathcal O & \mathcal O \\
            \mathcal O & I^x\otimes\mathsf R_y\otimes I^z & \mathcal O \\
            \mathcal O & \mathcal O & I^x\otimes I^y\otimes\mathsf R_z
        \end{bmatrix},
        \\
        & \bm{\mathsf H}^2 : \mathcal S\to\mathcal S,
        && \bm{\mathsf H}^2 = \begin{bmatrix}
            I^x\otimes\mathsf R_y\otimes\mathsf R_z & \mathcal O & \mathcal O \\
            \mathcal O & \mathsf R_x\otimes I^y\otimes\mathsf R_z & \mathcal O \\
            \mathcal O & \mathcal O & \mathsf R_x\otimes\mathsf R_y\otimes I^z
        \end{bmatrix},
        \\
        & \bm{\mathsf H}^3 : \mathcal C\to\mathcal C,
        && \bm{\mathsf H}^3 = \mathsf R_x\otimes\mathsf R_y\otimes\mathsf R_z.
\end{align}
\end{subequations}
For convinence, we also note that $\bm{\mathsf H}_0 = \operatorname{i.d.}_{\mathcal C}$ and $\bm{\mathsf H}^0 = \operatorname{i.d.}_{\mathcal N}$.

Now we show our matrix decomposition conclusion, showing that we can still decompose the high-order mimetic operators into the product of the second-order mimetic operators and some transition operators defined above, similar to the 1D case:
\begin{theorem} \label{thm.distribution.gradcurldiv.3d.new}
The following decompositions for mimetic operators hold:
\begin{align*}
	& \nabla_h = \bm{\mathsf H}_1 \nabla_h^{(2)},
	&& \operatorname{\mathbf{curl}}_h = \bm{\mathsf H}_2 \operatorname{\mathbf{curl}}_h^{(2)} \left( \bm{\mathsf H}_1 \right)^{-1},
	&& \operatorname{div}_h = \bm{\mathsf H}_3 \operatorname{div}_h^{(2)} \left( \bm{\mathsf H}_2 \right)^{-1},
	\\
	& \nabla^h = \bm{\mathsf H}^1 \nabla^h_{(2)},
	&& \operatorname{\mathbf{curl}}^h = \bm{\mathsf H}^2 \operatorname{\mathbf{curl}}^h_{(2)} \left( \bm{\mathsf H}^1 \right)^{-1},
	&& \operatorname{div}^h = \bm{\mathsf H}^3 \operatorname{div}^h_{(2)} \left( \bm{\mathsf H}^2 \right)^{-1}.
\end{align*}
Furthermore, the matrices $\bm{\mathsf H}_j$ and $\bm{\mathsf H}^j$, $1\le j\le 3$, are all symmetric diagonally dominant matrices whose norms and whose inverses' norms can all be bounded with a constant independent of $h$.
\end{theorem}

\begin{proof}
    First we prove $\nabla_h = \bm{\mathsf H}_1 \nabla_h^{(2)}$:
    \begin{align*}
        \nabla_h & = \begin{bmatrix}
        \mathcal{G}_x\otimes I_y\otimes I_z \\ I_x\otimes \mathcal{G}_y\otimes I_z \\ I_x\otimes I_y\otimes \mathcal{G}_z
        \end{bmatrix} = \begin{bmatrix}
           \mathsf L_x \mathsf G_x\otimes I_y\otimes I_z \\ I_x\otimes \mathsf L_y \mathsf G_y\otimes I_z \\ I_x\otimes I_y\otimes \mathsf L_z\mathsf G_z
        \end{bmatrix} \\
        & = \begin{bmatrix}
            \mathsf L_x\otimes I_y\otimes I_z & \mathcal O & \mathcal O \\
            \mathcal O & I_x\otimes \mathsf L_y \otimes I_z & \mathcal O \\
            \mathcal O & \mathcal O & I_x\otimes I_y\otimes \mathsf L_z
        \end{bmatrix} \begin{bmatrix}
            \mathsf G_x\otimes I_y\otimes I_z \\
            I_x\otimes\mathsf G_y\otimes I_z \\
            I_x\otimes I_y\otimes \mathsf G_z
        \end{bmatrix} = \bm{\mathsf H}_1\nabla_h^{(2)}.
    \end{align*}
    Next we prove $\operatorname{\mathbf{curl}}_h = \bm{\mathsf H}_2 \operatorname{\mathbf{curl}}_h^{(2)} \left(\bm{\mathsf H}_1\right)^{-1}$:
    \begin{align*}
        & \quad \operatorname{\mathbf{curl}}_h \bm{\mathsf H}_1
        \\
        & = \begin{bmatrix}
            \mathcal O & I_x \otimes I^y \otimes \mathcal G_z & - I_x \otimes \mathcal G_y \otimes I^z \\
            - I^x \otimes I_y \otimes \mathcal G_z & \mathcal O & \mathcal G_x \otimes I_y \otimes I^z \\
            I^x \otimes \mathcal G_y \otimes I_z & -\mathcal G_x \otimes I^y \otimes I_z & \mathcal O
        \end{bmatrix} \begin{bmatrix}
            \mathsf L_x\otimes I_y\otimes I_z & \mathcal O & \mathcal O \\
            \mathcal O & I_x\otimes \mathsf L_y \otimes I_z & \mathcal O \\
            \mathcal O & \mathcal O & I_x\otimes I_y\otimes \mathsf L_z
        \end{bmatrix}
        \\
        & = \begin{bmatrix}
            \mathcal O & I_x \otimes \mathsf L_y \otimes \mathsf L_z \mathsf G_z & - I_x \otimes \mathsf L_y \mathsf G_y \otimes \mathsf L_z 
            \\
            - \mathsf L_x \otimes I_y \otimes \mathsf L_z \mathsf G_z & \mathcal O & \mathsf L_x \mathsf G_x \otimes I_y \otimes \mathsf L_z
            \\
            \mathsf L_x \otimes \mathsf L_y \mathsf G_y \otimes I_z & -\mathsf L_x \mathsf G_x \otimes \mathsf L_y \otimes I_z & \mathcal O
        \end{bmatrix}
        \\
        & = \begin{bmatrix}
            I_x\otimes\mathsf L_y\otimes\mathsf L_z & \mathcal O & \mathcal O \\
            \mathcal O & \mathsf L_x\otimes I_y\otimes \mathsf L_z & \mathcal O \\
            \mathcal O & \mathcal O & \mathsf L_x\otimes\mathsf L_y\otimes I_z
        \end{bmatrix} \begin{bmatrix}
            \mathcal O & I_x \otimes I^y \otimes \mathsf G_z & - I_x \otimes \mathsf G_y \otimes I^z \\
            - I^x \otimes I_y \otimes \mathsf G_z & \mathcal O & \mathsf G_x \otimes I_y \otimes I^z \\
            I^x \otimes \mathsf G_y \otimes I_z & -\mathsf G_x \otimes I^y \otimes I_z & \mathcal O
        \end{bmatrix}
        \\
        & = \bm{\mathsf H}_2 \operatorname{\mathbf{curl}}_h^{(2)}.
    \end{align*}
    Next we prove $\operatorname{div}_h = \bm{\mathsf H}_3 \operatorname{div}_h^{(2)} \left( \bm{\mathsf H}_2 \right)^{-1}$:
    \begin{align*}
    & \quad \operatorname{div}_h \bm{\mathsf H}_2
    \\
    & =  
    \begin{bmatrix}
        \mathcal G_x \otimes I^y \otimes I^z
        & I^x \otimes \mathcal G_y \otimes I^z 
        & I^x \otimes I^y \otimes \mathcal G_z
    \end{bmatrix}
    \begin{bmatrix}
            I_x\otimes\mathsf L_y\otimes\mathsf L_z & \mathcal O & \mathcal O \\
            \mathcal O & \mathsf L_x\otimes I_y\otimes \mathsf L_z & \mathcal O \\
            \mathcal O & \mathcal O & \mathsf L_x\otimes\mathsf L_y\otimes I_z
        \end{bmatrix}
    \\
    & = \begin{bmatrix}
    	\mathsf L_x \mathsf G_x \otimes \mathsf L_y \otimes \mathsf L_z
    	&
    	\mathsf L_x \otimes \mathsf L_y \mathsf G_y \otimes \mathsf L_z
    	&
    	\mathsf L_x \otimes \mathsf L_y \otimes \mathsf L_z \mathsf G_z
    \end{bmatrix}\\
    & = \mathsf L_x \otimes \mathsf L_y \otimes \mathsf L_z
    \begin{bmatrix}
        \mathsf G_x \otimes I^y \otimes I^z
        & I^x \otimes \mathsf G_y \otimes I^z 
        & I^x \otimes I^y \otimes \mathsf G_z
    \end{bmatrix}
    \\
    & = \bm{\mathsf H}_3 \operatorname{div}_h^{(2)}.
    \end{align*}
    Other 3 equations can be proven similarly. The structure and boundedness of matrices $\bm{\mathsf H}_j$ and $\bm{\mathsf H}^j$ can be given by the properties of $\mathsf L$ and $\mathsf R$ in Theorem \ref{thm.decomp.G}, so we skip them.
\end{proof}

\subsection{The exactness and commutation of the de Rham complex in the high-dimensional case}

We focus primarily on the exactness and commutation of the de Rham complex in the 3D case. The 2D case is similar, and we do not provide separate discussions for it.

\subsubsection{The second-order case}

The two mimetic complexes of the second-order case and their relationship with the continuous de Rham complex are shown below:
\begin{equation}\label{eq.deRham.ord2}
    \begin{CD}
        0 @>>> \mathcal C / \mathbb R 
        @>{\nabla_h^{(2)}}>> \mathcal S / \mathbb R^3
        @>{\operatorname{\mathbf{curl}}_h^{(2)}}>> \mathcal E / \mathbb R^3
        @>{\operatorname{div}_h^{(2)}}>> \mathcal N / \mathbb R
        @>>> 0
        \\
        & & @A{\mathbf R_0}AA @A{\mathbf R_1}AA @A{\mathbf R_2}AA @A{\mathbf R_3}AA
        \\
        0 @>>> H^1(\Omega)/\mathbb R
        @>{\nabla}>> 
        \bm H(\operatorname{\mathbf{curl}},\Omega)/\mathbb R^3
        @>{\operatorname{\mathbf{curl}}}>>
        \bm H(\operatorname{div},\Omega)/\mathbb R^3
        @>{\operatorname{div}}>>
        L^2(\Omega)/\mathbb R @>>> 0
        \\
        & & @V{\mathbf R^0}VV @V{\mathbf R^1}VV @V{\mathbf R^2}VV @V{\mathbf R^3}VV
        \\
        0 @>>> \mathcal N / \mathbb R 
        @>{\nabla^h_{(2)}}>> \mathcal E / \mathbb R^3
        @>{\operatorname{\mathbf{curl}}^h_{(2)}}>> \mathcal S / \mathbb R^3
        @>{\operatorname{div}^h_{(2)}}>> \mathcal C / \mathbb R
        @>>> 0.
    \end{CD}
\end{equation}

We show that the diagram \eqref{eq.deRham.ord2} is commutative with each line exact.

\begin{lemma}[Commutation] \label{lem.deRham.ord2.commu}
    The diagram \eqref{eq.deRham.ord2} is commutative, i.e.
    \begin{align*}
        & \nabla_h^{(2)} \mathbf R_0 = \mathbf R_1 \nabla,
        && \operatorname{\mathbf{curl}}_h^{(2)} \mathbf R_1 = \mathbf R_2 \operatorname{\mathbf{curl}},
        && \operatorname{div}_h^{(2)} \mathbf R_2 = \mathbf R_3 \operatorname{div},
        \\
        & \nabla^h_{(2)} \mathbf R^0 = \mathbf R^1 \nabla, 
        && \operatorname{\mathbf{curl}}^h_{(2)} \mathbf R^1 = \mathbf R^2 \operatorname{\mathbf{curl}},
        && \operatorname{div}^h_{(2)} \mathbf R^2 = \mathbf R^3 \operatorname{div}.
    \end{align*}
\end{lemma}

\begin{proof}
First we prove the equation $\nabla_h^{(2)} \mathbf{R}_0 = \mathbf{R}_1 \nabla$: For any $u\in H^1(\Omega)$ and any index $i(j+\frac 1 2)(k+\frac 1 2)$,
\begin{align*}
	\nabla_h^{(2)} \mathbf R_0 & u_x^{i(j+\frac 1 2)(k+\frac 1 2)}
 	= \frac{1}{h_x} \left( u(x_{i+\frac 1 2}, y_{j+\frac 1 2}, z_{k+\frac 1 2}) - u(x_{i-\frac 1 2},y_{j+\frac 1 2}, z_{k+\frac 1 2}) \right)
 	\\
 	& = \frac{1}{h_x}\int_{x_{i-\frac 1 2}}^{x_{i+\frac 1 2}} \frac{\partial u}{\partial x} \left( x, y_{j+\frac 1 2}, z_{k+\frac 1 2} \right) dx
 	= \frac{1}{h_x}\int_{x_{i-\frac 1 2}}^{x_{i+\frac 1 2}} \left( \nabla u \right)_x \left( x, y_{j+\frac 1 2}, z_{k+\frac 1 2} \right) dx
 	\\
 	& = \mathbf R_1 \nabla u_x^{i(j+\frac 1 2)(k+\frac 1 2)}.
\end{align*}
Similarly we can show that $\nabla_h^{(2)}\mathbf R_0 u_y^{(i+\frac 1 2)j(k+\frac 1 2)} = \mathbf R_1 \nabla u_y^{(i+\frac 1 2)j(k+\frac 1 2)}$ and $\nabla_h^{(2)}\mathbf R_0 u_z^{(i+\frac 1 2)(j+\frac 1 2)k} = \mathbf R_1 \nabla u_z^{(i+\frac 1 2)(j+\frac 1 2)k}$. Thus, $\nabla_h^{(2)}\mathbf R_0 u = \mathbf R_1 \nabla u$.

Next we prove $\operatorname{\mathbf{curl}}_h^{(2)} \mathbf R_1  = \mathbf R_2 \operatorname{\mathbf{curl}}$: For any $\bm v\in\bm H(\operatorname{\mathbf{curl}},\Omega)$,
\begin{align*}
	& \operatorname{\mathbf{curl}}_h^{(2)} \mathbf R_1 \bm v_x^{(i+\frac 1 2)jk}
	\\
	= & \left. \frac{1}{h_y} \left( \frac{1}{h_z} \int_{z_{k-\frac 1 2}}^{z_{k+\frac 1 2}} \bm v_z \left(x_{i+\frac 1 2},y_{j+\frac 1 2},z\right) dz - \frac{1}{h_z} \int_{z_{k-\frac 1 2}}^{z_{k+\frac 1 2}} \bm v_z \left(x_{i+\frac 1 2},y_{j-\frac 1 2},z\right) dz \right)  \right.
	\\
	& - \frac{1}{h_z} \left( \frac{1}{h_y} \int_{y_{j-\frac 1 2}}^{y_{j+\frac 1 2}} \bm v_y \left(x_{i+\frac 1 2},y,z_{k+\frac 1 2}\right) dy - \frac{1}{h_y} \int_{y_{j-\frac 1 2}}^{y_{j+\frac 1 2}} \bm v_y \left(x_{i+\frac 1 2},y,z_{k-\frac 1 2}\right) dy \right) 
	\\
	= & \left. \frac{1}{h_y h_z} \int_{z_{k-\frac 1 2}}^{z_{k+\frac 1 2}} \left(\bm v_z (x_{i+\frac 1 2},y_{j+\frac 1 2},z) - \bm v_z (x_{i+\frac 1 2},y_{j-\frac 1 2},z) \right)dz \right.
	\\
	& - \frac{1}{h_y h_z} \int_{y_{j-\frac 1 2}}^{y_{j+\frac 1 2}}  \left(\bm v_y (x_{i+\frac 1 2},y,z_{k+\frac 1 2}) - \bm v_y (x_{i+\frac 1 2},y,z_{k-\frac 1 2}) \right) dy 
	\\
	= & \left. \frac{1}{h_y h_z} \int_{z_{k-\frac 1 2}}^{z_{k+\frac 1 2}} dz \int_{y_{j-\frac 1 2}}^{y_{j+\frac 1 2}} \frac{\partial \bm v_z}{\partial y} \left(x_{i+\frac 1 2},y,z\right) dy 
	- \frac{1}{h_y h_z} \int_{y_{j-\frac 1 2}}^{y_{j+\frac 1 2}} dy \int_{z_{k-\frac 1 2}}^{z_{k+\frac 1 2}} \frac{\partial \bm v_y}{\partial z} \left( x_{i+\frac 1 2}, y, z \right) dz \right.
	\\
	= & \left. \frac{1}{h_y h_z} \int_{z_{k-\frac 1 2}}^{z_{k+\frac 1 2}} dz \int_{y_{j-\frac 1 2}}^{y_{j+\frac 1 2}} \left( \operatorname{\mathbf{curl}}\bm v \right)_x \left( x_{i+\frac 1 2}, y, z \right) dy \right.
	\\
	= & \left. \mathbf R_2 \operatorname{\mathbf{curl}} \bm v_x^{(i+\frac 1 2)jk} \right. 
	.
\end{align*}
Similarly we can prove that $\operatorname{\mathbf{curl}}_h^{(2)} \mathbf R_1 \bm v_y^{i(j+\frac 1 2)k} = \mathbf R_2 \operatorname{\mathbf{curl}} \bm v_y^{i(j+\frac 1 2)k}$ and $\operatorname{\mathbf{curl}}_h^{(2)} \mathbf R_1 \bm v_z^{ij(k+\frac 1 2)} = \mathbf R_2 \operatorname{\mathbf{curl}} \bm v_z^{ij(k+\frac 1 2)}$. Thus, $\operatorname{\mathbf{curl}}_h^{(2)} \mathbf R_1 \bm v = \mathbf R_2 \operatorname{\mathbf{curl}} \bm v$.

Next we prove $\operatorname{div}_h^{(2)} \mathbf R_2 = \mathbf R_3 \operatorname{div}$: For any $\bm p\in \bm H(\operatorname{div},\Omega)$,
\begin{align*}
& \operatorname{div}_h^{(2)} \mathbf R_2 \bm p^{ijk}
\\
= & \ \frac{1}{h_y h_z} \int_{z_{k-\frac 1 2}}^{z_{k+\frac 1 2}} dz \int_{y_{j-\frac 1 2}}^{y_{j+\frac 1 2}} \bm p_x \left( x_{i+\frac 1 2}, y, z \right) dy 
- \frac{1}{h_y h_z} \int_{z_{k-\frac 1 2}}^{z_{k+\frac 1 2}} dz \int_{y_{j-\frac 1 2}}^{y_{j+\frac 1 2}} \bm p_x \left( x_{i-\frac 1 2}, y, z \right) dy 
\\
& + \frac{1}{h_x h_z} \int_{x_{i-\frac 1 2}}^{x_{i+\frac 1 2}} dx \int_{z_{k-\frac 1 2}}^{z_{k+\frac 1 2}} \bm p_y \left( x, y_{j+\frac 1 2}, z \right) dz 
- \frac{1}{h_x h_z} \int_{x_{i-\frac 1 2}}^{x_{i+\frac 1 2}} dx \int_{z_{k-\frac 1 2}}^{z_{k+\frac 1 2}} \bm p_y \left( x, y_{j-\frac 1 2}, z \right) dz 
\\
& + \frac{1}{h_x h_y} \int_{x_{i-\frac 1 2}}^{x_{i+\frac 1 2}} dx \int_{y_{j-\frac 1 2}}^{y_{j+\frac 1 2}} \bm p_z \left( x, y, z_{k+\frac 1 2} \right) dy 
- \frac{1}{h_x h_y} \int_{x_{i-\frac 1 2}}^{x_{i+\frac 1 2}} dx \int_{y_{j-\frac 1 2}}^{y_{j+\frac 1 2}} \bm p_z \left( x, y, z_{k-\frac 1 2} \right) dy 
\\
= & \ \frac{1}{h_x h_y h_z} \int_{x_{i-\frac 1 2}}^{x_{i+\frac 1 2}} dx \int_{y_{j-\frac 1 2}}^{y_{j+\frac 1 2}} dy \int_{z_{k-\frac 1 2}}^{z_{k+\frac 1 2}} \left( \frac{\partial \bm p_x}{\partial x} + \frac{\partial \bm p_y}{\partial y} + \frac{\partial \bm p_z}{\partial z} \right) dz
\\
= & \ \frac{1}{h_x h_y h_z} \int_{x_{i-\frac 1 2}}^{x_{i+\frac 1 2}} dx \int_{y_{j-\frac 1 2}}^{y_{j+\frac 1 2}} dy \int_{z_{k-\frac 1 2}}^{z_{k+\frac 1 2}} \operatorname{div}\bm p \ dz
\\
= & \ \mathbf R_3 \operatorname{div}\bm p^{ijk}.
\end{align*}
Thus, $\operatorname{div}_h^{(2)} \mathbf R_2 \bm p = \mathbf R_3 \operatorname{div}\bm p$. Other 3 equations can be proven similarly.
\end{proof}

\begin{lemma}[Exactness] \label{lem.deRham.exact.ord2}
    Each line in the diagram \eqref{eq.deRham.ord2} is exact, i.e.
    \begin{align*}
        & \ker\nabla_h^{(2)} = \mathbb R,
        && \ker \left(\operatorname{\mathbf{curl}}_h^{(2)}\right) = \operatorname{Im} \nabla_h^{(2)} \oplus \mathbb R^3,
        \\
        & \ker \left( \operatorname{div}_h^{(2)} \right)  = \operatorname{Im} \left( \operatorname{\mathbf{curl}}_h^{(2)} \right) \oplus \mathbb R^3,
        &&  \operatorname{Im} \left( \operatorname{div}_h^{(2)} \right) \oplus \mathbb R  = \mathcal N,
        \\
        & \ker\nabla^h_{(2)} = \mathbb R,
        && \ker \left(\operatorname{\mathbf{curl}}^h_{(2)}\right) = \operatorname{Im} \nabla^h_{(2)} \oplus \mathbb R^3,
        \\
        & \ker \left( \operatorname{div}^h_{(2)} \right) = \operatorname{Im} \left( \operatorname{\mathbf{curl}}^h_{(2)} \right) \oplus \mathbb R^3,
        &&  \operatorname{Im} \left( \operatorname{div}^h_{(2)} \right) \oplus \mathbb R = \mathcal C.
    \end{align*}
\end{lemma}

The process of proving Lemma \ref{lem.deRham.exact.ord2} is similar to \cite[Lemma 2.3]{LIPNIKOV20141163}, so we omit it.

\subsubsection{The high-order case}

The two mimetic complexes of the high-order case and their relationship with the continuous de Rham complex are shown below:
\begin{equation}\label{eq.deRham.highorder}
    \begin{CD}
        0 @>>> \mathcal C / \mathbb R 
        @>{\nabla_h}>> \mathcal S / \mathbb R^3
        @>{\operatorname{\mathbf{curl}}_h}>> \mathcal E / \mathbb R^3
        @>{\operatorname{div}_h}>> \mathcal N / \mathbb R
        @>>> 0
        \\
        & & @A{\mathbf R_0}AA @A{\bm{\mathsf H}_1 \mathbf R_1}AA @A{\bm{\mathsf H}_2 \mathbf R_2}AA @A{\bm{\mathsf H}_3 \mathbf R_3}AA
        \\
        0 @>>> H^1(\Omega)/\mathbb R
        @>{\nabla}>> 
        \bm H(\operatorname{\mathbf{curl}},\Omega)/\mathbb R^3
        @>{\operatorname{\mathbf{curl}}}>>
        \bm H(\operatorname{div},\Omega)/\mathbb R^3
        @>{\operatorname{div}}>>
        L^2(\Omega)/\mathbb R @>>> 0
        \\
        & & @V{\mathbf R^0}VV @V{\bm{\mathsf H}^1 \mathbf R^1}VV @V{\bm{\mathsf H}^2 \mathbf R^2}VV @V{\bm{\mathsf H}^3 \mathbf R^3}VV
        \\
        0 @>>> \mathcal N / \mathbb R 
        @>{\nabla^h}>> \mathcal E / \mathbb R^3
        @>{\operatorname{\mathbf{curl}}^h}>> \mathcal S / \mathbb R^3
        @>{\operatorname{div}^h}>> \mathcal C / \mathbb R
        @>>> 0.
    \end{CD}
\end{equation}

Still, we show and prove that the diagram \eqref{eq.deRham.highorder} is commutative with each line exact.

\begin{lemma}[Commutation] \label{lem.deRham.commu.highorder}
    The diagram \eqref{eq.deRham.highorder} is commutative, i.e.
    \begin{align*}
        & \nabla_h \mathbf R_0 = \bm{\mathsf H}_1 \mathbf R_1 \nabla,
        && \operatorname{\mathbf{curl}}_h \bm{\mathsf H}_1 \mathbf R_1 = \bm{\mathsf H}_2 \mathbf R_2 \operatorname{\mathbf{curl}},
        && \operatorname{div}_h \bm{\mathsf H}_2 \mathbf R_2 = \bm{\mathsf H}_3 \mathbf R_3 \operatorname{div},
        \\
        & \nabla^h \mathbf R^0 = \bm{\mathsf H}^1 \mathbf R^1 \nabla,
        && \operatorname{\mathbf{curl}}^h \bm{\mathsf H}^1 \mathbf R^1 = \bm{\mathsf H}^2 \mathbf R^2 \operatorname{\mathbf{curl}},
        && \operatorname{div}^h \bm{\mathsf H}^2 \mathbf R^2 = \bm{\mathsf H}^3 \mathbf R^3 \operatorname{div}.
    \end{align*}
\end{lemma}
\begin{proof}
    Using the decompositions in Theorem \ref{thm.distribution.gradcurldiv.3d.new}, we can prove that
    \begin{align*}
        \nabla_h \mathbf R_0
        & = \bm{\mathsf H}_1 \nabla_h^{(2)} \mathbf R_0
        = \bm{\mathsf H}_1 \mathbf R_1 \nabla
        ,
        \\
        \operatorname{\mathbf{curl}}_h \bm{\mathsf H}_1 \mathbf R_1
        & = \bm{\mathsf H}_2 \operatorname{\mathbf{curl}}_h^{(2)} \mathbf R_1
        = \bm{\mathsf H}_2 \mathbf R_2 \operatorname{\mathbf{curl}}
        ,
        \\
        \operatorname{div}_h \bm{\mathsf H}_2 \mathbf R_2
        & = \bm{\mathsf H}_3 \operatorname{div}_h^{(2)} \mathbf R_2
        = \bm{\mathsf H}_3 \mathbf R_3 \operatorname{div}.
    \end{align*}
    The other three equations can be proven similarly.
\end{proof}

\begin{lemma}[Exactness] \label{lem.deRham.exact.highorder}
    Each line in the diagram \eqref{eq.deRham.ord2} is exact, i.e. the following relationships hold:
    \begin{align*}
        & \ker\nabla_h  = \mathbb R,
        && \ker \left(\operatorname{\mathbf{curl}}_h\right) = \operatorname{Im} \nabla_h \oplus \mathbb R^3,
        \\
        & \ker \left( \operatorname{div}_h \right) = \operatorname{Im} \left( \operatorname{\mathbf{curl}}_h \right) \oplus \mathbb R^3,
        && \operatorname{Im} \left( \operatorname{div}_h \right) \oplus \mathbb R = \mathcal N,
        \\
        & \ker\nabla^h  = \mathbb R,
        && \ker \left(\operatorname{\mathbf{curl}}^h\right) = \operatorname{Im} \nabla^h \oplus \mathbb R^3,
        \\
        & \ker \left( \operatorname{div}^h \right) = \operatorname{Im} \left( \operatorname{\mathbf{curl}}^h\right) \oplus \mathbb R^3,
        && \operatorname{Im} \left( \operatorname{div}^h \right) \oplus \mathbb R = \mathcal C.
    \end{align*}
\end{lemma}
\begin{proof}
    Using the operator decomposition in Theorem \ref{thm.distribution.gradcurldiv.3d.new}, we can prove that
    \begin{align*}
    	\ker\nabla_h 
    	& = \ker\left( \bm{\mathsf H}_1 \nabla_h^{(2)} \right) 
    	= \ker \nabla_h^{(2)}
    	= \mathbb R,
    	\\
    	\ker \left( \operatorname{\mathbf{curl}}_h \right)
    	& = \ker\left( \bm{\mathsf H}_2 \operatorname{\mathbf{curl}}_h^{(2)} (\bm{\mathsf H}_1)^{-1} \right)
    	= \bm{\mathsf H}_1 \ker \left( \operatorname{\mathbf{curl}}_h^{(2)} \right)
    	= \bm{\mathsf H}_1 \left( \operatorname{Im} \nabla_h^{(2)} \oplus \mathbb R^3 \right)
    	\\
    	& = \operatorname{Im} \left( \bm{\mathsf H}_1 \nabla_h^{(2)} \right) \oplus \mathbb R^3
    	= \operatorname{Im} \nabla_h \oplus \mathbb R^3,
    	\\
    	\ker \left( \operatorname{div}_h \right) 
    	& = \ker \left( \bm{\mathsf H}_3 \operatorname{div}_h^{(2)} (\bm{\mathsf H}_2)^{-1} \right)
    	= \bm{\mathsf H}_2 \ker \left( \operatorname{div}_h^{(2)} \right)
    	= \bm{\mathsf H}_2 \left( \operatorname{Im}\left( \operatorname{\mathbf{curl}}_h^{(2)} \right) \oplus \mathbb R^3 \right)
    	\\
    	& = \operatorname{Im}\left( \bm{\mathsf H}_2 \operatorname{\mathbf{curl}}_h^{(2)} \right) \oplus \mathbb R^3
    	= \operatorname{Im}\left( \bm{\mathsf H}_2 \operatorname{\mathbf{curl}}_h^{(2)} (\bm{\mathsf H}_1)^{-1} \right) \oplus \mathbb R^3
    	= \operatorname{Im}\left( \operatorname{\mathbf{curl}}_h \right) \oplus \mathbb R^3,
    	\\
    	\operatorname{Im} \left( \operatorname{div}_h \right) \oplus \mathbb R 
    	& = \operatorname{Im} \left( \bm{\mathsf H}_3 \operatorname{div}_h^{(2)} (\bm{\mathsf H}_2)^{-1} \right) \oplus \mathbb R 
    	= \operatorname{Im} \left( \bm{\mathsf H}_3 \operatorname{div}_h^{(2)} \right) \oplus \mathbb R 
    	\\
    	& = \bm{\mathsf H}_3 \left( \operatorname{Im} \left( \operatorname{div}_h^{(2)} \right) \oplus \mathbb R \right) 
		= \bm{\mathsf H}_3 \mathcal N = \mathcal N
    \end{align*}
    The other four equations can be proven similarly.
\end{proof}

\section{Local truncation error analysis of the mimetic operators}
\label{se:md-l}
In this section, we discuss the local truncation error of the mimetic operators. The classical types of local truncation errors compare the mimetic derivatives or finite differences with the exact derivatives directly, such as
$$
\left| \sum_k a_k u \left(x_{j+k}\right) - u'\left(x_{j+\frac 1 2}\right) \right| \le Ch^{\beta}.
$$
Such relationships hold for our mimetic operators in both 1D and 3D cases.

However, since we propose structure-preserving reduction operators, these reductions must also satisfy corresponding error estimates. We present the error estimates for these reductions in the following sections.

\subsection{Local truncation error in 1D}

In the one-dimensional case, the mimetic operators $\mathcal G$ and $\mathcal D$ of order $K$ can both mimic the derivative $\frac{d}{dx}$ with the local truncation error of order $K$. For $K=2, 4$ and $6$, we show the classical local truncation error equation in Appendix \ref{appendix.1}.

For the general case, we can also estimate the local truncation error of the point-value case to provide a high-order result. See the following lemma.

\begin{lemma} \label{lem.trun.err.1D}
    Define the local truncation errors
    \begin{align*}
        & e(u) = \mathcal G P_\mathcal C u - P_\mathcal N u',
        && e(u)^j = \sum_k \mathcal G^j_{k+\frac 1 2} u \left(x_{k+\frac 1 2}\right) - u'\left( x_j \right),
        \\
        & \epsilon(v) = \mathcal D P_\mathcal N v - P_\mathcal C v',
        && \epsilon(v)^{j+\frac 1 2} = \sum_k \mathcal D^{j+\frac 1 2}_k v \left( x_k \right) - v'\left( x_{j+\frac 1 2} \right).
    \end{align*}
    Then the following estimates hold:
    \begin{align*}
        & \| e(u) \|_{0,h} \le Ch^{K} |u|_{H^{K+1}(\Omega)},
        && \forall u\in H^{K+1}(\Omega),
        \\
        & \|\epsilon(v)\|_{0,h} \le Ch^{K} |v|_{H^{K+1}(\Omega)} ,
        && \forall v\in H^{K+1}(\Omega),
    \end{align*}
    where $C$ is a constant independent with $u$, $v$ and $h$.
\end{lemma}

\begin{proof}
    First, we estimate the local truncation error on the reference stencil. For the $ K$th-order mimetic operators, we define the reference stencil $\hat S = \left[ -\frac{K-1}{2}, \frac{K-1}{2} \right]$ and the error operator on the reference stencil:
    \begin{align*}
    & \hat e: C^1(\hat S) \to \mathbb R,
    && \hat e(u) = -\sum_{j=-\frac{K}{2} + 1}^{\frac{K}{2}} \hat\alpha_{-j} u\left(j+\frac 1 2\right) - u'(0),
    \end{align*}
    where the parameters are
    \begin{align*}
        \hat\alpha_\ell 
        = h \alpha_\ell
        = \left\{ \begin{aligned}
        & \frac{(-1)^{\ell+1} 2^{-K} (K-1)!!^2}{(\ell-\frac 1 2)^2 (\ell+\frac K 2-1)! (\frac K 2-\ell)!},
        && \ell \in \left[1-\frac K 2, \frac K 2\right], \\
        & 0,
        && \mathrm{others}.
    \end{aligned} \right.
    \end{align*}
    From the definition of mimetic operators \eqref{eq.DefOfMDOperator} and Lemma \ref{lem.welldef.1D.GD}, we know that $\hat e(p) = 0$ for any $p\in P^{K-1}(\hat S)$, where $P^\ell(\hat S)$ stands for the polynomial function space of degree no more than $\ell$. On the other hand, for the $K$th-degree polynomials,
    \begin{align*}
        \hat e(x^K) 
        & = -\sum_{j=-\frac{K}{2}}^{\frac K 2-1} \hat\alpha_{-j}\left( j+\frac 1 2 \right)^K - \left( Kx^{K-1} \middle) \right|_{x=0}
        = -\sum_{j=-\frac{K}{2}}^{\frac K 2-1} \hat\alpha_{-j}\left( j+\frac 1 2 \right)^K
        \\
        & = -\sum_{j = 0}^{\frac K 2-1} \left( \hat\alpha_{-j} + \hat\alpha_{j+1} \right) \left( j+\frac 1 2 \right)^K = 0.
    \end{align*}
    Therefore,
    \begin{align}
    & \hat e(p) = 0,
    && \forall p\in P^{K}(\hat S).
    \end{align}
    Define the Peano kernel $\hat{\mathcal K}$ for the operator $\hat e$:
    \begin{align*}
    & \hat{\mathcal K}(\theta) = \hat e \left( (x-\theta)^{K}_+ \right),
    && \text{where } (x-\theta)^{K}_+ = \begin{cases}
    (x-\theta)^{K},
    & x\ge\theta,
    \\
    0,
    & x<\theta.
    \end{cases}
    \end{align*}
    Since $(x-\theta)^{K}_+ \in C^{K-1}(\hat S)$ we know that $\hat{\mathcal K} \in C^{K-2}(\hat S)\subset L^2(\hat S)$. Then, following the Peano kernel theorem (see \cite{scott2011numerical}), we know that
    \begin{align*}
    & \hat e(u) = \frac{1}{K!} \int_{\hat S} \hat{\mathcal K}(\theta) u^{(K+1)}(\theta)\ d\theta,
    && \forall u\in H^{K+1}(\hat S).
    \end{align*}
    Therefore,
    \begin{align}
    & |\hat e(u)| \le C_{\ker} |u|_{H^{K+1}(\hat S)},
    && \forall u\in H^{K+1}(\hat S),
    \label{eq.lte.1}
    \end{align}
    where the constant $C_{\ker} = \frac{1}{K!} \|\hat{\mathcal K}\|_{L^2(\hat S)}$. Since we work on the reference stencil, the constant $C_{\ker}$ is independent of $h$.

    Coming back to the estimate of the local truncation error $e(u)$, we first map the function $u$ onto the reference stencil. We note the difference stencil $S_j = \left[ x_{j-\frac{K-1}{2}}, x_{j+\frac{K-1}{2}} \right]$ and define
    $$
    \hat u^j (x) = u\left( x_j + hx \right).
    $$
    Then,
    \begin{align*}
        & u(x_j) = \hat u^j(0),
        && u\left(x_{k+\frac 1 2}\right) = \hat u^j \left( k-j+\frac 1 2 \right),
        && (\hat u^j)^{(\ell)}(x) = h^{\ell} u^{(\ell)}\left(x_j + hx\right).
    \end{align*}
    Since
    $$
    e(u)^j 
    = -\sum_{k=-\frac K 2}^{\frac K 2 - 1} \alpha_{-k} u\left( x_{j+k+\frac 1 2} \right) - u'(x_j) 
    = -\sum_{k=-\frac K 2}^{\frac K 2 - 1} \frac{\hat\alpha_{-k}}{h} \hat u^j\left( k+\frac 1 2 \right) -\frac{(\hat u^j)'(0)}{h}
    = \frac{\hat e(\hat u^j)}{h},
    $$
    from \eqref{eq.lte.1} we know that
    $$
    |e(u)^j|
    = h^{-1} |\hat e(\hat u^j)|
    \le C h^{-1} |\hat u^j|_{H^{K+1}(\hat S)}
    = C_{\ker} h^{K-\frac 1 2} |u|_{H^{K+1}(S_j)}.
    $$
    Therefore,
    $$
    \|e(u)\|_{0,h}^2
    = \sum_j h |e(u)^j|^2 
    \le \sum_j C_{\ker}^2 h^{2K} |u|_{H^{K+1}(S_j)}^2
    \le (K-1)C_{\ker}^2 h^{2K}|u|_{H^{K+1}(\Omega)}^2.
    $$
    Let $C=(K-1)^{\frac 1 2} C_{\ker}$, then $C$ is a constant independent of $h$ and
    \begin{align*}
    & \|e(u)\|_{0,h} \le Ch^K |u|_{H^{K+1}(\Omega)}, 
    && \forall u\in H^{K+1}(\Omega).
    \end{align*}
    Similarly, $\|\epsilon(v)\|_{0,h} \le Ch^{K} |v|_{H^{K+1}(\Omega)}$ for any $v\in H^{K+1}(\Omega)$.
\end{proof}

Although point-value truncation errors can yield a high order of accuracy in some simple problems (such as Poisson's equation), we must note that this type of point-value embedding can destroy the underlying structure in more complex problems (for example, the divergence-free condition in Maxwell's equations). We aim to develop a new embedding method and its local truncation error that achieves high-order accuracy while preserving the structure of the differential operators.

First, we show the local truncation error estimate of the $(P_\mathcal N, Q_\mathcal C)$ and $(P_\mathcal C, Q_\mathcal N)$ reduction operator pairs with the second-order mimetic operators $\mathsf G$ and $\mathsf D$. 
The estimation technique has no difference from the classical finite difference analysis technique.
\begin{lemma}
    For any $u\in H^3(\Omega)$, we have 
    \begin{subequations} \label{eq.trunerr.1d.ord2}
    \begin{align}
        & \left\| \mathsf G Q_\mathcal C u - P_\mathcal N (u') \right\|_{0,h} 
        \le Ch^2 |u|_{H^3(\Omega)},
        \\
        & \left\| \mathsf D Q_\mathcal E u - P_\mathcal C (u') \right\|_{0,h} 
        \le Ch^2 |u|_{H^3(\Omega)}.
    \end{align}
    \end{subequations}
\end{lemma}

\begin{proof}
    First, we prove (\ref{eq.trunerr.1d.ord2}a). For any $q\in H^2(\Omega)$, using Taylor's theorem with the integral form of the remainder:
    $$
    q(x) = q(x_{j+\frac 1 2})+q'(x_{j+\frac 1 2})(x-x_{j+\frac 1 2}) + \frac 1 2 \int_{x_{j+\frac 1 2}}^x q''(t) \left(x-t\right) dt,
    $$
    we have
    \begin{align*}
        & \int_{x_j}^{x_{j+1}} q(x)\ dx 
        = \int_{x_j}^{x_{j+1}} \left( q(x_{j+\frac 1 2})+q'(x_{j+\frac 1 2})(x-x_{j+\frac 1 2}) + \frac 1 2 \int_{x_{j+\frac 1 2}}^x q''(t) \left(x-t\right) dt \right) dx
        \\
        & = h q(x_{j+\frac 1 2}) + \frac 1 2 \int_{x_j}^{x_{j+1}} dx \int_{x_{j+\frac 1 2}}^x q''(t) \left(x-t\right) dt
        \\
        & = hq(x_{j+\frac 1 2}) 
        + \frac 1 2 \int_{x_{j+\frac 1 2}}^{x_{j+1}} dt \int_t^{x_{j+1}}q''(t) \left(x-t\right) dx 
        - \frac 1 2 \int_{x_j}^{x_{j+\frac 1 2}} dt \int_{x_j}^t q''(t) \left(x-t\right) dx
        \\
        & = hq(x_{j+\frac 1 2}) 
        + \frac 1 4 \int_{x_{j+\frac 1 2}}^{x_{j+1}} q''(t) \left(x_{j+1}-t\right)^2 dt 
        + \frac 1 4 \int_{x_j}^{x_{j+\frac 1 2}} q''(t) \left( x_j-t \right)^2 dt
        .
    \end{align*}
    Therefore, we can estimate that
    \begin{align} \label{eq.lte.ord2.pf.1}
    \notag
        & \left| \frac 1 h \int_{x_j}^{x_{j+1}} q \ dx - q(x_{j+\frac 1 2}) \right|
        = \frac{1}{4h} \left| \int_{x_{j+\frac 1 2}}^{x_{j+1}} q''(t) \left(x_{j+1}-t\right)^2 dt \right|
        + \frac{1}{4h} \left| \int_{x_j}^{x_{j+\frac 1 2}} q''(t) \left( t-x_j \right)^2 dt \right|
        \\
    \notag
        & \le \frac{1}{4h} \left( \int_{x_{j+\frac 1 2}}^{x_{j+1}} |q''(t)|^2 \ dt \int_{x_{j+\frac 1 2}}^{x_{j+1}} |x_{j+1}-t|^4 \ dt \right)^{\frac 1 2}
        + \frac{1}{4h} \left( \int_{x_j}^{x_{j+\frac 1 2}} |q''(t)|^2\ dt \int_{x_j}^{x_{j+\frac 1 2}} |t-x_j|^4 \ dt \right)^{\frac 1 2}
        \\
    \notag
        & = \frac{h^{\frac 3 2}}{16 \sqrt{10} } \left( \|q''\|_{L^2[x_j, x_{j+\frac 1 2}]} + \|q''\|_{L^2[x_{j+\frac 1 2}, x_{j+1}]} \right)
        \\
        & \le \frac{h^{\frac 3 2}}{16 \sqrt 5} |q|_{H^2[x_j,x_{j+1}]}.
    \end{align}
    For any $u\in H^3(\Omega)$, set $q=u'\in H^2(\Omega)$. Following the estimate \eqref{eq.lte.ord2.pf.1}, we know that
    $$
    \left| (\mathsf G Q_C u - P_\mathcal N(u'))^{j+\frac 1 2} \right|
    = \left| \frac{1}{h}\int_{x_j}^{x_{j+1}} u'\ dx - u'(x_{j+\frac 1 2}) \right|
    \le Ch^{\frac 3 2}|u'|_{H^2[x_j,x_{j+1}]} = Ch^{\frac 3 2} |u|_{H^3[x_j,x_{j+1}]} ,
    $$
    where $C = \frac{1}{16\sqrt 5}$. Therefore,
    $$
    \left\| \mathsf G Q_\mathcal C u - P_\mathcal N (u') \right\|_{0,h} 
    = \left(\sum_j h\left| (\mathsf G Q_C u - P_\mathcal N(u'))^{j+\frac 1 2} \right|^2 \right)^{\frac 1 2}
    \le Ch^2 |u|_{H^3(\Omega)}
    $$
    for any $u\in H^3(\Omega)$, which is the conclusion (\ref{eq.trunerr.1d.ord2}a).
    Similarly, (\ref{eq.trunerr.1d.ord2}b) holds.
\end{proof}

For the high-order case, however, the low-order gap between pointwise values and cell averages, as shown in \eqref{eq.lte.ord2.pf.1}, limits the order of accuracy of the $(P_\mathcal N, Q_\mathcal C)$ pair of reductions used in the error analysis. Our goal is to build a pair of reductions that both keep \eqref{eq.1d.commu.ord2} commutative and improve \eqref{eq.trunerr.1d.ord2} into the high order we need. As the preparation work, we prove a high-order local truncation showing that operators $\mathsf LQ_\mathcal C$ and $\mathsf RQ_\mathcal N$ mimic the pointwise values using cell averages.

\begin{corollary}  \label{cor.trun.err.1D.M}
    The following estimates hold:
    \begin{align*}
        \left\| (\mathsf L Q_\mathcal N - P_\mathcal N) u \right\|_{0,h} 
        & \le Ch^{K} |u|_{H^{K}(\Omega)} ,
        && \forall u\in H^{K}(\Omega),
        \\
        \left\| (\mathsf R Q_\mathcal C - P_\mathcal N) v \right\|_{0,h} 
        & \le Ch^{K} |v|_{H^{K}(\Omega)} ,
        && \forall v\in H^{K}(\Omega).
    \end{align*}
    where $C$ is a constant independent with $u$, $v$ and $h$.
\end{corollary}
\begin{proof}
    Set $c = \frac{1}{L}\int_\Omega u(y)\ dy$ and $U(x) = \int_0^x u(y)\ dy - cx$. Then $U\in H^1(\Omega)$ when $u\in L^2(\Omega)$, and $U\in H^{K+1}(\Omega)$ when $u\in H^{K}(\Omega)$. Moreover,
    $$
    u = U' + c.
    $$
    Therefore,
    \begin{align*}
    \mathsf L Q_\mathcal N u 
    & = \mathsf L Q_\mathcal N (U'+c)
    = \mathsf L Q_\mathcal N U' + c \mathsf L \bm 1
    = \mathsf L \mathsf G P_\mathcal C U + c\bm 1
    = \mathcal G P_\mathcal C U + c\bm 1
    \\
    & = e(U) + P_\mathcal{N} U' + c\bm 1
    = e(U) + P_\mathcal{N} (U'+c)
    = e(U) + P_\mathcal{N} u.
    \end{align*}
    Using Lemma \ref{lem.trun.err.1D} we have
    \begin{align*}
    \left\| (\mathsf L Q_\mathcal N - P_\mathcal N) u \right\|_{0,h} 
    & \le \|e(U)\|_{0,h}
    \le Ch^{K} |U|_{H^{K+1}(\Omega)} 
    \le Ch^{K} |u|_{H^{K}(\Omega)}.
    \end{align*}
    Similarly, 
    $$
		\left\| (\mathsf R Q_\mathcal C - P_\mathcal N) v \right\|_{0,h} 
        \le Ch^{K} |v|_{H^{K}(\Omega)} ,
    $$ 
    for any $v\in H^{K}(\Omega)$.
\end{proof}

In Lemma \ref{lem.communitive.1D.highord} we propose the structure-preserving high order reductions $(P_\mathcal C,\mathsf L Q_\mathcal N)$ and $(P_\mathcal N,\mathsf R Q_\mathcal C)$. We show their high-order local truncation error estimates in the following lemma.

\begin{lemma} \label{cor.trun.err.1D.qtype}
    Define the local truncation errors
    \begin{align*}
        & e_*(u) = \mathcal G \mathsf R Q_\mathcal C u - P_\mathcal N u',
        && e_*(u)^j = \sum_{k\ell} \mathcal G^j_{k+\frac 1 2} \mathsf R^{k+\frac 1 2}_{\ell+\frac 1 2} \left. \frac{1}{h}\int_{x_\ell}^{x_{\ell+1}}u\left(x\right)dx \right. - u'\left( x_j \right),
        \\
        & \epsilon_*(v) = \mathcal D \mathsf L Q_\mathcal N v - P_\mathcal C v',
        && \epsilon_*(v)^{j+\frac 1 2} = \sum_{k\ell} \mathcal D^{j+\frac 1 2}_k \mathsf R^k_\ell \left. \frac{1}{h}\int_{x_{\ell-\frac 1 2}}^{x_{\ell+\frac 1 2}}v\left(x\right)dx \right. - v'\left( x_{j+\frac 1 2} \right).
    \end{align*}
    Then the following estimates hold:
    \begin{align*}
        & \| e_*(u) \|_{0,h} \le Ch^{K} |u|_{H^{K+1}(\Omega)} ,
        && \forall u\in H^{K+1}(\Omega),
        \\
        & \|\epsilon_*(v)\|_{0,h} \le Ch^{K} |v|_{H^{K+1}(\Omega)} ,
        && \forall v\in H^{K+1}(\Omega),
    \end{align*}
    where $C$ is a constant independent with $u$, $v$ and $h$.
\end{lemma}

\begin{proof}
	Set $U(x) = \frac{1}{h}\int_{-\frac h 2}^{\frac h 2}u\left(x + \xi\right)d\xi$. Then, $U\in H^1(\Omega)$ when $u\in L^2(\Omega)$, and $U\in H^{K+2}(\Omega)$ when $u\in H^{K+1}(\Omega)$. Moreover, it is easy to check that
	\begin{align*}
	& Q_\mathcal N u = P_\mathcal N U,
	&& Q_\mathcal C u = P_\mathcal C U,
	\\& Q_\mathcal N u' = P_\mathcal N U',
	&& Q_\mathcal C u' = P_\mathcal C U',
	\\& | U |_{H^k(\Omega)} \le |u|_{H^k(\Omega)},
	&& \forall k \ge 0.
	\end{align*}
	Then,
	\begin{align*}
	e_*(u)
	& = \mathcal G \mathsf R Q_\mathcal C u - P_\mathcal N u'
	= \mathsf{L G R} Q_\mathcal C u - P_\mathcal N u'
	= \mathsf L \mathcal G P_\mathcal C U - \mathsf L P_\mathcal N U' + \mathsf L Q_\mathcal N u' - P_\mathcal N u'
	\\
	& = \mathsf L e(U) + \left(\mathsf L Q_\mathcal N - P_\mathcal N \right) u'
	.
	\end{align*}
	Using the error estimates in Lemma \ref{lem.trun.err.1D} and Corollary \ref{cor.trun.err.1D.M}, we can estilate that
	\begin{align*}
	\|e_*(u)\|_{0,h}
	& \le \|\mathsf L e(U)\|_{0,h} + \| \left(\mathsf L Q_\mathcal N - P_\mathcal N \right) u' \|_{0,h}
	\le \|\mathsf L\|_h \|e(U)\|_{0,h} + \| \left(\mathsf L Q_\mathcal N - P_\mathcal N \right) u' \|_{0,h}
	\\
	& \le Ch^K |U|_{H^{K+1}(\Omega)} + Ch^{K} |u'|_{H^{K}(\Omega)}
    \le Ch^{K}  |u|_{H^{K+1}(\Omega)} .
	\end{align*}
	Similarly, $\|\epsilon_*(v)\|_{0,h} \le Ch^{K} |v|_{H^{K+1}(\Omega)} $ for any $v\in H^{K+1}(\Omega)$.
\end{proof}

\subsection{Local truncation errors in the high-dimensional case}

We propose a local truncation error analysis for the 3D mimetic operators, showing that the structure-preserving reduction operators $\bm{\mathsf H}_j \mathbf R_j$ and $\bm{\mathsf H}^j \mathbf R^j$ retain high accuracy.

\begin{lemma} \label{lem.trunerr.3d}
	The following local truncational error equations hold for any $u\in H^{K+1}(\Omega)$, $\bm p, \bm q\in H^{K+1}(\Omega)^3$:
	\begin{subequations} \label{eq.trunerr.3d}
	\begin{align}
		\left\| \nabla^h \bm{\mathsf H}_3 \mathbf R_3 u - \bm{\mathsf H}_2 \mathbf R_2 \nabla u \right\|_{0,h} 
		& \le Ch^K |u|_{H^{K+1}(\Omega)} ,
		\\
		\left\| \operatorname{\mathbf{curl}}^h \bm{\mathsf H}_2 \mathbf R_2 \bm p - \bm{\mathsf H}_1 \mathbf R_1 \operatorname{\mathbf{curl}} \bm p \right\|_{0,h} 
		& \le Ch^K |\bm p|_{H^{K+1}(\Omega)} ,
		\\
		\left\| \operatorname{div}^h \bm{\mathsf H}_1 \mathbf R_1 \bm q - \mathbf R_0 \operatorname{div} \bm q \right\|_{0,h}
		& \le Ch^K |\bm q|_{H^{K+1}(\Omega)} ,
		\\
		\left\| \nabla_h \bm{\mathsf H}^3 \mathbf R^3 u - \bm{\mathsf H}^2 \mathbf R^2 \nabla u \right\|_{0,h} 
		& \le Ch^K |u|_{H^{K+1}(\Omega)} ,
		\\
		\left\| \operatorname{\mathbf{curl}}_h \bm{\mathsf H}^2 \mathbf R^2 \bm p - \bm{\mathsf H}^1 \mathbf R^1 \operatorname{\mathbf{curl}} \bm p \right\|_{0,h} 
		& \le Ch^K |\bm p|_{H^{K+1}(\Omega)} ,
		\\
		\left\| \operatorname{div}_h \bm{\mathsf H}^1 \mathbf R^1 \bm q - \mathbf R^0 \operatorname{div} \bm q \right\|_{0,h}
		& \le Ch^K |\bm q|_{H^{K+1}(\Omega)} ,
	\end{align}
	\end{subequations}
	where $C$ is a constant independent with $h$, $u$, $\bm p$ and $\bm q$.
\end{lemma}

\begin{proof}
    We only give the proof of (\ref{eq.trunerr.3d}a).    The other five inequalities can be proven similarly. For simplify we note $\iiint\limits_{\eta\beta\gamma} = \int_{x_{\eta-\frac 1 2}}^{x_{\eta+\frac 1 2}} \int_{y_{\beta-\frac 1 2}}^{y_{\beta+\frac 1 2}} \int_{z_{\gamma-\frac 1 2}}^{z_{\gamma+\frac 1 2}}$ and $\iint\limits_{\beta\gamma} = \int_{y_{\beta-\frac 1 2}}^{y_{\beta+\frac 1 2}} \int_{z_{\gamma-\frac 1 2}}^{z_{\gamma+\frac 1 2}}$, then
    \begin{align*}
        & \quad \left( \nabla^h \bm{\mathsf H}_3 \mathbf R_3 - \bm{\mathsf H}_2 \mathbf R_2 \nabla \right)u_x^{(i+\frac 1 2)jk}
        \\
        & = \sum_{\xi\eta\beta\gamma} \left( 
            (\mathcal D_x)^{i+\frac 1 2}_\xi (\mathsf L_x)^\xi_\eta (\mathsf L_y)^j_\beta (\mathsf L_z)^k_\gamma \frac{1}{h_x h_y h_z} \iiint\limits_{\eta\beta\gamma} u\ dxdydz 
            - (\mathsf L_y)^j_\beta (\mathsf L_z)^k_\gamma \frac{1}{h_y h_z}\iint\limits_{\beta\gamma} \frac{\partial u}{\partial x}\left(x_{i+\frac 1 2},y,z\right) dydz
        \right)
        \\
        & = \sum_{\xi\eta\beta\gamma} \frac{1}{h_y h_z} (\mathsf L_y)^j_\beta (\mathsf L_z)^k_\gamma \iint\limits_{\beta\gamma} \left( (\mathcal D_x)_\xi^{i+\frac 1 2} (\mathsf L_x)^\xi_\eta \frac{1}{h_x}\int_{x_{\eta-\frac 1 2}}^{x_{\eta+\frac 1 2}}u(x,y,z)\ dx - \frac{\partial u}{\partial x}\left(x_{i+\frac 1 2},y,z\right) \right) dydz
        \\
        & = \sum_{\xi\eta\beta\gamma} \frac{1}{h_y h_z} (\mathsf L_y)^j_\beta (\mathsf L_z)^k_\gamma \iint\limits_{\beta\gamma} \epsilon_*\big(u(\cdot,y,z)\big)^{i+\frac 1 2} dydz.
    \end{align*}
    Similar structures can be given in the direction of $y$ and $z$. Using 1D local truncation errors in Lemma \ref{cor.trun.err.1D.qtype} we know that: for any $u\in H^{K+1}(\Omega)$, 
    $$
	\left\| \nabla^h \bm{\mathsf H}_3 \mathbf R_3 u - \bm{\mathsf H}_2 \mathbf R_2 \nabla u \right\|_{0,h} 
	\le Ch^K |u|_{H^{K+1}(\Omega)} .
    $$
    Following a similar process, we can prove that estimates (\ref{eq.trunerr.3d}b)-(\ref{eq.trunerr.3d}f) hold.
 \end{proof}
 
Classical mimetic difference analysis focuses on the local truncational errors in the point-value sense, such as
$$
\left| \nabla_h u^{i(j+\frac 1 2)(k+\frac 1 2)}_x - u\left(x_i,y_{j+\frac 1 2}, z_{k+\frac 1 2}\right) \right| \le Ch^K.
$$
Such a type of local truncational error estimate also holds in our problems and can also provide high-order error analysis. 
We omit the analysis of the point-value local truncational error and only focus on the error analysis with reduction operators $\bm{\mathsf H}_j \mathbf R_j$ and $\bm{\mathsf H}^j \mathbf R^j$ since we care more about keeping physical properties, such as the consistency of quantities.
Still however, we show the local truncation error conclusions as follows to show the connection between classical point-value reductions and our structure-preserving reductions.

\begin{lemma}\label{lem.trunerr.3d.p}
    The following local truncation error equations hold:
    \begin{align*}
         \| \nabla_h \mathbf R^0 u - \mathcal{P_E} \nabla u \|_{0,h} 
         & \le Ch^{K}  |u|_{H^{K+1}(\Omega)} ,
        && \forall u\in H^{K+1}(\Omega),
        \\
         \| \operatorname{div}_h \mathcal{P_S} \bm p - \mathbf R_0 \operatorname{div} \bm p \|_{0,h} 
         & \le Ch^{K} |\bm p|_{H^{K+1}(\Omega)} ,
        && \forall \bm p\in H^{K+1}(\Omega)^3,
        \\
         \| \nabla^h \mathbf R_0 u - \mathcal{P_S} \nabla u \|_{0,h} 
         & \le Ch^{K}  |u|_{H^{K+1}(\Omega)} ,
        && \forall u\in H^{K+1}(\Omega),
        \\
         \|\operatorname{div}^h \mathcal{P_E} \bm p - \mathbf R^0 \operatorname{div} \bm p\|_{0,h}
         & \le Ch^{K} |\bm p|_{H^{K+1}(\Omega)} ,
        && \forall \bm p\in H^{K+1}(\Omega)^3,
    \end{align*}
    where $C$ is a constant independent with $h$, $u$ and $\bm p$.
\end{lemma}

\begin{lemma} \label{lem.trunerr.3d.M}
	The following local truncation error equations hold:
	\begin{align*}
		\left\| (\bm{\mathsf H}_1 \mathbf R_1 - \mathcal{P_S})\bm p \right\|_{0,h}
		& \le Ch^{K} |\bm p|_{H^{K}(\Omega)} ,
		&& \forall \bm p\in H^{K}(\Omega)^3,
		\\
		\left\| (\bm{\mathsf H}_2 \mathbf R_2 - \mathcal{P_E})\bm p \right\|_{0,h}
		& \le Ch^{K} |\bm p|_{H^{K}(\Omega)} ,
		&& \forall \bm p\in H^{K}(\Omega)^3,
		\\
		\left\| (\bm{\mathsf H}^1 \mathbf R^1 - \mathcal{P_E})\bm p \right\|_{0,h}
		& \le Ch^{K} |\bm p|_{H^{K}(\Omega)} ,
		&& \forall \bm p\in H^{K}(\Omega)^3,
		\\
		\left\| (\bm{\mathsf H}^2 \mathbf R^2 - \mathcal{P_S})\bm p \right\|_{0,h}
		& \le Ch^{K} |\bm p|_{H^{K}(\Omega)} ,
		&& \forall \bm p\in H^{K}(\Omega)^3,
	\end{align*}
	where $C$ is a constant independent with $h$ and $\bm p$.
\end{lemma}

The proofs of Lemmas \ref{lem.trunerr.3d.p} and \ref{lem.trunerr.3d.M} are similar to Lemmas \ref{cor.trun.err.1D.M} and \ref{lem.trunerr.3d}, so we omit them.

\section{Error analysis of the MD schemes}
\label{se:md-e}

In this section, we study MD schemes for several problems: Poisson's equation, the diffusion-reaction equation, the acoustic equation, and Maxwell's equations. For each problem, we construct the MD scheme, prove its convergence, and establish additional properties of the scheme.

For all the problems under consideration, we impose periodic boundary conditions:
\begin{itemize}
    \item The periodic boundary of $u$ and $\frac{\partial u}{\partial \bm n}$ for the Poisson's equation \eqref{eq.Poisson.2D} and the diffusion-reaction equation \eqref{eq.DiffuRe};
    \item The periodic boundary of $p$ and $\bm v\cdot\bm n$ for the acoustic problem \eqref{eq.acoustic};
    \item The periodic boundary of $\bm E\times\bm n$ and $\bm B\times \bm n$ for Maxwell's equations \eqref{eq.maxwell}.
\end{itemize}
Here, $\bm n$ stands for the unit external normal vector.

\subsection{Poisson's equation}

We study Poisson's equation in the three-dimensional case, written as follows: Find $u\in H^1(\Omega)$ s.t.
\begin{align}
    & -\operatorname{div} (a \nabla u)
    = f, && \text{in } \Omega, 
    \label{eq.Poisson.2D}
\end{align}
where $L_x,L_y,L_z>0$, $a(x,y,z)\in L^\infty(\Omega)$ and there exists two constants $\underline{a},\bar a\in(0,\infty)$ independent with the point $(x,y,z)$ such that $\underline{a} \le a(x,y,z) \le \bar a$, a.e. in $\Omega$. To ensure the well-posedness of the problem, the condition
$$
\int_\Omega u \ dx = 0
$$
is implied.

The MD scheme for Poisson's equation \eqref{eq.Poisson.2D} is: Find $u_h\in\mathcal C$ s.t.
\begin{align}
    & -\operatorname{div}^h \mathcal A \nabla_h u_h 
    = \mathbf R_0 f
    ,
    \label{eq.scheme.2d.poisson}
\end{align}
where $\mathcal A$ is a diagonal matrix whose elements are point values of $a$ on those face DOFs:
\begin{align}\label{eq.def.A.2d}
    & \mathcal A : \mathcal S \to \mathcal S,
    && \mathcal A_\alpha^\beta = \begin{cases}
        a(x_i,y_{j+\frac 1 2},z_{k+\frac 1 2}), & \alpha = \beta = (x;i, j+\frac 1 2, k+\frac 1 2), \\
        a(x_{i+\frac 1 2},y_j,z_{k+\frac 1 2}), & \alpha = \beta = (y;i+\frac 1 2, j, k+\frac 1 2), \\
        a(x_{i+\frac 1 2},y_{j+\frac 1 2},z_k), & \alpha = \beta = (z;i+\frac 1 2, j+\frac 1 2, k), \\
        0, & \alpha\ne\beta.
    \end{cases}
\end{align}
This also leads to $\|\mathcal A\|_h \le \bar a$ and $\|\mathcal A^{-1}\|_h \le \underline{a}^{-1}$. Also, for the insurance of the well-posedness of the problem, the condition
$$
\sum_{ijk} \bar h^3 u_h^{(i+\frac 1 2)(j+\frac 1 2)(k+\frac 1 2)} = 0
$$
is implied with a Lagrange multiplier.

Here we show the error estimates for the MD scheme \eqref{eq.scheme.2d.poisson}.

\begin{theorem} \label{thm.err.PoissonEq}
    Assume that $u\in H^{K+2}(\Omega)$ is the solution of the Poisson's equation \eqref{eq.Poisson.2D}, and $u_h\in\mathcal C$ is the solution of the MD scheme \eqref{eq.scheme.2d.poisson}. Assume the coefficient $a\in W^{K+1,\infty}(\Omega)$. Then the following error estimates hold:
    \begin{align*}
        \left\| \nabla_h u_h - \bm{\mathsf H}_1 \mathbf R_1 \nabla u \right\| 
        & \le Ch^K \|u\|_{H^{K+2}(\Omega)} ,
        \\
        \inf_{c\in\mathbb R} \left\| u_h - \mathbf R_0 u - c \bm 1_\mathcal C \right\| 
        & \le Ch^K \|u\|_{H^{K+2}(\Omega)} ,
    \end{align*}
    where $C$ is a constant independent with $u$ and $h$.
\end{theorem}

\begin{proof}
    First, we set the parameters 
    \begin{align} \label{eq.pf.poisson.err.0}
        & \mu = \sum_{ijk} \bar h^3 u\left( x_{i+\frac 1 2}, y_{j+\frac 1 2}, z_{k+\frac 1 2} \right),
        && \mu_h = \sum_{ijk} \bar h^3 u_h^{(i+\frac 1 2)(j+\frac 1 2)(k+\frac 1 2)},
        && c = \mu_h - \mu.
    \end{align}
    Thus, we know that
    \begin{align*}
        & \sum_{ijk}\left( \mathbf R_0 u - \mu \bm 1_\mathcal C \right)^{(i+\frac 1 2)(j+\frac 1 2)(k+\frac 1 2)} = 0,
        && \sum_{ijk}\left( u_h - \mu_h \bm 1_\mathcal C \right)^{(i+\frac 1 2)(j+\frac 1 2)(k+\frac 1 2)} = 0.
    \end{align*}
    Set $\bm p = a \nabla u$ and $\bm p_h = \mathcal A \nabla_h u_h$, then we get the local truncation error equation of the mixed form as follows:
    \begin{align}
        \notag
        \bm p_h - \bm{\mathsf H}_1 \mathbf R_1 \bm p 
        & = \mathcal A \nabla_h u_h - \bm{\mathsf H}_1 \mathbf R_1 (a\nabla u)
        \\
        \notag
        & = \mathcal A \left( \nabla_h u_h - \bm{\mathsf H}_1 \mathbf R_1 \nabla u \right) + \mathcal A \bm{\mathsf H}_1 \mathbf R_1 \nabla u - \bm{\mathsf H}_1 \mathbf R_1(a\nabla u)
        \\
        & = \mathcal A \nabla_h (u_h - \mathbf R_0 u) 
        + \mathcal A (\bm{\mathsf H}_1 \mathbf R_1-\mathcal{P_S})(\nabla u) 
        - (\bm{\mathsf H}_1 \mathbf R_1 - \mathcal{P_S})(a \nabla u).
        \label{eq.possion.localtruncation.1}
    \end{align}
    Similarly, using $\operatorname{div}\bm p = -f$ we know that
    \begin{equation}\label{eq.possion.localtruncation.2}
        \bm 0 = \operatorname{div}^h \bm p_h - \mathbf R_0 \operatorname{div} (\bm p)
        = \operatorname{div}^h \left(\bm p_h - \bm{\mathsf H}_1 \mathbf R_1 \bm p \right) 
        + \left( \operatorname{div}^h \bm{\mathsf H}_1 \mathbf R_1 \bm p - \mathbf R_0 \operatorname{div} \bm p \right).
    \end{equation}
    For convenience, we note the error terms
    \begin{align}
    	\notag
    	& \bm e_h^1(u) = (\bm{\mathsf H}_1 \mathbf R_1-\mathcal{P_S})(\nabla u),
    	\\
    	\notag
    	& \bm e_h^2(u) = (\bm{\mathsf H}_1 \mathbf R_1 - \mathcal{P_S})(a \nabla u),
    	\\
    	& \epsilon_h(\bm p) = \operatorname{div}^h \bm{\mathsf H}_1 \mathbf R_1 \bm p - \mathbf R_0 \operatorname{div} \bm p.
    	\label{eq.poisson.error.term}
    \end{align}
    Using the results in Lemmas \ref{lem.trunerr.3d} and \ref{lem.trunerr.3d.M}, we can estimate that
    \begin{align}
    \notag
    \| \bm e_h^1(u) \|_{0,h}
    & \le Ch^K \|\nabla u\|_{H^{K}(\Omega)} 
    \le Ch^K \| u \|_{H^{K+1}(\Omega)},
    \\
    \notag
    \| \bm e_h^2(u) \|_{0,h}
    & \le Ch^K \|a\nabla u\|_{H^{K}(\Omega)} 
    \le Ch^K \|a\|_{W^{K,\infty}(\Omega)} \| u \|_{H^{K+1}(\Omega)} ,
    \\
    \|\epsilon_h(\bm p)\|_{0,h}
    & \le Ch^K \|\bm p\|_{H^{K+1}(\Omega)} 
    \le Ch^K \|a\|_{W^{K+1,\infty}(\Omega)} \| u \|_{H^{K+2}(\Omega)} 
    .
    \label{eq.poisson.error.term.2}
    \end{align}
    Using \eqref{eq.possion.localtruncation.1} and \eqref{eq.possion.localtruncation.2} and $\nabla_h \bm 1_\mathcal C$, we know that
    \begin{align*}
    & \quad\ ( \bm p_h - \bm{\mathsf H}_1 \mathbf R_1 \bm p )^T \mathcal A^{-1} ( \bm p_h - \bm{\mathsf H}_1 \mathbf R_1 \bm p )
    \\
    & = ( \bm p_h - \bm{\mathsf H}_1 \mathbf R_1 \bm p )^T \mathcal A^{-1} \big( \mathcal A \nabla_h (u_h - \mathbf R_0 u) 
        + \mathcal A (\bm{\mathsf H}_1 \mathbf R_1-\mathcal{P_S})(\nabla u) 
        - (\bm{\mathsf H}_1 \mathbf R_1 - \mathcal{P_S})(a \nabla u) \big)
	\\
	& = ( \bm p_h - \bm{\mathsf H}_1 \mathbf R_1 \bm p )^T \nabla_h (u_h - \mathbf R_0 u - c\bm 1_\mathcal C ) + ( \bm p_h - \bm{\mathsf H}_1 \mathbf R_1 \bm p )^T \big( \bm e_h^1(u) - \mathcal A^{-1} \bm e_h^2(u) \big)
	\\
	& = - (u_h - \mathbf R_0 u - c\bm 1_\mathcal C)^T \operatorname{div}^h ( \bm p_h - \bm{\mathsf H}_1 \mathbf R_1 \bm p ) + ( \bm p_h - \bm{\mathsf H}_1 \mathbf R_1 \bm p )^T \big( \bm e_h^1(u) - \mathcal A^{-1} \bm e_h^2(u) \big)
	\\
	& = (u_h - \mathbf R_0 u - c\bm 1_\mathcal C)^T \epsilon_h(\bm p) + ( \bm p_h - \bm{\mathsf H}_1 \mathbf R_1 \bm p )^T \big( \bm e_h^1(u) - \mathcal A^{-1} \bm e_h^2(u) \big)
	.
    \end{align*}
    Therefore,
    \begin{align}
    \notag
    & \quad\ 
    \bar a^{-1} \left\| \bm p_h - \bm{\mathsf H}_1 \mathbf R_1 \bm p \right\|_{0,h}^2
    \\
    \notag
    & \le \bar h^3 ( \bm p_h - \bm{\mathsf H}_1 \mathbf R_1 \bm p )^T \mathcal A^{-1} ( \bm p_h - \bm{\mathsf H}_1 \mathbf R_1 \bm p )
    \\
    \notag
    & = \bar h^3 (u_h - \mathbf R_0 u - c\bm 1_\mathcal C)^T \epsilon_h(\bm p) + \bar h^3 ( \bm p_h - \bm{\mathsf H}_1 \mathbf R_1 \bm p )^T \big( \bm e_h^1(u) - \mathcal A^{-1} \bm e_h^2(u) \big)
    \\
    & \le \left\| u_h - \mathbf R_0 u - c\bm 1_\mathcal C \right\|_{0,h} \left\| \epsilon_h(\bm p) \right\|_{0,h} 
    + \left\| \bm p_h - \bm{\mathsf H}_1 \mathbf R_1 \bm p \right\|_{0,h} \left( \left\| \bm e_h^1(u) \right\|_{0,h} + \underline{a}^{-1} \left\| \bm e_h^2(u) \right\|_{0,h} \right)
    .
    \label{eq.pf.poisson.err.1}
    \end{align}
    On the other hand, using \eqref{eq.pf.poisson.err.0} and Lemma \ref{lem.poincare.3d} we can turn \eqref{eq.pf.poisson.err.1} into
	\begin{align}
	\notag
	& \quad\ 
	\| u_h - \mathbf R_0 u - c \bm 1_\mathcal C \|_{0,h}
	\le C_{\mathsf{grad}} \| \nabla_h^{(2)} ( u_h - \mathbf R_0 u - c \bm 1_\mathcal C) \|_{0,h}
	\\
	\notag
	& \le C_{\mathsf{grad}} \| (\bm{\mathsf H}_1)^{-1}\|_h \| \bm{\mathsf H}_1 \nabla_h^{(2)} ( u_h - \mathbf R_0 u - c \bm 1_\mathcal C) \|_{0,h}
	= C_{\mathsf{grad}} \| (\bm{\mathsf H}_1)^{-1}\|_h \| \nabla_h ( u_h - \mathbf R_0 u - c \bm 1_\mathcal C) \|_{0,h}
	\\
	\notag
	& = C_{\mathsf{grad}} \| (\bm{\mathsf H}_1)^{-1}\|_h \| \nabla_h ( u_h - \mathbf R_0 u ) \|_{0,h}
	\le C_{\mathsf{grad}} \| (\bm{\mathsf H}_1)^{-1}\|_h \underline{a}^{-1} \| \mathcal A \nabla_h ( u_h - \mathbf R_0 u ) \|_{0,h}
	\\
	& \le C_{\mathsf{grad}} \| (\bm{\mathsf H}_1)^{-1}\|_h \underline{a}^{-1} \left( 
	\| \bm p_h - \bm{\mathsf H}_1 \mathbf R_1 \bm p \|_{0,h}
        + \bar a \| \bm e_h^1(u) \|_{0,h}
        + \| \bm e_h^2(u) \|_{0,h}
    \right)
    .
    \label{eq.pf.poisson.err.2}
	\end{align}
	Since $\| (\bm{\mathsf H}_1)^{-1}\|_h$ is bounded independent with $h$, combining \eqref{eq.pf.poisson.err.1} and \eqref{eq.pf.poisson.err.2} and using Young's inequality we know that
	\begin{align*}
        \left\| \bm p_h - \bm{\mathsf H}_1 \mathbf R_1 \bm p \right\| 
        & \le Ch^K \|u\|_{H^{K+2}(\Omega)} ,
        \\
        \left\| u_h - \mathbf R_0 u - c \bm 1_\mathcal C \right\| 
        & \le Ch^K \|u\|_{H^{K+2}(\Omega)}  ,
    \end{align*}
    For the discrete $H^1$ error, we can also estimate that
    \begin{align*}
    \|\nabla_h u_h & - \bm{\mathsf H}_1 \mathbf R_1 \nabla u\|_{0,h}
    = \| \nabla_h (u_h - \mathbf R_0 u) \|_{0,h}
    \le \underline{a}^{-1} \| \mathcal A \nabla_h (u_h - \mathbf R_0 u) \|_{0,h}
    \\
    & \le \underline{a}^{-1} \left( \|\bm p_h-\bm{\mathsf H}_1 \mathbf R_1 \bm p\|_{0,h} + \bar a \|\bm e_h^1(\nabla u)\|_{0,h} + \|\bm e_h^2(u)\|_{0,h} \right)
    \le Ch^K \|u\|_{H^{K+2}(\Omega)} .
    \end{align*}
    where the constants $C$ are constants that may depend on $\Omega$ and $a$, but always independent with $u$ and $h$. 
\end{proof}

\subsection{The diffusion-reaction equation}
In this section, we study the diffusion-reaction equation, taking the three-dimensional case as an example:
\begin{align}
    & -\operatorname{div} (a \nabla u) + c u = f, && \text{in } \Omega.
    \label{eq.DiffuRe}
\end{align}
Here $a(x,y,z),c(x,y,z)\in L^\infty(\Omega)$ and there exists constants $\bar a,\underline{a},\bar c,\underline c\in(0,+\infty)$ s.t. $\underline a\le a(x,y,z) \le \bar a$ and $\underline c\le c(x,y,z) \le \bar c$ for a.e. $x\in\Omega$.

The MD scheme for problem \eqref{eq.DiffuRe} is: Find $u_h \in \mathcal C$ s.t.
\begin{equation} \label{eq.sch.DiffuRe}
    \left( -\operatorname{div}^h \mathcal A \nabla_h + \mathcal M \right) u_h = \mathbf R_0 f,
\end{equation}
where $\mathcal A:\mathcal S \to \mathcal S$ is a diagonal matrix of values of $a$, whose definition can be found in \eqref{eq.def.A.2d}; $\mathcal M:\mathcal C \to \mathcal C$ is a diagonal matrix of values of $c$, defined by 
\begin{align*}
   & \mathcal M^{(i+\frac 1 2)(k+\frac 1 2)(m+\frac 1 2)}_{(j+\frac 1 2)(l+\frac 1 2)(n+\frac 1 2)} = \begin{cases}
        c\left(x_{i+\frac 1 2},y_{k+\frac 1 2},z_{m+\frac 1 2}\right), & \text{when } i=j,\ k=l, \text{ and } m = n, \\
        0, & \text{others}.
    \end{cases}
\end{align*}

We propose the following error estimate theorem for the numerical scheme \eqref{eq.sch.DiffuRe}:

\begin{theorem} \label{thm.err.diffreEq}
    Assume that $u\in H^{K+2}(\Omega)$ is the solution to problem \eqref{eq.DiffuRe} and $u_h\in\mathcal C$ is the solution to the MD scheme \eqref{eq.sch.DiffuRe}. Suppose that $a\in W^{K+1,\infty}(\Omega)$, then
    \begin{align*} 
        \left\| \bm{\mathsf H}_1 \mathbf R_1 \nabla u - \nabla_h u_h  \right\|_{0,h}
        & \le C h^{K} \|u\|_{H^{K+2}(\Omega)} ,
        &
        \left\| \mathbf R_0 u - u_h \right\|_{0,h}
        & \le C h^{K} \|u\|_{H^{K+2}(\Omega)} ,
    \end{align*}
    where $C$ is independent with $u$ and $h$.
\end{theorem}

\begin{proof}
	Let $\bm p = a \nabla u$ and $\bm p_h = \mathcal A \nabla_h u_h$. Similar with Equations \eqref{eq.possion.localtruncation.1} and \eqref{eq.possion.localtruncation.2} we have the following local truncation errors:
    \begin{align} \label{eq.diffu.re.erreq}
    	\notag
        \bm p_h - \bm{\mathsf H}_1 \mathbf R_1 \bm p 
        & = \mathcal A \nabla_h (u_h - \mathbf R_0 u) 
        + \mathcal A (\bm{\mathsf H}_1 \mathbf R_1-\mathcal{P_S})(\nabla u) 
        - (\bm{\mathsf H}_1 \mathbf R_1 - \mathcal{P_S})(a \nabla u)
        \\
        & = \mathcal A \nabla_h (u_h - \mathbf R_0 u) 
        + \mathcal A \bm e_h^1(u) 
        - \bm e_h^2(u)
        ,
        \\
        \notag
        \mathcal M\left( u_h - \mathbf R_0 u \right) 
        & = \operatorname{div}^h \left(\bm p_h - \bm{\mathsf H}_1 \mathbf R_1 \bm p \right) 
        + \left( \operatorname{div}^h \bm{\mathsf H}_1 \mathbf R_1 \bm p - \mathbf R_0 \operatorname{div} \bm p \right)
        \\
        \notag
        & = \operatorname{div}^h \left(\bm p_h - \bm{\mathsf H}_1 \mathbf R_1 \bm p \right) 
        + \epsilon_h(\bm p),
    \end{align}
    where the truncation error terms $\bm e_h^1(u)$, $\bm e_h^2(u)$ and $\epsilon_h(\bm p)$ is defined in \eqref{eq.poisson.error.term}, and estimates in \eqref{eq.poisson.error.term} still hold. Therefore, we can estimate that
    \begin{align*}
    & \quad\ 
    \bar a^{-1} \left\| \bm p_h - \bm{\mathsf H}_1 \mathbf R_1 \bm p \right\|_{0,h}^2 + \underline{c} \left\| u_h - \mathbf R_0 u \right\|^2_{0,h}
    \\
    & \le \bar h^3 \left( \bm p_h - \bm{\mathsf H}_1 \mathbf R_1 \bm p \right)^T \mathcal A^{-1} \left( \bm p_h - \bm{\mathsf H}_1 \mathbf R_1 \bm p \right) + \bar h^3 \left( u_h - \mathbf R_0 u \right)^T \mathcal M \left( u_h - \mathbf R_0 u \right)
    \\
    & = \bar h^3 \left( \bm p_h - \bm{\mathsf H}_1 \mathbf R_1 \bm p \right)^T \left( 
    	\nabla_h (u_h - \mathbf R_0 u) 
        + \bm e_h^1(u) 
        - \mathcal A^{-1}  \bm e_h^2(u) 
	\right) 
	\\
	& \quad\ + \bar h^3 \left( u_h - \mathbf R_0 u \right)^T  \left( \operatorname{div}^h \left(\bm p_h - \bm{\mathsf H}_1 \mathbf R_1 \bm p \right) 
        + \epsilon_h(\bm p) \right)
    \\
    & = \bar h^3 \left( \bm p_h - \bm{\mathsf H}_1 \mathbf R_1 \bm p \right)^T \left( 
    	\bm e_h^1(u) 
        - \mathcal A^{-1}  \bm e_h^2(u) 
	\right) 
	+ \bar h^3 \left( u_h - \mathbf R_0 u \right)^T \epsilon_h(\bm p) 
	\\
	& \le \left\| \bm p_h - \bm{\mathsf H}_1 \mathbf R_1 \bm p \right\|_{0,h} \left( 
    	\| \bm e_h^1(u) \|_{0,h}
        + \underline{a}^{-1} \| \bm e_h^2(u) \|_{0,h}
	\right) 
	+
	\left\| u_h - \mathbf R_0 u \right\|_{0,h} \| \epsilon_h(\bm p) \|_{0,h}
	\\
	& \le \left( \bar a^{-1} \left\| \bm p_h - \bm{\mathsf H}_1 \mathbf R_1 \bm p \right\|_{0,h}^2 + \underline{c} \left\| u_h - \mathbf R_0 u \right\|^2_{0,h} \right)^{\frac 1 2}
	\left( 2 \bar a\| \bm e_h^1(u) \|_{0,h}^2
        + 2 \bar a \underline{a}^{-2} \| \bm e_h^2(u) \|_{0,h}^2 + \underline{c}^{-1} \| \epsilon_h(\bm p) \|_{0,h}^2 \right)^{\frac 1 2}
        .
    \end{align*}
    Using the estimates of $\bm e_h^1(u)$, $\bm e_h^2(u)$ and $\epsilon_h(\bm p)$, we know that
    \begin{align*}
    & \quad\ \bar a^{-1} \left\| \bm p_h - \bm{\mathsf H}_1 \mathbf R_1 \bm p \right\|_{0,h}^2 + \underline{c} \left\| u_h - \mathbf R_0 u \right\|_{0,h}^2
    \\
    & \le 
    2 \bar a\| \bm e_h^1(u) \|_{0,h}^2
    + 2 \bar a \underline{a}^{-2} \| \bm e_h^2(u) \|_{0,h}^2 + \underline{c}^{-1} \| \epsilon_h(\bm p) \|_{0,h}^2
    \\
    & \le C h^{2K} \|u\|_{H^{K+2}(\Omega)}^2.
    \end{align*}
    Thus,
    $$
    \left\| u_h - \mathbf R_0 u \right\|_{0,h}\le C h^{K} \|u\|_{H^{K+2}(\Omega)} .
    $$
    As for the discrete $H^1$ error estimates, using \eqref{eq.diffu.re.erreq} we have
    \begin{align*}
    \|\bm{\mathsf H}_1 \mathbf R_1 \nabla u & - \nabla_h u_h\|_{0,h}
    = \|\nabla_h(u_h-\mathbf R_0 u)\|_{0,h}
    \le \underline{a}^{-1} \| \mathcal A \nabla_h(u_h-\mathbf R_0 u)\|_{0,h}
    \\
    &
    \le \|\bm p_h - \bm{\mathsf H}_1 \mathbf R_1 \bm p\|_{0,h} + \bar a \|\bm e_h^1(u)\|_{0,h} + \|\bm e_h^2(u)\|_{0,h}
    \le C h^{K} \|u\|_{H^{K+2}(\Omega)},
    \end{align*}
    where constants $C$ may depend on $a$ and $c$ but always independent with $u$ and $h$. 
\end{proof}

\subsection{Acoustic problem}

In this section, we study the time-dependent acoustic problem with a periodic boundary condition: Find $p(t,\bm x)$ and $\bm v(t,\bm x)$ s.t.
\begin{align}
    & \frac{c^2}{\rho} \frac{\partial p}{\partial t} = -\operatorname{div} \bm{v} + f,
        && \text{in }\Omega \times [0,T], \notag \\
    & \rho\frac{\partial \bm v}{\partial t} = -\nabla p,
        && \text{in }\Omega \times [0,T], \notag \\
    & p(0, \bm x) = p_0(\bm x), \quad \bm v(0,\bm x) = \bm v_0(\bm x),
        && \text{for } x\in\Omega,
    \label{eq.acoustic}
\end{align}
where $c,\rho,T \in (0,\infty)$, the source term $f(t,\bm x)\in C^0_t L^2_x([0,T]\times\Omega)$, and the initial condition $p_0(\bm x)\in H^1(\Omega)$ and $\bm v_0(\bm x)\in\bm H(\operatorname{div},\Omega)$. We mainly consider the problem in the 3D case. The acoustic problems in other dimensions and their MD schemes have similar results.

The acoustic problem comes from the spread of the sound wave in fluid environments. Here, the variations $p$ and $\bm v$ stand for the relative pressure field and velocity of the wave; the parameter $c$ stands for the sound speed, $\rho$ stands for the density, and $f$ stands for the external force field. The linear acoustic equation \eqref{eq.acoustic} comes from the first-order approximation (called \textit{acoustic approximation}) to Euler's equation with small acoustic terms. The solution of the acoustic problem \eqref{eq.acoustic} satisfies the following curl-constant property:
\begin{align} 
& && \frac{\partial}{\partial t} \operatorname{curl} \bm v = 0, && \text{in 2D case}, \notag \\
& \text{or} && \frac{\partial}{\partial t} \operatorname{\mathbf{curl}} \bm v = 0, && \text{in 3D case} ,
\label{eq.acoustic.curlfree}
\end{align}
which means that if $\operatorname{\mathbf{curl}} \bm v_0 = 0$ for a.e. $x$, then $\operatorname{\mathbf{curl}} \bm v = 0$ for a.e. $t,x$. More properties, details and examples can be found in \cite{book.AcousticAnIntro}.

\subsubsection{MD scheme}

We propose the space half-discretized MD scheme for the acoustic problem \eqref{eq.acoustic} as follows: Find $p_h:[0,T]\to\mathcal C$ and $\bm v_h:[0,T]\to\mathcal S$ s.t.
\begin{align}
    &\frac{c^2}{\rho}\frac{\partial p_h}{\partial t} = -\operatorname{div}^h\bm v_h + \mathbf R_0 f, && t\in[0,T],
    \notag \\
    & \rho\frac{\partial \bm v_h}{\partial t} = -\nabla_h p_h, && t\in[0,T],
    \notag \\
    & p_h|_{t=0} = \mathbf R_0 p_0,
    \notag \\
    & \bm v_h|_{t=0} = \bm{\mathsf H}_1 \mathbf R_1 \bm v_0.
    \label{eq.sch.acoustic}
\end{align}

\begin{remark}
    Since the acoustic problem \eqref{eq.acoustic} is time-dependent, time discretization is also required in the computation. However, we do not include an analysis of time discretization in this work. Methods for time discretization in the MD method can be found in \cite{MR3418171} and \cite{MR4647143}. CFL stability analysis can be found in \cite{Villamizar2023}.
\end{remark}

\subsubsection{The semi-discrete stability and the conservation}

Here, we prove the semi-discrete stability of the MD solutions in the energy sense.

\begin{theorem}
    Assume that $(p_h,\bm v_h):[0,T]\to\mathcal C\times\mathcal S$ is the solution to the MD scheme \eqref{eq.sch.acoustic}, then
    $$
    \frac{c^2}{\rho} \|p_h\|_{0,h}^2 + \rho \|\bm v_h\|_{0,h}^2 
    \le  e^t\left( \frac{c^2}{\rho} \|\mathbf R_0 p_0\|_{0,h} + \rho \|\bm{\mathsf H}_1 \mathbf R_0 \bm v_0\|_{0,h}^2 + \frac{\rho}{c^2} \sup_{\tau\le t} \left\|\mathbf R_0 f(\tau,\cdot)\right\|_{0,h} \right)
    .
    $$
\end{theorem}
\begin{proof}
    From the MD scheme, we know that 
    \begin{align*}
        \frac{\partial}{\partial t}\|p_h\|_{0,h}^2 
        & = \bar h^3 \frac{\partial}{\partial t}(p_h^T p_h) 
        = 2  \bar h^3  p_h^T \frac{\partial p_h}{\partial t}
        = \frac{2 \rho}{c^2} \bar h^3 p_h^T \left( -\operatorname{div}^h \bm v_h + \mathbf R_0 f  \right) 
        \\
        & 
        = \frac{2 \bar h^3 \rho}{c^2} \left( (\nabla_h p_h)^T \bm v_h + p_h^T \mathbf R_0 f \right),
        \\
        \frac{\partial}{\partial t}\|\bm v_h\|_{0,h}^2 
        & = \bar h^3  \frac{\partial}{\partial t}(\bm v_h^T \bm v_h) = 2 \bar h^3 \bm v_h^T \frac{\partial\bm v_h}{\partial t} = -\frac{2}{\rho} \bar h^3  \bm v_h^T \nabla_h p_h.
    \end{align*}
    Adding them together, we get
    \begin{align}
        & \quad\ \frac{\partial}{\partial t} \left(\frac{c^2}{\rho}\|p_h\|_{0,h}^2 + \rho\|\bm v_h\|_{0,h}^2\right) 
        = 2 \bar h^3  p_h^T \mathbf R_0 f
        \label{eq.acoustic.discrete.conservation}
        \\
        \notag
        & \le 2 \|p_h\|_{0,h} \|\mathbf R_0 f\|_{0,h}
        \le \frac{c^2}{\rho} \|p_h\|_{0,h}^2 + \frac{\rho}{c^2} \|\mathbf R_0 f\|_{0,h}^2
        \le \frac{c^2}{\rho} \|p_h\|_{0,h}^2 + \rho \|\bm v_h\|_{0,h}^2 + \frac{\rho}{c^2} \|\mathbf R_0 f\|_{0,h}^2.
    \end{align}
    Using Gronwall's inequality, we have 
    \begin{align*}
    \frac{c^2}{\rho} \|p_h\|_{0,h}^2 + \rho \|\bm v_h\|_{0,h}^2 
    &
    \le e^t\left( \frac{c^2}{\rho} \|\mathbf R_0 p_0\|_{0,h} + \rho \|\bm{\mathsf H}_1 \mathbf R_0 \bm v_0\|_{0,h}^2 + \frac{\rho}{c^2} \int_0^t e^{-t} \left\|\mathbf R_0 f(t,\cdot)\right\|_{0,h} dt \right)
    \\
    &
    \le e^t\left( \frac{c^2}{\rho} \|\mathbf R_0 p_0\|_{0,h} + \rho \|\bm{\mathsf H}_1 \mathbf R_0 \bm v_0\|_{0,h}^2 + \frac{\rho}{c^2} \sup_{t} \left\|\mathbf R_0 f(t,\cdot)\right\|_{0,h} \right)
    .
    \end{align*}
\end{proof}

When the external force term $f\equiv 0$, the problem \eqref{eq.acoustic} turns into a conservation law:
\begin{align*}
    & \frac{c^2}{\rho} \frac{\partial p}{\partial t} = -\operatorname{div} \bm{v},
    \\
    & \rho\frac{\partial \bm v}{\partial t} = -\nabla p,
\end{align*}
which have the energy conservation property
$$
\frac{c^2}{\rho}\int_\Omega|p|^2\ dx + \rho\int_\Omega|\bm v|^2\ dx = \frac{c^2}{\rho}\int_\Omega|p_0|^2\ dx + \rho\int_\Omega|\bm v_0|^2\ dx = \mathrm{Const}.
$$
The following theorem shows that the MD scheme keeps this energy conservation, thus it is a conservative scheme.

\begin{theorem}
    Assume that $(p_h,\bm v_h)$ is the solution to the MD scheme \eqref{eq.sch.acoustic}. If the source term $f(t,\bm x)\equiv 0$, then
    $$
    \frac{c^2}{\rho}\|p_h\|_{0,h}^2 + \rho\|\bm v_h\|_{0,h}^2 = \frac{c^2}{\rho}\|\mathbf R_0 p_0\|_{0,h}^2 + \rho\| \bm{\mathsf H}_1 \mathbf R_1 \bm v_0\|_{0,h}^2.
    $$
\end{theorem}
\begin{proof}
    When $f\equiv 0$, we know from \eqref{eq.acoustic.discrete.conservation} that
    $$
    \frac{\partial}{\partial t}\left(\frac{c^2}{\rho}\|p_h\|_{0,h}^2 + \rho\|\bm v_h\|_{0,h}^2\right) = 0.
    $$
    Therefore,
    $$
    \frac{c^2}{\rho}\|p_h\|_{0,h}^2 + \rho\|\bm v_h\|_{0,h}^2 
    = \left( \frac{c^2}{\rho}\|p_h\|_{0,h}^2 + \rho\|\bm v_h\|_{0,h}^2 \right)_{t=0}
    = \frac{c^2}{\rho}\|\mathbf R_0 p_0\|_{0,h}^2 + \rho\| \bm{\mathsf H}_1 \mathbf R_1 \bm v_0\|_{0,h}^2.
    $$
\end{proof}

\subsubsection{The curl-constant property}

In this section, we prove that the MD scheme \eqref{eq.sch.acoustic} keeps the curl-constant property of the acoustic problem \eqref{eq.acoustic} in the discrete sense.

\begin{theorem}
    Assume that $(p_h,\bm v_h)$ is the solution to the MD scheme \eqref{eq.sch.acoustic}, then
    $$
    \frac{\partial}{\partial t}\operatorname{\mathbf{curl}}_h \bm v_h = \bm 0.
    $$
    Moreover, if $\operatorname{\mathbf{curl}} \bm v_0 = \bm 0$, then $\operatorname{\mathbf{curl}}_h\bm v_h \equiv \bm 0$ for any $t$.
\end{theorem}
\begin{proof}
    From the numerical scheme, we can compute that
    $$
    \frac{\partial}{\partial t}\operatorname{\mathbf{curl}}_h\bm v_h = \operatorname{\mathbf{curl}}_h\frac{\partial \bm v_h}{\partial t} = -\operatorname{\mathbf{curl}}_h\nabla_h p_h = \bm 0.
    $$
    Also, when $\operatorname{\mathbf{curl}} \bm v_0 = \bm 0$, using Lemma \ref{lem.deRham.commu.highorder} we have 
    $$
    \operatorname{\mathbf{curl}}_h \bm{\mathsf H}_1 \mathbf R_1 \bm v_0 = \bm{\mathsf H}_2 \mathbf R_2 \operatorname{\mathbf{curl}} \bm v_0 = \bm 0.
    $$
    Therefore, $\operatorname{\mathbf{curl}}_h\bm v_h \equiv \bm 0$.
\end{proof}

\begin{remark}
    In the 2D case, the curl-constant property still holds, but turns into
    $$
    \frac{\partial}{\partial t} \operatorname{curl}_h\bm v_h = 0.
    $$
        Therefore, if \(\operatorname{curl} \bm v_0 = 0\), then the numerical solution will also be curl-free, i.e.,$$\operatorname{curl}_h \bm v_h = 0.$$
    The definition of the 2D mimetic curl operator \(\operatorname{curl}_h\) and the analysis in the 2D case are similar to those in the 3D case, differing only in the definition of the curl operators.
\end{remark}

\subsubsection{Error analysis}

In this section, we propose the error analysis of the MD scheme \eqref{eq.sch.acoustic}.

\begin{theorem}
    Assume that $(p, \bm v)$ is the solution to the problem \eqref{eq.acoustic} and $(p_h, \bm v_h)$ is the solution to the MD scheme \eqref{eq.sch.acoustic}. Assume that
    $\bm v(t,\bm x) \in \left(L^\infty_t H^{K+1}_x([0,T]\times\Omega)\right)^d$, then the following error estimate hold:
    \begin{align*}
    \|\mathbf R_0 p-p_h\|_{0,h} + \|\bm{\mathsf H}_1 \mathbf R_1 \bm v - \bm v_h\|_{0,h}
    \le  e^{\frac T 2} C h^{K} \sup_{t\in[0,T]} |\bm v|_{H^{K+1}(\Omega)} ,
    \end{align*}
    where the constant $C$ may depend on $\Omega$, $c$ and $\rho$, but is independent with $p$, $\bm v$ and $h$.
\end{theorem}
\begin{proof}
    The error equation for the MD scheme \eqref{eq.sch.acoustic} is
    \begin{align*}
        \frac{c^2}{\rho}\frac{\partial}{\partial t}(\mathbf R_0 p-p_h)
        & = -\operatorname{div}^h(\bm{\mathsf H}_1 \mathbf R_1 \bm v - \bm v_h) + (\operatorname{div}^h\bm{\mathsf H}_1 \mathbf R_1 -\mathbf R_0 \operatorname{div})\bm v, 
        \\
        \rho\frac{\partial}{\partial t}(\bm{\mathsf H}_1 \mathbf R_1 \bm v - \bm v_h) 
        & = -\nabla_h(\mathbf R_0 p-p_h) + (\nabla_h\mathbf R_0 - \bm{\mathsf H}_1 \mathbf R_1 \nabla)p = -\nabla_h(\mathbf R_0 p-p_h).
    \end{align*}
    Therefore we have
    \begin{align*}
        \frac{c^2}{\rho}\frac{\partial}{\partial t}\|\mathbf R_0 p-p_h\|_{0,h}^2
        = & -2 \bar h^3 (\mathbf R_0 p-p_h)^T \operatorname{div}^h(\bm{\mathsf H}_1 \mathbf R_1 \bm v - \bm v_h) 
        \\
        & + 2 \bar h^3 (\mathbf R_0 p-p_h)^T(\operatorname{div}^h\bm{\mathsf H}_1 \mathbf R_1 -\mathbf R_0 \operatorname{div})\bm v, 
        \\
        \rho\frac{\partial}{\partial t}\|\bm{\mathsf H}_1 \mathbf R_1 \bm v - \bm v_h\|_{0,h}^2 
        = & -2 \bar h^3 (\bm{\mathsf H}_1 \mathbf R_1 \bm v - \bm v_h)\nabla_h(\mathbf R_0 p-p_h) 
        .
    \end{align*}
    Using the property $\operatorname{div}^h = -\nabla_h^T$ we get 
    \begin{align*}
        \frac{\partial}{\partial t} & \left( \frac{c^2}{\rho}\|\mathbf R_0 p-p_h\|_{0,h}^2+\rho\|\bm{\mathsf H}_1 \mathbf R_1 \bm v - \bm v_h\|^2_{0,h} \right)
        = 2 \bar h^3 (\mathbf R_0 p-p_h)^T(\operatorname{div}^h\bm{\mathsf H}_1 \mathbf R_1 -\mathbf R_0 \operatorname{div})\bm v
        \\
        & \le \frac{c^2}{\rho}\|\mathbf R_0 p-p_h\|_{0,h}^2
        + \frac{\rho}{c^2}\|(\operatorname{div}^h \bm{\mathsf H}_1 \mathbf R_1 -\mathbf R_0 \operatorname{div})\bm v\|^2_{0,h}
        \\
        & \le \frac{c^2}{\rho}\|\mathbf R_0 p-p_h\|_{0,h}^2+\rho\|\bm{\mathsf H}_1 \mathbf R_1 \bm v - \bm v_h\|^2_{0,h}
        + \frac{\rho}{c^2}\|(\operatorname{div}^h \bm{\mathsf H}_1 \mathbf R_1 -\mathbf R_0 \operatorname{div})\bm v\|^2_{0,h}.
    \end{align*}
    Using the initial conditions
    \begin{align*}
        & p_h|_{t=0} = \mathbf R_0 p_0 = \mathbf R_0 p|_{t=0},
        & \bm v_h|_{t=0} = \bm{\mathsf H}_1 \mathbf R_1 \bm v_0 = \bm{\mathsf H}_1 \mathbf R_1 \bm v|_{t=0},
    \end{align*}
    we know from Gronwall's inequality,
    \begin{align*}
        \frac{c^2}{\rho}\|\mathbf R_0 p-p_h\|_{0,h}^2+\rho\| \bm{\mathsf H}_1 \mathbf R_1 \bm v - \bm v_h\|^2_{0,h}
        \le e^t \int_0^t e^{-t} \frac{\rho}{c^2}\left\|(\operatorname{div}^h\bm{\mathsf H}_1 \mathbf R_1 -\mathbf R_0 \operatorname{div})\bm v\right\|^2_{0,h} dt.
    \end{align*}
    Using the local truncational error in Lemma \ref{lem.trunerr.3d} we know that when $t\in[0,T]$,
    \begin{align*}
    \frac{c^2}{\rho}\|\mathbf R_0 p-p_h\|_{0,h}^2+\rho\|\bm{\mathsf H}_1 \mathbf R_1 \bm v - \bm v_h\|^2_{0,h}
    \le  e^T C h^{2K} \sup_{t\in[0,T]} |\bm v|_{H^{K+1}(\Omega)}^2 ,
    \end{align*}
    where the constant $C$ is independent with $p$, $\bm v$ and $h$. This is equivalent to the conclusion we want.
\end{proof}

\subsection{Maxwell's equations}

In this section, we study the time-dependent Maxwell's equations in the vacuum space: Find $\bm E(t,\bm x)$ and $\bm B(t,\bm x)$ s.t.
\begin{align}\label{eq.maxwell}
\notag
	\frac{\partial \bm B}{\partial t} & = -\operatorname{\mathbf{curl}} \bm E,
	& \operatorname{div}\bm B & = 0,
	&& \text{in } \Omega\times[0,T],
	\\
\notag
	\frac{1}{c^2} \frac{\partial \bm E}{\partial t} & = \operatorname{\mathbf{curl}} \bm B,
	& \operatorname{div}\bm E & = 0,
	&& \text{in } \Omega\times[0,T],
	\\
	\bm B(0,\bm x) & = \bm B_0(\bm x),
	& \bm E(0,\bm x) & = \bm E_0(\bm x),
	&& \text{for } x\in\Omega,
\end{align}
where $c,T\in(0,+\infty)$ and the initial condition $\bm B_0, \bm E_0\in\bm H(\operatorname{\mathbf{curl}},\Omega)$.

Maxwell's equations describe the propagation of electromagnetic waves in the vacuum space with no electric charge and current, including Gauss's laws for the electric field and the magnetic field describing the conservation, Faraday's law describing the evolution of the magnetic field, and Amp\`ere-Maxwell's law describing the evolution of the electric field. In the equation, the parameter $c$ is the speed of light, and the variations $\bm E$ and $\bm B$ describe the electric field and the magnetic field respectively.

\subsubsection{MD scheme}

We propose the space half-discrete MD scheme for Maxwell's equations \eqref{eq.maxwell} as follows: Find $\bm E_h:[0,T] \to \mathcal S$ and $\bm B_h:[0,T] \to \mathcal E$ s.t.
\begin{align} \label{eq.maxwell.sch}
\notag
\frac{\partial \bm B_h}{\partial t} & = - \operatorname{\mathbf{curl}}_h \bm E_h,
&& t\in[0,T],
\\
\notag
\frac{1}{c^2} \frac{\partial \bm E_h}{\partial t} & = \operatorname{\mathbf{curl}}^h \bm B_h,
&& t\in[0,T],
\\
\notag
\bm B_h|_{t=0} & = \bm{\mathsf H}_2 \mathbf R_2 \bm B_0,
\\
\bm E_h|_{t=0} & = \bm{\mathsf H}^2 \mathbf R^2 \bm E_0.
\end{align}

\begin{remark}
	The numerical computation of the time-dependent Maxwell's equations also requires a time discretization. Similar to the case of the acoustic equation, we would not discuss the time discretization in this paper.
\end{remark}

\subsubsection{The conservation of energy}

Maxwell's equation \eqref{eq.maxwell} is one type of the conservation law, whose significant feature is energy conservation:
$$
E(t) 
= \int_\Omega \left( c^2 |\bm B|^2 + |\bm E|^2 \right) dx 
= \int_\Omega \left( c^2 |\bm B_0|^2 + |\bm E_0|^2 \right) dx 
= \mathrm{Const} ,
$$
which is independent of the time $t$ and only depends on the initial condition. We show that the MD scheme \eqref{eq.maxwell.sch} keeps this energy conservation, thus it's energy stable.

\begin{theorem}
	Assume that $(\bm E_h,\bm B_h)$ is the solution to the MD scheme \eqref{eq.maxwell.sch}, then
	$$
	c^2\|\bm B_h\|_{0,h}^2 + \|\bm E_h\|_{0,h}^2
	= c^2\|\bm{\mathsf H}_2 \mathbf R_2 \bm B_0\|_{0,h}^2 + \|\bm{\mathsf H}^2 \mathbf R^2 \bm E_0\|_{0,h}^2,
	$$
	which is independent of the time $t$ and only depends on the initial condition.
\end{theorem}

\begin{proof}
	Using the MD scheme \eqref{eq.maxwell.sch} we know that
	\begin{align*}
		& \frac{\partial}{\partial t} \left\| \bm B_h \right\|_{0,h}^2
		= 2 \bar h^3 \bm B_h^T \frac{\partial \bm B_h}{\partial t}
		= - 2 \bar h^3 \bm B_h^T \operatorname{\mathbf{curl}}_h \bm E_h,
		\\
		& \frac{\partial}{\partial t} \left\| \bm E_h \right\|_{0,h}^2
		= 2 \bar h^3 \bm E_h^T \frac{\partial \bm E_h}{\partial t}
		= 2 {c^2}{\bar h^3} \bm E_h^T \operatorname{\mathbf{curl}}^h \bm B_h
		= 2 {c^2}{\bar h^3} \bm B_h^T \operatorname{\mathbf{curl}}_h \bm E_h.
	\end{align*}
	Therefore,
	$$
	\frac{\partial}{\partial t}\left( c^2\|\bm B_h\|_{0,h}^2 + \|\bm E_h\|_{0,h}^2 \right) = 0,
	$$
	and
	$$
	c^2\|\bm B_h\|_{0,h}^2 + \|\bm E_h\|_{0,h}^2
	= \left( c^2\|\bm B_h\|_{0,h}^2 + \|\bm E_h\|_{0,h}^2 \middle) \right|_{t=0}
	= c^2\|\bm{\mathsf H}_2 \mathbf R_2 \bm B_0\|_{0,h}^2 + \|\bm{\mathsf H}^2 \mathbf R^2 \bm E_0\|_{0,h}^2
	$$
	for any $t\in[0,T]$.
\end{proof}

\subsubsection{The divergence-free property: the discrete Gauss's laws}

Divergence-free is one of the most important properties of Maxwell's equations. Maintaining divergence-freeness is one of the most important topics in computational electromagnetism. In the following theorem, we show that the MD scheme \eqref{eq.maxwell.sch} keeps the divergence-free condition perfectly.

\begin{theorem}
Assume that $(\bm E_h,\bm B_h)$ is the solution to the MD scheme \eqref{eq.maxwell.sch}. If the initial condition of the Maxwell's equations $\bm E_0$ and $\bm B_0$ are both divergence-free, i.e.
\begin{align*}
& \operatorname{div} \bm E_0 = 0,
&& \operatorname{div} \bm B_0 = 0,
&& \text{a.e. in } \Omega,
\end{align*} 
then the numerical solution $(\bm E_h,\bm B_h)$ keeps the divergence-free:
\begin{align*}
& \operatorname{div}^h \bm E_h = 0,
&& \operatorname{div}_h \bm B_h = 0,
&& \text{for } t\in[0,T].
\end{align*}
\end{theorem}

\begin{proof}
From the MD scheme \eqref{eq.maxwell.sch} we know that
\begin{align*}
& \frac{\partial}{\partial t} \left( \operatorname{div}^h \bm E_h \right)
= \operatorname{div}^h \frac{\partial \bm E_h}{\partial t}
= c^2 \operatorname{div}^h \operatorname{\mathbf{curl}}^h \bm B_h
= 0,
\\
& \frac{\partial}{\partial t} \left( \operatorname{div}_h \bm B_h \right)
= \operatorname{div}_h \frac{\partial \bm B_h}{\partial t}
= - \operatorname{div}_h \operatorname{\mathbf{curl}}_h \bm E_h
= 0.
\end{align*}
Using Lemma \ref{lem.deRham.commu.highorder} we know that
\begin{align*}
& \operatorname{div}^h \bm E_h(t) 
= \operatorname{div}^h \bm E_h(0) + \int_0^t \frac{\partial}{\partial t} \left( \operatorname{div}^h \bm E_h \right) dt 
= \operatorname{div}^h \bm{\mathsf H}^2 \mathbf R^2 \bm E_0
= \bm{\mathsf H}^3 \mathbf R^3 \operatorname{div} \bm E_0
= 0,
\\
& \operatorname{div}_h \bm B_h(t) 
= \operatorname{div}_h \bm B_h(0) + \int_0^t \frac{\partial}{\partial t} \left( \operatorname{div}_h \bm B_h \right) dt 
= \operatorname{div}_h \bm{\mathsf H}_2 \mathbf R_2 \bm B_0
= \bm{\mathsf H}_3 \mathbf R_3 \operatorname{div} \bm B_0
= 0
\end{align*}
for any $t\in[0,T]$.
\end{proof}

\subsubsection{Error analysis}

In this section, we propose the error analysis of the MD scheme \eqref{eq.maxwell.sch}.

\begin{theorem}
Assume that $(\bm E,\bm B)$ is the solution to Maxwell's equations \eqref{eq.maxwell}, and $(\bm E_h,\bm B_h)$ is the solution to the MD scheme \eqref{eq.maxwell.sch}. Suppose that the solution $\bm E(t,\bm x), \bm B(t,\bm x) \in \left(L^\infty_t H^{k+1}_x([0,T]\times\Omega)\right)^3$, then 
\begin{align*}
\| \bm B_h & - \bm{\mathsf H}_2 \mathbf R_2 \bm B \|_{0,h} + \| \bm E_h - \bm{\mathsf H}^2 \mathbf R^2 \bm E \|_{0,h}
\le 
e^{\frac T 2} Ch^K \sup_{t\in[0,T]} \left( |\bm E|_{H^{K+1}(\Omega)} + |\bm B|_{H^{K+1}(\Omega)} \right),
\end{align*}
where $C$ is a constant independent with $h$, $\bm E$ and $\bm B$.
\end{theorem}

\begin{proof}
The error equation for the MD scheme \eqref{eq.maxwell.sch} is
\begin{align} \label{eq.maxwell.erreq}
	\notag
	& \quad\ 
	\frac{\partial}{\partial t} \left( \bm B_h - \bm{\mathsf H}_2 \mathbf R_2 \bm B \right)
	= -\operatorname{\mathbf{curl}}_h \bm E_h + \bm{\mathsf H}_2 \mathbf R_2 \operatorname{\mathbf{curl}} \bm E
	\\
	\notag
	&
	= -\operatorname{\mathbf{curl}}_h \left( \bm E_h - \bm{\mathsf H}^2 \mathbf R^2 \bm E \right) 
	- \left( \operatorname{\mathbf{curl}}_h \bm{\mathsf H}^2 \mathbf R^2 - \bm{\mathsf H}^1 \mathbf R^1 \operatorname{\mathbf{curl}} \right) \bm E 
	- \left( \bm{\mathsf H}^1 \mathbf R^1 - \bm{\mathsf H}_2 \mathbf R_2 \right) \operatorname{\mathbf{curl}} \bm E,
	\\
	\notag
	& \quad\ 
	\frac{1}{c^2} \frac{\partial}{\partial t}\left( \bm E_h - \bm{\mathsf H}^2 \mathbf R^2 \bm E \right)
	= \operatorname{\mathbf{curl}}^h \bm B_h - \bm{\mathsf H}^2 \mathbf R^2 \operatorname{\mathbf{curl}} \bm B
	\\
	& = \operatorname{\mathbf{curl}}^h \left( \bm B_h - \bm{\mathsf H}_2 \mathbf R_2 \bm B \right) 
	+ \left( \operatorname{\mathbf{curl}}^h \bm{\mathsf H}_2 \mathbf R_2 - \bm{\mathsf H}_1 \mathbf R_1 \operatorname{\mathbf{curl}} \right) \bm B
	+ \left( \bm{\mathsf H}_1 \mathbf R_1 - \bm{\mathsf H}^2 \mathbf R^2 \right) \operatorname{\mathbf{curl}} \bm E.
\end{align}
Set
\begin{align*}
	& \bm\varepsilon_1 = \left( \operatorname{\mathbf{curl}}_h \bm{\mathsf H}^2 \mathbf R^2 - \bm{\mathsf H}^1 \mathbf R^1 \operatorname{\mathbf{curl}} \right) \bm E,
	&& \bm\varepsilon_2 = \left( \bm{\mathsf H}^1 \mathbf R^1 - \bm{\mathsf H}_2 \mathbf R_2 \right) \operatorname{\mathbf{curl}} \bm E,
	\\
	& \bm \varepsilon_3 = \left( \operatorname{\mathbf{curl}}^h \bm{\mathsf H}_2 \mathbf R_2 - \bm{\mathsf H}_1 \mathbf R_1 \operatorname{\mathbf{curl}} \right) \bm B,
	&& \bm\varepsilon_4 = \left( \bm{\mathsf H}_1 \mathbf R_1 - \bm{\mathsf H}^2 \mathbf R^2 \right) \operatorname{\mathbf{curl}} \bm E.
\end{align*}
Using Lemmas \ref{lem.trunerr.3d} and \ref{lem.trunerr.3d.M} we can estimate that
\begin{align*}
	\| \bm\varepsilon_1 \|_{0,h} & \le Ch^K |\bm E|_{H^{K+1}(\Omega)} ,
    &
	\| \bm\varepsilon_2 \|_{0,h} & \le Ch^K  |\operatorname{\mathbf{curl}} \bm E|_{H^{K}(\Omega)} 
	\le Ch^K |\bm E|_{H^{K+1}(\Omega)} ,
	\\
	\| \bm\varepsilon_3 \|_{0,h} & \le Ch^K |\bm B|_{H^{K+1}(\Omega)} ,
    &
	\| \bm\varepsilon_4 \|_{0,h} & \le Ch^K |\operatorname{\mathbf{curl}} \bm B|_{H^{K}(\Omega)} 
	\le Ch^K |\bm B|_{H^{K+1}(\Omega)} .
\end{align*}
Then, using the error equation \eqref{eq.maxwell.erreq} we can estimate that
\begin{align*}
	& \quad\ 
	\frac{\partial}{\partial t} \left( c^2 \| \bm B_h - \bm{\mathsf H}_2 \mathbf R_2 \bm B \|_{0,h}^2 + \| \bm E_h - \bm{\mathsf H}^2 \mathbf R^2 \bm E \|_{0,h}^2 \right)
	\\
	& 
	\le 2 \bar h^3 \left( \left( \bm B_h - \bm{\mathsf H}_2 \mathbf R_2 \bm B \right) \left( \bm\varepsilon_1 + \bm\varepsilon_2 \right) + \left( \bm E_h - \bm{\mathsf H}^2 \mathbf R^2 \bm E \right) \left( \bm\varepsilon_3 + \bm\varepsilon_4 \right) \right)
	\\
	& \le 2 \left\| \bm B_h - \bm{\mathsf H}_2 \mathbf R_2 \bm B \right\|_{0,h} \left( \|\bm\varepsilon_1\|_{0,h} + \|\bm\varepsilon_2\|_{0,h} \right) 
	+ 2 \left\| \bm E_h - \bm{\mathsf H}^2 \mathbf R^2 \bm E \right\|_{0,h} \left( \|\bm\varepsilon_3\|_{0,h} + \|\bm\varepsilon_4\|_{0,h} \right)
	\\
	& \le c^2 \| \bm B_h - \bm{\mathsf H}_2 \mathbf R_2 \bm B \|_{0,h}^2 + \| \bm E_h - \bm{\mathsf H}^2 \mathbf R^2 \bm E \|_{0,h}^2
	+ \frac{2}{c^2} \left( \|\bm\varepsilon_1\|_{0,h}^2 + \|\bm\varepsilon_2\|_{0,h}^2 \right) + 2 \left( \|\bm\varepsilon_3\|_{0,h}^2 + \|\bm\varepsilon_4\|_{0,h}^2 \right)
	.
\end{align*}
Using the initial conditions, we know that
$$
\left( c^2 \| \bm B_h - \bm{\mathsf H}_2 \mathbf R_2 \bm B \|_{0,h}^2 + \| \bm E_h - \bm{\mathsf H}^2 \mathbf R^2 \bm E \|_{0,h}^2 \middle)\right|_{t=0}=0.
$$
Then, using Gronwall's inequality, we can estimate that
\begin{align*}
& \quad\ 
\left( c^2 \| \bm B_h - \bm{\mathsf H}_2 \mathbf R_2 \bm B \|_{0,h}^2 + \| \bm E_h - \bm{\mathsf H}^2 \mathbf R^2 \bm E \|_{0,h}^2 \middle)\right|_{t}
\\
& 
\le e^t \int_0^t e^{-t} \left( \frac{2}{c^2} \left( \|\bm\varepsilon_1\|_{0,h}^2 + \|\bm\varepsilon_2\|_{0,h}^2 \right) + 2 \left( \|\bm\varepsilon_3\|_{0,h}^2 + \|\bm\varepsilon_4\|_{0,h}^2 \right) \right) dt
\\
&
\le e^T \sup_{t\in[0,T]} \left( \frac{2}{c^2} \left( \|\bm\varepsilon_1\|_{0,h}^2 + \|\bm\varepsilon_2\|_{0,h}^2 \right) + 2 \left( \|\bm\varepsilon_3\|_{0,h}^2 + \|\bm\varepsilon_4\|_{0,h}^2 \right) \right)
\\
&
\le e^T Ch^{2K} \sup_{t\in[0,T]} \left( |\bm E|_{H^{K+1}(\Omega)} + |\bm B|_{H^{K+1}(\Omega)} \right)^2
\end{align*}
for any $t\in[0,T]$, where $C$ is a constant independent with $h$, $\bm E$ and $\bm B$. This is equivalent to the conclusion we want.
\end{proof}

\section{Numerical examples}
\label{se:md-n}
In this section, we report numerical examples computed by the MD method for different problems. Without special statements, the ``discrete $H^1$ error'' stands for the error
$$
\|\bm{\mathsf H}_1 \mathbf R_1 \nabla u - \nabla_h \bm u_h\|_{0,h},
$$
and the ``discrete $L^2$ error'' stands for the error
$$
\inf_{c\in\mathbb R} \|\mathbf R_0 u - u_h - c\bm 1_\mathcal N\|_{0,h}.
$$

\begin{example}[1D simple example] \label{eg.1} \rm
We compute the Poisson's equation in the one-dimensional case using the MD scheme \eqref{eq.scheme.2d.poisson}.
We set the region $\Omega = [0,1]$, $a\equiv 1$ and $f(x) = 4k^2\pi^2 \sin 2k\pi x$. Here, the exact solution is $u(x) = \sin 2k\pi x$. 

We compare the numerical solution with the exact solution to test the error order of both the discrete $H^1$ error and the discrete $L^2$ error. The result is shown in Table \ref{tab.eg1}. The result shows that the MD scheme can converge in the correct order.
    
\begin{table}[htb]
    \centering
    \caption{\label{tab.eg1}
    \small The error table of the MD scheme for the 1D Poisson's equation in Example \ref{eg.1}.
    }
\resizebox{\textwidth}{!}{%
\begin{tabular}{@{}lllllllllllll@{}}
\toprule
         & \multicolumn{4}{c}{Order 2}       & \multicolumn{4}{c}{Order 4}       & \multicolumn{4}{c}{Order 6}       \\ \cmidrule(lr){2-5} \cmidrule(lr){6-9} \cmidrule(lr){10-13}
$h$ & \makecell[l]{Discrete \\ $L^2$ error} & \makecell[l]{ \\ Order} & \makecell[l]{Discrete \\ $H^1$ error} & \makecell[l]{ \\ Order} & \makecell[l]{Discrete \\ $L^2$ error} & \makecell[l]{ \\ Order} & \makecell[l]{Discrete \\ $H^1$ error} & \makecell[l]{ \\ Order} & \makecell[l]{Discrete \\ $L^2$ error} & \makecell[l]{ \\ Order} & \makecell[l]{Discrete \\ $H^1$ error} & \makecell[l]{ \\ Order} \\ \midrule
5.00E-02 & 2.37E-02 & 0.00 & 2.93E-01 &      & 1.01E-03 &      & 1.27E-02 &      & 5.79E-05 &      & 7.27E-04 &      \\
2.50E-02 & 5.84E-03 & 2.02 & 7.31E-02 & 2.00 & 6.42E-05 & 3.98 & 8.07E-04 & 3.98 & 9.37E-07 & 5.95 & 1.18E-05 & 5.95 \\
1.25E-02 & 1.46E-03 & 2.01 & 1.83E-02 & 2.00 & 4.03E-06 & 3.99 & 5.06E-05 & 3.99 & 1.48E-08 & 5.99 & 1.86E-07 & 5.99 \\
6.25E-03 & 3.64E-04 & 2.00 & 4.57E-03 & 2.00 & 2.52E-07 & 4.00 & 3.17E-06 & 4.00 & 2.31E-10 & 6.00 & 2.91E-09 & 6.00 \\ \bottomrule
\end{tabular}%
}
\end{table}

\end{example}

\begin{example}[2D smooth example] \label{eg.2} \rm
    We take $\Omega = [0,1]^2$, $a(\bm x) = e^{\bm{\beta}\cdot \bm{x}}$ and
    $$
    f = e^{\bm\beta\cdot\bm x}\left( 4\pi^2|\bm\ell|^2\sin (2\pi\bm\ell\cdot\bm x) - 2\pi\bm\beta\cdot\bm\ell\cos (2\pi\bm\ell\cdot\bm x) \right).
    $$
    The exact solution here is $u(\bm x)=\sin (2\pi\bm\ell\cdot\bm x)$.
We compute the numerical solution using the MD scheme \eqref{eq.scheme.2d.poisson} and compare \(u_h\) with the exact solution \(u\). Table \ref{tab.eg2} shows that, for smooth \(a\) and \(f\), optimal-order convergence is achieved.

\begin{table}[htb]
\centering
\caption{\label{tab.eg2}
\small The error table of the MD scheme for the 2D Poisson's equation in Example \ref{eg.2}.
}
\resizebox{\textwidth}{!}{%
\begin{tabular}{@{}lllllllllllll@{}}
\toprule
& \multicolumn{4}{c}{Order 2}       & \multicolumn{4}{c}{Order 4}       & \multicolumn{4}{c}{Order 6}       \\ \cmidrule(lr){2-5} \cmidrule(lr){6-9} \cmidrule(l){10-13} 
$h$ & \makecell[l]{Discrete \\ $L^2$ error} & \makecell[l]{ \\ Order} & \makecell[l]{Discrete \\ $H^1$ error} & \makecell[l]{ \\ Order} & \makecell[l]{Discrete \\ $L^2$ error} & \makecell[l]{ \\ Order} & \makecell[l]{Discrete \\ $H^1$ error} & \makecell[l]{ \\ Order} & \makecell[l]{Discrete \\ $L^2$ error} & \makecell[l]{ \\ Order} & \makecell[l]{Discrete \\ $H^1$ error} & \makecell[l]{ \\ Order} \\ \midrule
5.00E-02 & 3.50E-02 &  & 6.73E-01 &  & 3.18E-03 &  & 6.10E-02 &  & 3.95E-04 &  & 7.59E-03 &  \\
2.50E-02 & 8.51E-03 & 2.04 & 1.68E-01 & 2.01 & 2.06E-04 & 3.95 & 4.05E-03 & 3.91 & 6.69E-06 & 5.88 & 1.32E-04 & 5.85 \\
1.25E-02 & 2.11E-03 & 2.01 & 4.19E-02 & 2.00 & 1.30E-05 & 3.99 & 2.57E-04 & 3.98 & 1.07E-07 & 5.97 & 2.12E-06 & 5.96 \\
6.25E-03 & 5.27E-04 & 2.00 & 1.05E-02 & 2.00 & 8.13E-07 & 4.00 & 1.61E-05 & 3.99 & 1.68E-09 & 5.99 & 3.33E-08 & 5.99 \\ \bottomrule
\end{tabular}%
}
\end{table}

\end{example}

\begin{example}[Diffusion-reaction example]\label{eg.4}\rm
    We use the MD scheme \eqref{eq.sch.DiffuRe} to compute the diffusion-reaction equation \eqref{eq.DiffuRe}.
    Here we set 
    \begin{align*}
        & a \equiv 1,
        && f(x)=(4\pi^2 a^2 + c)\sin(2\pi a x)
    \end{align*}
    and the exact solution is $u(x)=\sin(2\pi a x)$.
    The numerical solution is computed using the MD scheme \eqref{eq.sch.DiffuRe}, and the approximation \(u_h\) is compared with the exact solution \(u\). As shown in Table \ref{tab.eg4}, for the diffusion-reaction equation in the absence of advection or other ill-conditioned terms, the MD scheme achieves the optimal order of convergence. Furthermore, since the operator \(c I\) is symmetric positive definite, even for large \(c\), no pollution effect is observed on coarse meshes, and high-order accuracy is retained.

\begin{table}[htb]
    \centering
    \caption{\label{tab.eg4}
    \small The error table of the MD scheme for the 1D diffusion-reaction equation in Example \ref{eg.4} with different $c$ selected.
    }
\resizebox{\textwidth}{!}{%
\begin{tabular}{@{}lllllllllllll@{}}
\toprule
$c = 1$ & \multicolumn{4}{c}{Order 2}               & \multicolumn{4}{c}{Order 4}               & \multicolumn{4}{c}{Order 6}               \\ \cmidrule(l){2-5}\cmidrule(l){6-9}\cmidrule{10-13}
$h$ & \makecell[l]{Discrete \\ $L^2$ error} & \makecell[l]{ \\ Order} & \makecell[l]{Discrete \\ $H^1$ error} & \makecell[l]{ \\ Order} & \makecell[l]{Discrete \\ $L^2$ error} & \makecell[l]{ \\ Order} & \makecell[l]{Discrete \\ $H^1$ error} & \makecell[l]{ \\ Order} & \makecell[l]{Discrete \\ $L^2$ error} & \makecell[l]{ \\ Order} & \makecell[l]{Discrete \\ $H^1$ error} & \makecell[l]{ \\ Order} \\ \midrule
5.00E-02       & 2.34E-02    &       & 2.90E-01    &       & 9.98E-04    &       & 1.25E-02    &       & 5.71E-05    &       & 7.18E-04    &       \\
2.50E-02       & 5.77E-03    & 2.02  & 7.22E-02    & 2.00  & 6.34E-05    & 3.98  & 7.97E-04    & 3.98  & 9.25E-07    & 5.95  & 1.16E-05    & 5.95  \\
1.25E-02       & 1.44E-03    & 2.01  & 1.80E-02    & 2.00  & 3.98E-06    & 3.99  & 5.00E-05    & 3.99  & 1.46E-08    & 5.99  & 1.83E-07    & 5.99  \\
6.25E-03       & 3.59E-04    & 2.00  & 4.51E-03    & 2.00  & 2.49E-07    & 4.00  & 3.13E-06    & 4.00  & 2.29E-10    & 6.00  & 2.87E-09    & 6.00  \\ \midrule
$c=10^6$     & \multicolumn{4}{c}{Order 2}               & \multicolumn{4}{c}{Order 4}               & \multicolumn{4}{c}{Order 6}               \\ \cmidrule(l){2-5}\cmidrule(l){6-9}\cmidrule{10-13}
$h$ & \makecell[l]{Discrete \\ $L^2$ error} & \makecell[l]{ \\ Order} & \makecell[l]{Discrete \\ $H^1$ error} & \makecell[l]{ \\ Order} & \makecell[l]{Discrete \\ $L^2$ error} & \makecell[l]{ \\ Order} & \makecell[l]{Discrete \\ $H^1$ error} & \makecell[l]{ \\ Order} & \makecell[l]{Discrete \\ $L^2$ error} & \makecell[l]{ \\ Order} & \makecell[l]{Discrete \\ $H^1$ error} & \makecell[l]{ \\ Order} \\ \midrule
2.50E-02       & 5.77E-03    &   & 7.22E-02    &   & 6.34E-05    &   & 7.97E-04    &   & 9.25E-07    &   & 1.16E-05    &   \\
1.25E-02       & 1.44E-03    & 2.01  & 1.80E-02    & 2.00  & 3.98E-06    & 3.99  & 5.00E-05    & 3.99  & 1.46E-08    & 5.99  & 1.83E-07    & 5.99  \\
6.25E-03       & 3.59E-04    & 2.00  & 4.51E-03    & 2.00  & 2.49E-07    & 4.00  & 3.13E-06    & 4.00  & 2.29E-10    & 6.00  & 2.87E-09    & 6.00  \\
3.13E-03       & 8.97E-05    & 2.00  & 1.13E-03    & 2.00  & 1.56E-08    & 4.00  & 1.96E-07    & 4.00  & 4.21E-12    & 5.76  & 4.70E-11    & 5.93  \\ \bottomrule
\end{tabular}%
}
\end{table}

\end{example}

\begin{example}[3D example] \label{eg.5} \rm
    We use our MD scheme \eqref{eq.sch.DiffuRe} to compute the diffusion-reaction equation \eqref{eq.DiffuRe} in the 3D case. We set $a = 1$, $c = e^{\bm x\cdot \bm\ell}$, $\bm\ell = (0.5, 1, -0.5)$ and
    $$
    f = (|\bm\ell|^2+e^{\bm\ell\cdot \bm x})\sin(\bm\ell\cdot\bm x).
    $$
    We compare the numerical solution $u_h$ with the exact solution $u(\bm x) = \sin(\bm\ell\cdot\bm x)$ to get the error table. 
    Table \ref{tab.eg.3D.DiffuRe} shows that the MD scheme converges with the expected order in the 3D case.

    \begin{table}[htb]
        \centering
        \caption{
        \small The error table of the MD scheme for the 3D diffusion-reaction equation in Example \ref{eg.5}.
        \label{tab.eg.3D.DiffuRe}
        }
    \resizebox{\textwidth}{!}{%
    \begin{tabular}{@{}lllllllllllll@{}}
    \toprule
    & \multicolumn{4}{c}{Order 2}               & \multicolumn{4}{c}{Order 4}               & \multicolumn{4}{c}{Order 6}               \\ 
    \cmidrule(l){2-5} \cmidrule(l){6-9} \cmidrule(l){10-13} 
    $h$ & \makecell[l]{Discrete \\ $L^2$ error} & \makecell[l]{ \\ Order} & \makecell[l]{Discrete \\ $H^1$ error} & \makecell[l]{ \\ Order} & \makecell[l]{Discrete \\ $L^2$ error} & \makecell[l]{ \\ Order} & \makecell[l]{Discrete \\ $H^1$ error} & \makecell[l]{ \\ Order} & \makecell[l]{Discrete \\ $L^2$ error} & \makecell[l]{ \\ Order} & \makecell[l]{Discrete \\ $H^1$ error} & \makecell[l]{ \\ Order} \\ \midrule
    5.00E-02 & 6.21E-02    &       & 6.43E-01    &       & 2.47E-03    &       & 2.18E-02    &       & 9.42E-05    &       & 7.95E-04    &       \\
    2.50E-02 & 3.35E-02    & 2.05  & 3.51E-01    & 2.01  & 7.42E-04    & 3.99  & 6.67E-03    & 3.94  & 1.59E-05    & 5.90  & 1.35E-04    & 5.89  \\
    1.25E-02 & 1.82E-02    & 2.02  & 1.92E-01    & 2.01  & 2.23E-04    & 3.99  & 2.00E-03    & 3.99  & 2.65E-06    & 5.96  & 2.25E-05    & 5.95  \\
    6.25E-03 & 9.95E-03    & 2.01  & 1.05E-01    & 2.00  & 6.71E-05    & 4.00  & 6.02E-04    & 3.99  & 4.36E-07    & 5.99  & 3.71E-06    & 5.99  \\ \bottomrule
    \end{tabular}%
    }
    \end{table}

\end{example}

\begin{example}[Acoustic example] \label{eg.acoustic} \rm 
    We use the MD scheme \eqref{eq.sch.acoustic} to compute the 3D acoustic equation \eqref{eq.acoustic} and set $\Omega=[0,2\pi]^3$. We use the Crank-Nicolson time discretization to build the time-space full discretized scheme (see \cite{MR3418171} for details):
    \begin{align}   \label{eq.acoustic.timesspace}
        \notag
        & \frac{c^2}{\rho}\frac{p_h^{n+1}-p_h^n}{\Delta t} = -\operatorname{div}^h \frac{\bm v_h^{n+1} + \bm v_h^n }{2} + \mathbf R_0 f\left( \Big( n+\frac 1 2 \Big)\Delta t, \ \cdot \right), \\
        \notag
        & \rho\frac{\bm v^{n+1}_h - \bm v^{n}_h}{\Delta t} = -\nabla_h \frac{p_h^{n+1}+p_n^{n}}{2}, \\
        \notag
        & p_h^0 = \mathbf R_0 p_0, \\
        & \bm v_h^0 = \bm{\mathsf H}_1 \mathbf R_1 \bm v_0.
    \end{align}
    where $\Delta t$ is the time step. To focus on the space discretization error, we select $\Delta t = h^K$. Here we set $\rho = 1$, $c=1$, $f = 0$, $p_0(\bm x)=-\sin(\bm b\cdot\bm x)$ and $\bm v_0 = \frac{\bm b}{|\bm b|}\sin(\bm b\cdot x)$, $\bm b = (3,4,5)$. The exact solution is
    \begin{align*}
        & p(t,\bm x) = - \sin(|\bm b|t + \bm b\cdot\bm x), \\
        & \bm v(t,\bm x) = \frac{\bm b}{|\bm b|} \sin(|\bm b|t + \bm b\cdot\bm x).
    \end{align*}
    Here, the exact solution satisfies the curl-free property: $\operatorname{\mathbf{curl}}\bm v = 0$.

    \paragraph*{Convergence:} First, we fix $T=1$, selecting different $h$ and use different order schemes to compute the numerical solution $(p_h,\bm v_h)$. We compare the MD solution with the exact solution $(p,\bm v)$ to get the error table of the error
    $$
    \mathrm{Error_{A}} = \|\bm{\mathsf H}_1 \mathbf R_1 \big(\bm v(T,\cdot)\big) - \bm v_h(T)\|_{0,h} + \|\mathbf R_0 \big(p(T,\cdot)\big) - p_h(T)\|_{0,h}
    $$
    changing with $h$.  The results in Table \ref{tab.acoustic.error} show that the MD scheme can converge in the correct order.

    \begin{table}[htb]
        \centering
        \caption{
        \small The error table of the MD scheme for the acoustic problem in Example \ref{eg.acoustic}.
        \label{tab.acoustic.error}}
        {\small
        \begin{tabular}{@{}llllllll@{}}
        \toprule
            &          & \multicolumn{2}{c}{Order 2} & \multicolumn{2}{c}{Order 4} & \multicolumn{2}{c}{Order 6} \\ \cmidrule(lr){3-4} \cmidrule(lr){5-6} \cmidrule(lr){7-8}
        $N$ & $h$      &  $\mathrm{Error_{A}} $        & Order      & $\mathrm{Error_{A}} $          & Order      & $\mathrm{Error_{A}} $          & Order      \\ 
        \midrule
        20  &	3.14E-01 &	5.31E+00 & &		8.44E-01 & &		1.13E-01 & 	\\
        40  &	1.57E-01 &	1.77E+00 &	1.59 &	5.63E-02 &	3.91 &	1.90E-03 &	5.89 \\
        80  &	7.85E-02 &	4.89E-01 &	1.86 &	3.57E-03 &	3.98 &	3.02E-05 &	5.98 \\
        160 &	3.93E-02 &	1.26E-01& 	1.96 &	2.23E-04 &	4.00 &	4.75E-07 &	5.99 \\
        \bottomrule
        \end{tabular}%
        }
    \end{table}

    \paragraph*{Energy conservation and curl-free:} Next, we fix $T = 10$, $h = \frac{\pi}{20}$ and observe the energy and curl changing. We draw the figures of energy changing
    $$
    E(t) - E(0) = \left( \frac{c^2}{\rho}\|p_h\|_{0,h}^2 + \rho\|\bm v_h\|_{0,h}^2 \right) - \left( \frac{c^2}{\rho}\|\mathbf R_0 p_0\|_{0,h}^2 + \rho\| \bm{\mathsf H}_1 \mathbf R_1 \bm v_0\|_{0,h}^2 \right)
    $$
    and the mimetic curl
    $$
    \left\| \operatorname{\mathbf{curl}}_h\bm v_h \right\|_{0,h}
    $$
    changing with the time $t\in[0,T]$. The result is shown in Figure \ref{fig.acoustic.energy.curl}. The result shows that the energy conservative curl-constant (curl-free) properties are both satisfied in the MD scheme in terms of the accuracy of machine error.

    \begin{figure}[htb]
        \centering
        \includegraphics[width = \textwidth]{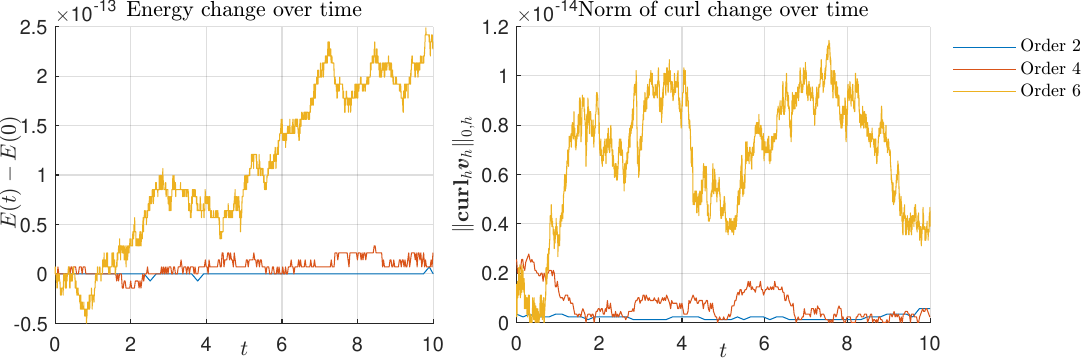}
        \caption{\small The figure showing the energy of the solution and the mimetic curl changing with time in Example \ref{eg.acoustic}, fixing $T=10$ and $h=\frac{\pi}{20}$.}
        \label{fig.acoustic.energy.curl}
    \end{figure}
\end{example}

\begin{example}[Maxwell's equations] \label{eg.maxwell} \rm
We compute Maxwell's equations \eqref{eq.maxwell} using the MD scheme \eqref{eq.maxwell.sch}. We set $\Omega = [0,\pi]^2$ and the initial condition
\begin{align*}
& \bm E_0(\bm x) = \bm\alpha \sin\left(\bm\varphi\cdot\bm x\right),
&& \bm B_0(\bm x) = - \frac{\bm\alpha\times\bm\varphi}{c|\bm\varphi|} \sin\left(\bm\varphi\cdot\bm x\right),
\end{align*}
where $\bm\alpha\in\mathbb R^3$, $\bm\varphi\in\mathbb Z^3$ and $\bm\alpha\cdot\bm\varphi = 0$. Here, the exact solution for problem \eqref{eq.maxwell} is:
\begin{align*}
& \bm E(t,\bm x) = \bm\alpha \sin\left( c |\bm\varphi| t + \bm\varphi\cdot\bm x \right),
&& \bm B(t,\bm x) = -\frac{\bm\alpha\times\bm\varphi}{c|\bm\varphi|} \sin\left( c |\bm\varphi| t + \bm\varphi\cdot\bm x \right).
\end{align*}
In computation, we apply the MD scheme \eqref{eq.maxwell.sch} for space discretization and still use the Crank-Nicolson time discretization similar to \eqref{eq.acoustic.timesspace}.

\paragraph*{Convergence:} We select $c=1$, $\bm\alpha = (1,2,3)^T$, $\bm\varphi=(2,-1,0)^T$, $T=1$, and compare the numerical solution $(\bm E_h,\bm B_h)$ with the exact solution $(\bm E,\bm B)$ to get the error table of the error
\begin{equation}
\mathrm{Error_M} = \| \bm B_h (T) - \bm{\mathsf H}_2 \mathbf R_2 \bm B (T,\cdot) \|_{0,h} + \| \bm E_h (T) - \bm{\mathsf H}^2 \mathbf R^2 \bm E (T,\cdot) \|_{0,h}.
\end{equation}
The result is shown in Table \ref{tab.err.maxwell}.
\begin{table}[htbp]
\centering
\caption{The error table of the MD scheme for Maxwell's equations in Example \ref{eg.maxwell}.}
\label{tab.err.maxwell}
\begin{tabular}{@{}llllllll@{}}
\toprule
    &          & \multicolumn{2}{c}{Order 2} & \multicolumn{2}{c}{Order 4} & \multicolumn{2}{c}{Order 6} \\ \cmidrule(lr){3-4} \cmidrule(l){5-6} \cmidrule(l){7-8}
$N$  & $h$        & $\mathrm{Error_M}$          & Order      & $\mathrm{Error_M}$          & Order      & $\mathrm{Error_M}$          & Order      \\ \midrule
20  & 3.14E-01 & 6.83E-01       &            & 6.40E-02       &            & 6.05E-03       &            \\
40  & 1.57E-01 & 1.83E-01       & 1.90       & 4.05E-03       & 3.98       & 9.54E-05       & 5.99       \\
80  & 7.85E-02 & 4.73E-02       & 1.95       & 2.55E-04       & 3.99       & 1.49E-06       & 6.00       \\
160 & 3.93E-02 & 1.20E-02       & 1.98       & 1.60E-05       & 4.00       & 2.33E-08       & 6.00       \\ \bottomrule
\end{tabular}
\end{table}
\paragraph{Energy conservation and divergence-free:} Next, we fix $T=10$, $h = \frac{\pi}{10}$ and observe the energy and curl changing. We draw the figure of the energy changing
$$
	E(t) - E(0) = 
	\left( c^2\|\bm B_h(t)\|_{0,h}^2 + \|\bm E_h(t)\|_{0,h}^2 \right)
	- \left( c^2\|\bm{\mathsf H}_2 \mathbf R_2 \bm B_0\|_{0,h}^2 + \|\bm{\mathsf H}^2 \mathbf R^2 \bm E_0\|_{0,h}^2 \right)
$$
and the mimetic-divergences
\begin{align*}
& \left\| \operatorname{div}^h \bm E_h \right\|_{0,h}
&& \text{and}
&& \left\| \operatorname{div}_h \bm B_h \right\|_{0,h}
\end{align*}
changing with the time $t\in[0,T]$. The result is shown in Figure \ref{fig.maxwell.energy.curl}. The result shows that the MD scheme \eqref{eq.maxwell.sch} perfectly satisfies energy conservation and divergence-free conditions up to machine accuracy, as we have proven.
\begin{figure}[htbp]
\includegraphics[width = \textwidth]{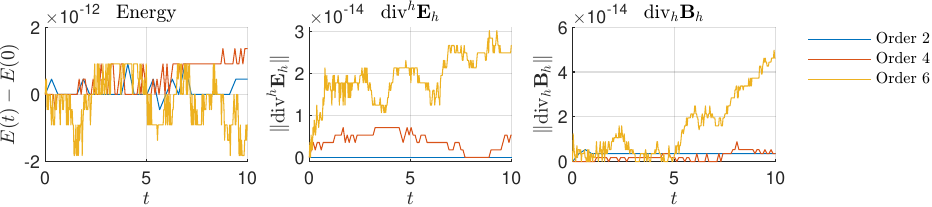}
\caption{The energy and the mimetic divergence of $\bm E_h$ and $\bm B_h$ changing over time, in the MD scheme for Maxwell's equations.}
\label{fig.maxwell.energy.curl}
\end{figure}
\end{example}

\section{Conclusion}
\label{se:md-c}

In this paper, 
we present a unified framework for constructing and analyzing high-order mimetic difference (MD) schemes for a broad class of problems. By introducing a matrix decomposition technique, we connect second-order mimetic operators to their higher-order extensions and design reduction operators that retain higher-order local truncation accuracy while preserving key structural properties. We also build mimetic de Rham complexes that satisfy exactness and commutation relations, providing a coherent discrete functional-analytic setting. Within this framework, 
we establish high-order convergence of the MD scheme on uniform meshes for a class of problems: Poisson's equation, the diffusion-reaction equation, the acoustic equation, and Maxwell's equations under periodic boundary conditions in one and three dimensions (and by extension to higher dimensions). We prove that the $K$-th order MD scheme achieves optimal $K$-th order convergence in both $L^2$ error and $H^1$  norms. Extensive numerical experiments (across different dimensions, coefficients, source terms, and solution profiles) confirm the theoretical convergence rates and the schemes' structure-preserving behavior.

Despite these advances, several theoretical challenges remain. Future work will focus on extending the error analysis to non-periodic boundary conditions (e.g., Dirichlet problems), treating more complex and heterogeneous model problems.

\begin{appendix}

\section{Appendix: The mimetic operators and transition operators in 1D: the 2nd, 4th and 6th order cases}
\label{appendix.1}

In Section \ref{se:md}, we defined the mimetic operators 
\begin{align*}
    & \mathcal G: \mathcal C \to \mathcal N
    && \text{and}
    && \mathcal D: \mathcal N \to \mathcal C
\end{align*}
mimicking the derivative operator $\frac{d}{dx}$ in the 1D case. Also, we introduce the transition operators $\mathsf L$ and $\mathsf R$ by proving the matrix decomposition 
\begin{align*}
& \mathcal G = \mathsf{LG} = \mathsf{GR}
&& \text{and}
&& \mathcal D = \mathsf{RD} = \mathsf{DL}
\end{align*}
in Theorem \ref{thm.decomp.G}. Here, we list the form of mimetic operators, transition operators, and the local truncational errors in 2nd, 4th and 6th order cases respectively.

\begin{itemize}
	\item In the second-order case ($K=2$), the mimetic operators and their local truncational errors are listed as follows:
	\begin{align*}
		& \mathcal G u^j 
		= \frac{1}{h} \left( -u^{j-\frac 1 2} + u^{j+\frac 1 2} \right)
		= u'(x_j) + \frac{1}{24} h^2 u'''(\xi_j),
		\\
		& \mathcal D u^{j+\frac 1 2} 
		= \frac{1}{h} \left( -u^j + u^{j+1} \right)
		= u'(x_{j+\frac 1 2}) + \frac{1}{24} h^2 u'''(\eta_{j+\frac 1 2}).
	\end{align*}
    The corresponding transition operators are: $\mathsf L=\mathrm{i.d.}_{\mathcal N}$, $\mathsf R = \mathrm{i.d.}_{\mathcal C}$.
    
	\item In the fourth-order case ($K=4$), the mimetic operators and their local truncational errors are listed as follows:
	\begin{align*}
		& \mathcal G u^j 
		= \frac{1}{h}\left( \frac{1}{24} u^{j-\frac 3 2} - \frac 9 8 u^{j-\frac 1 2} + \frac 9 8 u^{j+\frac 1 2} - \frac{1}{24} u^{j+\frac 3 2} \right)
		= u'(x_j) - \frac{3}{640} h^4 u^{(5)}(\xi_{j}),
		\\
		& \mathcal D u^{j+\frac 1 2}
		= \frac{1}{h}\left( \frac{1}{24} u^{j-1} - \frac 9 8 u^j + \frac 9 8 u^{j+1} - \frac{1}{24} u^{j+2} \right)
		= u'(x_{j+\frac 1 2}) - \frac{3}{640} h^4 u^{(5)}(\eta_{j+\frac 1 2}).
	\end{align*}
    The corresponding transition operators are:
    \begin{align*}
        & \mathsf L: \mathcal N \to \mathcal N,
        & \mathsf L u^{j} & = -\frac{1}{24} u^{j-1} + \frac{12}{13} u^j - \frac{1}{24} u^{j+1},
        \\
        & \mathsf R: \mathcal C \to \mathcal C,
        & \mathsf R u^{j+\frac 1 2} & = -\frac{1}{24} u^{j-\frac 1 2} + \frac{12}{13} u^{j+\frac 1 2} - \frac{1}{24} u^{j+\frac 3 2}.
    \end{align*}
    
	\item In the sixth-order case ($K=6$), the mimetic operators and their local truncational errors are listed as follows:
	\begin{align*}
		\mathcal G u^j 
		& = \frac{1}{h} \left( -\frac{3}{640} u^{j-\frac 5 2} + \frac{25}{384} u^{j-\frac 3 2} - \frac{75}{64} u^{j-\frac 1 2} + \frac{75}{64}u^{j+\frac 1 2} - \frac{25}{384} u^{j+\frac 3 2} + \frac{3}{640} u^{j+\frac 5 2} \right)
		\\
		& = u'(x_j) + \frac{5}{7186}h^6 u^{(7)}(\xi_j),
		\\
		\mathcal D u^{j+\frac 1 2}
		& = \frac{1}{h} \left( -\frac{3}{640} u^{j-2} + \frac{25}{384} u^{j-1} - \frac{75}{64} u^{j} + \frac{75}{64}u^{j+1} - \frac{25}{384} u^{j+2} + \frac{3}{640} u^{j+3} \right)
		\\
		& = u'(x_{j+\frac 1 2}) + \frac{5}{7186}h^6 u^{(7)}(\eta_{j+\frac 1 2}).
	\end{align*}
    The corresponding transition operators are:
    \begin{align*}
        & \mathsf L: \mathcal N \to \mathcal N,
        & \mathsf L u^{j} & = \frac{3}{640} u^{j-2} - \frac{29}{480} u^{j-1} + \frac{1903}{2400} u^{j} - \frac{29}{480} u^{j+1} + \frac{3}{640} u^{j+2},
        \\
        & \mathsf R: \mathcal C \to \mathcal C,
        & \mathsf R u^{j+\frac 1 2} & =  \frac{3}{640} u^{j-\frac 3 2} - \frac{29}{480} u^{j-\frac 1 2} + \frac{1903}{2400} u^{j+\frac 1 2} - \frac{29}{480} u^{j+\frac 3 2} + \frac{3}{640} u^{j+\frac 5 2}.
    \end{align*}
\end{itemize}

\section{Appendix: The proof of Lemma \ref{lem.prop.alpha.m}} \label{appendix.lem.pf}

Here, we prove Lemma \ref{lem.prop.alpha.m}.

\begin{proof}
    \textbf{Proof of (i):} It's trivial from the definition of $\{\alpha_\ell\}$ in \eqref{eq.def.alphaOfGD}.

    \paragraph*{Proof of (ii):} From \eqref{eq.def.alphaOfGD} we know that for any $-\frac K 2 + 1 \le k \le \frac K 2 - 1$,
    \begin{align} \label{eq.prop.alpha.eq1}
        \frac{\alpha_{k+1}}{\alpha_k} 
        = -\frac{(2k-1)^2(K-2k)}{(2k+1)^2(K+2k)}
        = - 1 + \frac{4k(4k^2+2K+1)}{(2k+1)^2(K+2k)}.
    \end{align}
    Therefore, $\left| \frac{\alpha_{k+1}}{\alpha_k} \right| > 1$ for any $k<0$, and $\left| \frac{\alpha_{k+1}}{\alpha_k} \right| < 1$ for any $k>0$. Furthermore, we know that
    $$
    0 < \alpha_1 = -\alpha_0 = \frac{2^{2-K}(K-1)!!^2}{(\frac K 2 - 1)!(\frac K 2)!h}
    = \frac{2^{1-K}K}{h} \prod_{j=1}^{\frac K 2} \left(2-\frac 1 j\right)^2
    < 2Kh^{-1}.
    $$

    \paragraph*{Proof of (iii):} Since
    $$
    m_k = -h \sum_{j\le k}\alpha_j = -h\sum_{j\ge 0} \left( \alpha_{k-2j} + \alpha_{k-2j-1} \right),
    $$
    when $k\le 0$, from the monotonicity of $\{|\alpha_k|\}$ we know that $m_k$ and $\alpha_k$ always have the opposite signs when $k\le 0$. Using the symmetry $\alpha_k = -\alpha_{1-k}$, we know that $m_k$ and $\alpha_k$ always have the opposite signs for any $k$. Thus, 
    $$
    \operatorname{sgn}(m_k) = -\operatorname{sgn}(\alpha_k) = (-1)^k.
    $$
    Therefore, $\{m_k\}$ is a positive-negative alternating sequence. Using the definition of $\mathcal G$ and $\mathcal D$ we know that
    \begin{align*}
        \sum_{k=-\frac K 2 + 1}^{\frac K 2 - 1} m_k 
        & 
        = -h \sum_{k=-\frac K 2 + 1}^{\frac K 2 - 1} \sum_{\ell = -\frac K 2 + 1}^{k} \alpha_\ell
        = -h \sum_{\ell = -\frac K 2 + 1}^{\frac K 2 - 1} \sum_{k=\ell}^{\frac K 2 - 1} \alpha_\ell
        = -h \sum_{\ell = -\frac K 2 + 1}^{\frac K 2 - 1} \left( \frac K 2 - \ell \right) \alpha_\ell
        \\
        &
        =\sum_{\ell = -\frac K 2 + 1}^{\frac K 2} \left( \ell - \frac K 2 \right) h \alpha_\ell
        = \sum_{\ell = -\frac K 2 + 1}^{\frac K 2} \mathcal D_\ell^{\frac 1 2} \left(x_\ell - x_{\frac K 2}\right)
        = 1.
    \end{align*}

    \paragraph*{Proof of (iv):} First we show the upper bound of $m_0$. From \eqref{eq.prop.alpha.eq1} we know that when $K\le 66$, there exists a constant $C_*>2$ depending only on $K$ such that
    \begin{align*}
		& \left| \frac{\alpha_{k+1}}{\alpha_k} \right| \ge C_* > 2,
		&& \text{when } k<0,
		\\
		& \left| \frac{\alpha_{k+1}}{\alpha_k} \right| \le \frac{1}{C_*} \le \frac 1 2,
		&& \text{when } k>0.
	\end{align*}
    Thus,
    \begin{align*}
        m_0 
        & 
        = -h \sum_{\ell = 1 - \frac K 2}^0 \alpha_\ell
        = -h \sum_{1-\frac K 2\le 2\ell\le 0} \left( \alpha_{2\ell} + \alpha_{2\ell - 1} \right)
        = h \sum_{1-\frac K 2\le 2\ell\le 0} |\alpha_{2\ell}|\left( 1 - \left| \frac{\alpha_{2\ell - 1}}{\alpha_{2\ell}} \right| \right)
        \\
        &
        \le h \sum_{1-\frac K 2\le 2\ell\le 0} |\alpha_{2\ell}|
        \le h |\alpha_0| \sum_{1-\frac K 2\le 2\ell\le 0} 2^{-2\ell}
        \le \frac 4 3 h |\alpha_0|
        \le \frac 8 3 K
    \end{align*}
    Next, we estimate the lower bound of $m_0$: Since $\{m_k\}$ is positive-negative alternative, we know that
    $$
    |m_{k}|+|m_{k-1}|=|m_{k}-m_{k-1}|=h|\alpha_k|,
    $$
    then
    $$
    \sum_{j \ne 0}|m_{j}| = 2\sum_{j<0}|m_{j}|=2\sum_{2j<0}(|m_{2j}|+|m_{2j-1}|)=2h\sum_{2j<0}|\alpha_{2j}|
    $$
    and
    $$
    m_{0}=-h\sum_{j\le 0}\alpha_j=h\sum_{2j<0}|\alpha_{2j}|-h\sum_{2j+1<0}|\alpha_{2j+1}|+h|\alpha_0|.
    $$
    Therefore,
    $$
    m_{0}-\sum_{j\ne 0}|m_{j}| = h\left( |\alpha_0|-\sum_{j<0}|\alpha_j| \right).
    $$
    When $K\le 66$, we know that
    $
    |\alpha_k|\le C_*^{-k}|\alpha_0| < 2^{-k}|\alpha_0|
    $
    and
    $$
    m_{0}-\sum_{j\ne 0}|m_{j}| 
    = h\left( |\alpha_0|-\sum_{j<0}|\alpha_j| \right) 
    \ge h|\alpha_0|\frac{C_*-2}{C_*-1} 
    = \frac{2^{-K-2}(K-1)!!^2}{\left(\frac K 2-1\right)! \frac K 2 !} \frac{C_*-2}{C_*-1}.
    $$
    Therefore,
    $$
    \frac{8}{3} K \ge m_0 \ge C_m + \sum_{\substack{-\frac K 2 + 1 \le j \le \frac K 2 - 1 \\ j\ne 0}} |m_j|,
    $$
    where $C_m = \frac{2^{-K-2}(K-1)!!^2}{\left(\frac K 2-1\right)! \frac K 2 !} \frac{C_*-2}{C_*-1} > 0$ is a constant independent with $h$.
\end{proof}
    
\end{appendix}

\subsection*{Funding}
 Research of Yan Xu was supported by  NSFC grant No. 12471347.

\bibliographystyle{plain}
\bibliography{refs}

\end{document}